\documentclass[11pt]{amsart}

\RequirePackage{etex}
\usepackage[utf8]{inputenc}
\usepackage[T1]{fontenc}
\usepackage[english]{babel}
\usepackage[square,sort,comma,numbers]{natbib}

\usepackage[mathscr]{euscript}
\usepackage{caption}
\usepackage{subcaption}
\usepackage{datetime}
\usepackage{url}
\usepackage{verbatim}
\usepackage{float}
\usepackage{lipsum}

\usepackage{titletoc}
\usepackage{textcomp}
\usepackage{anysize}
\usepackage{fancyhdr}
\usepackage{calrsfs}

\usepackage{amssymb}
\usepackage{amsmath,mathtools}
\usepackage{amsfonts}
\usepackage{amscd}
\usepackage{amsthm}
\usepackage{dsfont}

\usepackage{latexsym}
\usepackage{enumerate}
\usepackage[shortlabels]{enumitem}
\usepackage{array}
\usepackage{stackrel}
\usepackage{stmaryrd}
\usepackage{stackengine}

\usepackage{graphicx}
	\graphicspath{ {Images/} }
\usepackage{color,graphics}
\usepackage{tikz}
	\usetikzlibrary{arrows,automata,patterns,decorations.pathmorphing,decorations.pathreplacing, decorations.markings,shapes.misc}
\usepackage{tikz-cd}
	\usetikzlibrary{matrix,arrows,calc,automata,trees}
\usepackage[all,cmtip]{xy}
\usepackage{tkz-graph}
\usepackage{pgfplots,caption}
	\pgfplotsset{compat=1.9}

\usepackage{lscape}
\usepackage[active]{srcltx}
\usepackage{rotating}

\usepackage[hypertexnames=false]{hyperref}

\AtBeginDocument{
   \def\MR#1{}
}

\makeatletter
\renewcommand{\tocsection}[3]{
  \indentlabel{\@ifnotempty{#2}{\bfseries\ignorespaces#1 #2\quad}}\bfseries#3}
\renewcommand{\tocsubsection}[3]{
  \indentlabel{\@ifnotempty{#2}{\ignorespaces#1 #2\quad}}#3}
\renewcommand{\tocsubsubsection}[3]{
  \indentlabel{\@ifnotempty{#2}{\ignorespaces#1 #2\quad}}#3}

\newcommand\@dotsep{4.5}
\def\@tocline#1#2#3#4#5#6#7{\relax
  \ifnum #1>\c@tocdepth 
  \else
    \par \addpenalty\@secpenalty\addvspace{#2}%
    \begingroup \hyphenpenalty\@M
    \@ifempty{#4}{%
      \@tempdima\csname r@tocindent\number#1\endcsname\relax
    }{%
      \@tempdima#4\relax
    }%
    \parindent\z@ \leftskip#3\relax \advance\leftskip\@tempdima\relax
    \rightskip\@pnumwidth plus1em \parfillskip-\@pnumwidth
    #5\leavevmode\hskip-\@tempdima{#6}\nobreak
    \leaders\hbox{$\m@th\mkern \@dotsep mu\hbox{.}\mkern \@dotsep mu$}\hfill
    \nobreak
    \hbox to\@pnumwidth{\@tocpagenum{\ifnum#1=1\bfseries\fi#7}}\par
    \nobreak
    \endgroup
  \fi}
\AtBeginDocument{%
\expandafter\renewcommand\csname r@tocindent0\endcsname{0pt}
}
\def\l@subsection{\@tocline{2}{0pt}{2.5pc}{5pc}{}}

\makeatother

\newcommand{\N}{{\mathbb N}}
\newcommand{\Z}{{\mathbb Z}}

\newcommand{\C}{{\mathbb C}}
\newcommand{\R}{{\mathbb R}}
\newcommand{\T}{{\mathbb T}}

\newcommand{\F}{{\mathbb F}}

\newcommand{\weg}[1]{\mathrm{Path}(#1)}

\DeclareMathAlphabet{\pazocal}{OMS}{zplm}{m}{n}

\newcommand{\calA}{{\pazocal A}}
\newcommand{\calB}{{\pazocal B}}

\newcommand{\calF}{{\pazocal F}}
\newcommand{\calG}{{\pazocal G}}
\newcommand{\calH}{{\pazocal H}}

\newcommand{\calN}{{\pazocal N}}
\newcommand{\calO}{{\pazocal O}}
\newcommand{\calP}{{\pazocal P}}

\newcommand{\calU}{{\pazocal U}}

\newcommand{\calZ}{{\pazocal Z}}

\newcommand{\gotA}{{\mathfrak A}}

\DeclareMathOperator{\ch}{ch}

\newcommand{\ol}{\overline}

\newcommand{\wh}{\widehat}

\newcommand{\quadtext}[1]{\quad\text{#1}\quad}

\newcommand{\Aut}{\operatorname{Aut}}

\numberwithin{equation}{section}

\theoremstyle{plain}

\newtheorem{thmIntro}{Theorem}

\newtheorem{theorem}{Theorem}[section]
\newtheorem*{theorem*}{Theorem}
\newtheorem{lemma}[theorem]{Lemma}
\newtheorem{proposition}[theorem]{Proposition}
\newtheorem{corollary}[theorem]{Corollary}

\theoremstyle{definition}

\newtheorem{definition}[theorem]{Definition}

\newtheorem{example}[theorem]{Example}

\newtheorem{remark}[theorem]{Remark}
\newtheorem*{remark*}{Remark}

\newtheorem*{remarks*}{Remarks}

\newtheorem{assumption}[theorem]{Assumption}
\newtheorem*{assumption*}{Assumption}

\newtheorem{notation}[theorem]{Notation}

\tikzset{
  on each segment/.style={
    decorate,
    decoration={
      show path construction,
      moveto code={},
      lineto code={
        \path [#1]
        (\tikzinputsegmentfirst) -- (\tikzinputsegmentlast);
      },
      curveto code={
        \path [#1] (\tikzinputsegmentfirst)
        .. controls
        (\tikzinputsegmentsupporta) and (\tikzinputsegmentsupportb)
        ..
        (\tikzinputsegmentlast);
      },
      closepath code={
        \path [#1]
        (\tikzinputsegmentfirst) -- (\tikzinputsegmentlast);
      },
    },
  },
  mid arrow/.style={postaction={decorate,decoration={
        markings,
        mark=at position .5 with {\arrow[#1]{stealth}}
      }}},
}

\tikzset{
	cross/.style={cross out, draw=black, minimum size=2*(#1-\pgflinewidth), inner sep=0pt, outer sep=0pt},
	cross/.default={1pt}
}

\tikzset{
  symbol/.style={
    draw=none,
    every to/.append style={
      edge node={node [sloped, allow upside down, auto=false]{$#1$}}}
  }
}

\title[KMS states for tame separated graph $C^*$-algebras]{KMS states for tame separated graph $C^*$-algebras: Quasi-invariant probability measures}
\author{Pere Ara, Joan Claramunt, Elizabeth Gillaspy \and Fernando Lledó}

\newcommand{\Addresses}{{
\bigskip
\footnotesize
(P. Ara) \textsc{Departament de Matem\`atiques, Edifici Cc, Universitat Aut\`onoma de Barcelona, 08193 Cerdanyola del Vall\`es (Barcelona), Spain}\par\nopagebreak
\textit{E-mail address}: \texttt{pere.ara@uab.cat}\par\nopagebreak
\medskip
(J. Claramunt) \textsc{Departament de Matemàtiques, Universitat Politècnica de Catalunya - BarcelonaTech, secció ETSEIB, Av. Diagonal 647, Les Corts, 08028 Barcelona (Catalunya), Spain.}\par\nopagebreak
\textit{E-mail address}: \texttt{joan.claramunt@upc.edu}\par\nopagebreak
\medskip
(E. Gillaspy) \textsc{Department of Mathematical Sciences, University of Montana, Missoula, MT 59812-0864, Montana, United States}\par\nopagebreak
\textit{E-mail address}: \texttt{elizabeth.gillaspy@mso.umt.edu}\par\nopagebreak
\medskip
(F. Lledó) \textsc{Departamento de Matem\'aticas, Universidad Carlos III de Madrid,
  Avda. de la Universidad 30, 28911 Legan\'es (Madrid), Spain and
  Instituto de Ciencias Matem\'aticas (CSIC-UAM-UC3M-UCM), Madrid}\par\nopagebreak
\textit{E-mail address}: \texttt{flledo@math.uc3m.es}
}}
\thanks{The first three authors were partially supported by The Spanish State Research Agency (grant No.\ PID2023-147110NB-I00 for P.A. and J.C., grant No.\ PID2023-146758NB-I00 for J.C. and F. Ll., and grant No.\ PID2024-160539NB-I00 for F. Ll.). The third author was partially supported by the Severo Ochoa Centers of Excellence program through the grant CEX2023-001347-S funded by MICIU/AEI/10.13039/501100011033.  E.G. acknowledges support from the Sabbatical Fund and a Long-Term International Activity Award from the University of Montana.
}


\date{\today}

\begin{document}
 
\pagestyle{plain}

\begin{abstract}
In this article, we construct KMS states on the $C^*$-algebras of separated graphs $(E, C)$ by building them on the tame quotient $\calO(E,C)$ of $C^*(E, C).$ 
This work, in conjunction with our companion paper \cite{ACGL2026a0}, reveals that the KMS structure of separated graph $C^*$-algebras is far more intricate than in the directed-graph or general groupoid setting.

The tame algebra $\calO(E,C)$ is a groupoid $C^*$-algebra, so by Neshveyev's theorem~\cite[Theorem~3.1]{Neshveyev2013} its KMS states arise from quasi-invariant measures on the unit space of the groupoid. We first construct a natural family of so-called homogenous measures on this  unit space, which is identified with the space of configurations of $(E, C)$ introduced in \cite{AE2014}. In Theorem~\ref{teo:main}, we describe in graph-theoretic terms when a homogeneous quasi-invariant measure on the configuration space yields a unique KMS state on $\calO(E,C)$. 

However, the KMS states arising from homogeneous quasi-invariant measures form only a tiny fraction of the KMS states on $C^*(E,C)$. Our results in Section~\ref{section:recoding} suggest that generically there will be infinitely many KMS states on $\calO(E, C)$ arising from non-homogeneous measures. More concretely, Theorem~\ref{theorem:infinitely-many_KMSs} demonstrates that this is the case for the full separated graph $C^*$-algebras $C^*(m,n) = C^*(E(m,n),C(m,n))$ leading to the McClanahan algebras $U^{\text{nc}}_{m,n}$ and their tame quotients $\calO_{m,n}$. Furthermore, it follows from the results in \cite{ACGL2026a0} that the algebras $C^*(m,n)$ admit KMS states that do not arise from $\calO_{m,n}$ (cf. Theorem~\ref{theorem:KMS_states_E(m,n)}). Remarkably, however, both these ``non-groupoid'' KMS states, and the ``groupoid'' KMS states which we construct in this article, restrict to the exact same KMS states on the directed-graph subalgebras generated by each colour.
\end{abstract}

\maketitle

\tableofcontents

\normalsize

\section{Introduction}\label{section_1:introduction}

The Kubo–Martin–Schwinger (KMS) condition originated in quantum statistical mechanics through the work of Kubo \cite{Kubo1957} and Martin and Schwinger \cite{MS1959} as a thermodynamic property characterizing thermal equilibrium states of quantum systems. In the 1960's, Haag, Hugenholtz, and Winnink \cite{HHW1967} recognized that the KMS condition provides the mathematically rigorous definition of equilibrium states for infinite quantum systems formulated in the language of $C^*$-dynamical systems $(A, \R, \sigma)$. Since this foundational insight, the study of KMS states has evolved into a cornerstone of operator algebra theory, providing profound connections with the classification  of operator algebras \cite{BR1997,Pedersen1979,Takesaki1970}, non-commutative geometry \cite{BC1995, Connes1994}, ergodic theory \cite{BR1997,NS2006a}, and topological dynamical systems \cite{EL2003,Exel2003}.

Over the past three decades, the structure and classification of KMS states have been systematically investigated for broad classes of $C^*$-algebras equipped with natural gauge-type dynamics. This line of research is deeply intertwined with symbolic dynamics and thermodynamic formalism, where equilibrium states for subshifts of finite type and topological Markov chains correspond to KMS states on Cuntz–Krieger algebras and graph $C^*$-algebras. The systematic construction and classification of KMS states in these settings — pioneered for Cuntz–Krieger algebras in \cite{CK1980,OP1978,EMW1984} (see also \cite{Exel2004}) and developed for graph $C^*$-algebras in \cite{aHLRS2013, KW2013, aHLRS2015a} — demonstrate how the KMS condition encodes fundamental dynamical invariants, reflecting Perron–Frobenius eigenvectors, topological entropy, and Gibbs measures on path spaces. This framework extends naturally to higher-rank graphs ($k$-graphs) \cite{aHLRS2014,aHLRS2015b}, relative graphs \cite{carlsen-larsen}, and $C^*$-algebras associated with subshifts \cite{MWY1998}. A central unifying framework for all these constructions is the theory of groupoid $C^*$-algebras, pioneered by Renault \cite{Renault1980}. In a landmark paper, Neshveyev \cite{Neshveyev2013} established a complete characterization of KMS states on the $C^*$-algebras of étale groupoids: 
every such KMS state corresponds uniquely to a pair ($\mu, \varphi)$ consisting of a probability measure $\mu$ on the unit space $\calG^{(0)}$ which is quasi-invariant with respect to the dynamics, and a measurable field of states $\varphi = \{\varphi_x\}_{x \in \calG^{(0)}}$ on the isotropy group $C^*$-algebras {(see Section~\ref{section_2.3:KMS_states} for details)}.

In this paper, we describe  KMS states on separated graph $C^*$-algebras which arise from Neshveyev's work. There exist KMS states on separated graph $C^*$-algebras that do not arise in this way, as we establish in our companion article \cite{ACGL2026a0}; see also Theorem~\ref{theorem:KMS_states_E(m,n)} below.
A separated graph  $(E, C)$ consists of a directed graph $E = (E^0, E^1, r, s)$, together with a partition $C = \bigsqcup_{v \in E^0} C_v$ of the edges $E^1$ of $E$, which refines the partition of $E^1$ given by the range function $r\colon E^1 \to E^0$.  The $C^*$-algebras of separated graphs were introduced in \cite{AG2011, AG2012}; this class of $C^*$-algebras includes, in particular, McClanahan's $C^*$-algebraic analogues $U^{nc}_{m,n}$ of the Leavitt algebras $L_K(m,n)$. As an example, the separated graph underlying $U^{nc}_{2,3}$ is shown below, with the colours indicating the two blocks $X, Y$ of the partition $C$.

\begin{figure}[H]
\begin{tikzpicture}
\node[label=below:$w$,circle,fill=black,scale=0.4] (W) at (0,0) {};
\node[label=above:$v$,circle,fill=black,scale=0.4] (V) at (0,2) {};
\draw[dashed,thick,red,postaction={on each segment={mid arrow=red}}] (W) to [out=180,in=180, bend left = 90, looseness=2.2] node[left=-2pt] {$y_1$} (V);
\draw[dashed,thick,red,postaction={on each segment={mid arrow=red}}] (W) to [out=90+22.5+22.5,in=180+22.5+22.5, bend left = 90, looseness=1.2] node[left=-2pt] {$y_2$} (V);
\draw[dashed,thick,red,postaction={on each segment={mid arrow=red}}] (W) to [out=90+22.5,in=180+22.5+22.5+22.5] node[left=-3pt] {$y_3$} (V);
\draw[thick,-,blue,postaction={on each segment={mid arrow=blue}}] (W) to [out=30,in=360-30, bend right = 90, looseness=1.3] node[right=-2pt] {$x_2$} (V);
\draw[thick,-,blue,postaction={on each segment={mid arrow=blue}}] (W) to [out=60,in=360-60] node[right=-2pt] {$x_1$} (V);
\end{tikzpicture}
\caption{The separated graph $(E(2,3),C(2,3))$ (see also Section~\ref{section_6:specific_example}). 
}
\label{figure:intro}
\end{figure}
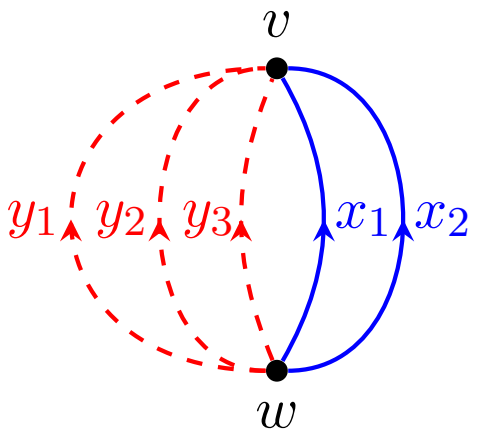

In general, the full separated graph  algebra $C^*(E, C)$ is not a groupoid $C^*$-algebra, so Neshveyev's results do not immediately enable us to construct KMS states on $C^*(E, C)$. However, in \cite{AE2014}, the first-named author and R.~Exel described a partial action associated to a bipartite separated graph, which yields a groupoid $C^*$-algebra {$C^*(\Omega(E, C) \rtimes \mathbb F (E^1))$} isomorphic to the tame quotient $\calO(E, C) := C^*(E, C)/J$ of $C^*(E, C)$ (cf. Section~\ref{section_2.1:separated_graphs}). This construction has since been generalized in \cite{Lolk2017} to finitely separated graphs and, very recently, in \cite{ABDC2025, ABDC2026} to general separated graphs. The latter two papers make a deep study of the connections with the theory of inverse semigroups, through the introduction of the inverse semigroup of a separated graph. 

Moreover, the tame (groupoid) quotient of $C^*(E, C)$ has led to major insights beyond the realm of operator algebras. 
The partial action of $\mathbb F (E^1)$ on $\Omega(E, C)$ introduced in
\cite{AE2014} provided  the first counterexamples to Tarski’s alternative for topological actions of discrete groups on Cantor spaces. More concretely, for any natural numbers $n,m$ with $1<m<n$, the partial action of the free group $\mathbb F_{m+n}$ on the configuration space $\Omega (m,n)$ associated to the separated graph $(E(m,n),C(m,n))$ is not paradoxical, but does not admit an invariant finitely additive probability
measure, see \cite[Corollary 7.6]{AE2014}. Using globalization techniques, one can also produce counterexamples to Tarski's alternative involving global topological actions, see \cite[Corollary 7.12]{AE2014}.

The research in \cite{AE2014} motivated the important work of Wehrung \cite{Wehrung2017}, in which it is shown that every countable refinement monoid can be represented as the type semigroup of an action of a countable discrete group on a zero-dimensional topological space. As noted in \cite[Corollary 4.27]{ara2026}, this enables the construction of counterexamples to Tarski's alternative with a {\it minimal action}. The ideas in \cite{Wehrung2017} led to the recent construction in \cite{BolPras2026} of the first examples of topologically free minimal actions without dynamical comparison. 

In addition to these developments, separated graphs and their associated tame $C^*$-algebras play a vital role in the graphical representation of surjective local homeomorphisms on Cantor sets obtained in \cite{AC2024, Claramunt2026}. They are also fundamental in the work connected with the realization problem of conical refinement monoids as $V$-monoids of von Neumann regular rings; see \cite{ABP2020} and the references therein.

In contrast to ordinary graph $C^*$-algebras, where KMS states are  governed by classical Perron–Frobenius theory and the (relative) sources in the graph \cite{aHLRS2013, KW2013, aHLRS2015a}, the richer combinatorial structure of a separated graph gives rise to a far broader landscape of equilibrium states. {Since the tame quotient $\calO(E, C)$ of $C^*(E, C)$ is a groupoid $C^*$-algebra,  Neshveyev's work \cite{Neshveyev2013} completely  describes the KMS states on $C^*(E, C)$ which arise from $\calO(E, C)$, once one understands the quasi-invariant measures on the configuration space $\Omega(E, C)$ and the possible fields of states on the groupoid. However, separated graph $C^*$-algebras admit many additional  KMS states, as we show in the}   companion paper \cite{ACGL2026a0}.  There, we construct KMS states on $C^*(E,C)$  using amalgamated free products and conditional expectations, which  do \textit{not} factor through $\calO(E,C)$, as they take non-zero values on the kernel ideal $J := \ker(\pi \colon C^*(E,C) \to \calO(E,C))$.

The main contributions of this article are summarized in the four theorems below. In order to discuss these theorems, some comments on the notation are in order. In this paper, as well as our companion article \cite{ACGL2026a0}, we study KMS states associated to a gauge-type dynamics $\sigma^c$ on $C^*(E, C)$ (Definition~\ref{definition:coloured_dynamics}) and an inverse temperature $\beta \in \R$, where  $c\colon C \to (0, +\infty)$ is  a {\em colour function} assigning a weight to each block or colour $X $ in the separation $ C$.  The colour function  determines the scaling factor which the dynamics assigns to the edges of the graph. To construct the measures underlying our KMS states, we rely on the choices of a probability measure $\lambda \colon E^0 \to [0,1]$ and of a function 
$\rho \colon E^1 \to [0, 1]$ which restricts to a probability measure on each block $X \in C$.  We call  $\rho$ a {\em set of edge weights for $(E,C)$} and denote the corresponding measures by $\mu_{\lambda,\rho}$.

First, we establish the existence of a family of KMS states associated with a 
well-behaved class of quasi-invariant measures, called {\it homogeneous} 
quasi-invariant measures (see Definitions~\ref{definition:homogeneous} and \ref{definition:homogeneousKMS}), on the configuration space.

\begin{thmIntro}[{Theorems~\ref{theorem:main-result} and \ref{theorem:existence-homogKMS}}]\label{thm:mainA}
Let $(E,C)$ be a finite separated graph equipped with a colour function $c \colon C \to (0,+\infty)$ and fix an inverse temperature $\beta \in \R$. For every probability measure $\lambda$ on $E^0$ satisfying the condition
\[
\lambda_{v} = c_X^{-\beta} \, \sum_{e \in X} \lambda_{s(e)},  \quadtext{for all} v \in r(E^1) \quadtext{and} X \in C_v,
\]
there exists a (essentially) unique set of edge weights $\rho$ such that the $\rho$-homogeneous measure $\mu_{\lambda,\rho}$ on $\Omega(E,C)$ is $c^{-\beta}$-quasi-invariant.

Every such measure determines homogeneous $\mathrm{KMS}_\beta$ states on the tame $C^*$-algebra $\calO(E,C)$, which lift to homogeneous $\mathrm{KMS}_\beta$ states on $C^*(E,C)$ vanishing on the ideal $J = \ker(\pi \colon C^*(E,C) \to \calO(E,C))$.
\end{thmIntro}

Our central structural result characterizes when a fixed homogeneous quasi-invariant measure $\mu_{\lambda,\rho}$ determines a unique KMS state, tying uniqueness  to the graph-theoretic Condition~(L), which requires that every simple cycle has an entrance. (See Definition~\ref{def:cond-L}.)

\begin{thmIntro}[{Theorems~\ref{theorem:characterization_no_fields} and \ref{teo:main}}]\label{thm:mainB}
Given a separated graph $(E, C)$,
let $\lambda$ be a probability measure on $E^0$. Fix a set $\rho$ of edge weights for which $\mu_{\lambda,\rho}$ is $c^{-\beta}$-quasi-invariant, and let $H = \{v \in E^0 \mid \lambda_v = 0\}$ be the set of vertices with measure zero. Then Statements (1) and (2) below are equivalent, and imply (3):
\begin{enumerate}
\item[(1)] The quotient separated graph $(E/H, C/H)$ satisfies Condition~(L). 
\item[(2)] The set of configurations $\xi \in \Omega(E,C)$ with non-trivial isotropy is contained in a $\mu_{\lambda,\rho}$-null set.
\item[(3)] The measure $\mu_{\lambda,\rho}$ yields a unique homogeneous $\mathrm{KMS}_\beta$ state on $\calO(E,C)$ (and hence on $C^*(E,C)$).
\end{enumerate}
\end{thmIntro}

When Condition~(L) fails, one can often construct non-trivial measurable fields of states on the isotropy groupoid, which yield a family of distinct $\mathrm{KMS}_\beta$ states associated with the measure $\mu_{\lambda,\rho}$. {We explore this case in Example~\ref{example:some_isotropy}, whose homogeneous $\mathrm{KMS}_\beta$ states are parametrized by probability measures on the unit circle.}

Applying our results to the family of tame $(m,n)$-algebras $\calO_{m,n} := \calO(E(m,n), C(m,n))$ indicates the boundary between the groupoid perspective of this paper and the conditional expectation approach of our companion article \cite{ACGL2026a0}.

\begin{thmIntro}[{Section~\ref{section_6:specific_example} and Theorem~\ref{theorem:KMS_states_E(m,n)}}]
For any integers $2 \le m \leq  n$, the separated graph $(E(m,n), C(m,n))$ satisfies Condition~(L). If  $c_X \ne c_Y$, there exists a unique critical inverse temperature $\beta^{\ast}$ and a unique homogeneous $\mathrm{KMS}_{\beta^{\ast}}$ state $\varphi$ on $\calO_{m,n}$, which lifts to a $\mathrm{KMS}_{\beta^{\ast}}$ state on $C^*(m,n):= C^*(E(m,n), C(m,n))$. This state vanishes on the ideal $J \subseteq C^*(m,n)$, explicitly distinguishing it from the $\mathrm{KMS}_{\beta^{\ast}}$ state constructed on $C^*(m,n)$ in \cite[Section 5.1]{ACGL2026a0} via conditional expectations, despite both states inducing  the same KMS states on the directed-graph subalgebras associated to each colour.
\end{thmIntro}

For example, if we equip the separated graph $(E(2,3), C(2,3))$ given in Figure~\ref{figure:intro} with a colour function $c$ satisfying $c_X \not= c_Y$, the unique value $\beta^*$ of the inverse temperature for which the set of $\mathrm{KMS}_{\beta^*}$ states on $\calO_{2,3}$ is non-empty is given by 
$$\beta^* = \frac{\ln(3/2)}{\ln(c_Y/c_X)}.$$
As every simple cycle admits an entrance, there is a unique homogeneous $\mathrm{KMS}_{\beta^*}$ state $\varphi$ on  $\calO_{2,3}$, which lifts to a 
$\mathrm{KMS}_{\beta^*}$ state $\varphi$ on the full separated graph $C^*$-algebra $C^*(2,3)$.
Moreover, the restriction of this state to the vertices is determined by 
$$\lambda_v = \frac{2c_X^{-\beta^*}}{1 + 2c_X^{-\beta^*}} \quadtext{and} \lambda_w = \frac{1}{1 + 2c_X^{-\beta^*}}\;.$$
See Section~\ref{section_6:specific_example} for details.

Although our focus in this paper is primarily on the construction of homogeneous measures on $\Omega(E,C)$ and their associated KMS states, there are many non-homogeneous KMS states on $\calO(E,C)$. This was established for $\calO_{m,n}$ and for the colour function $c_X = m$, $c_Y = n$ by Pinto and Viseu, using 
conformal branching models, in a preprint \cite{PV2026} which appeared as we were finalising the present paper.  Inspired by their discoveries, we explain in   Section~\ref{section:recoding} how the technique of ``recoding''  a bipartite separated graph (formalised in \cite{AL2018}, see~also \cite[Section 5]{AE2014}) leads to many non-homogeneous KMS states on $\calO(E, C)$:

\begin{thmIntro}[Proposition~\ref{proposition:inducingstates} and Theorem~\ref{theorem:infinitely-many_KMSs}]
Let $(E, C)$ be a finite bipartite separated graph and $c$ a colour function on $C$.  The recoded graph $(E_1, C^1)$ satisfies $\calO(E, C) \cong \calO(E_1, C^1)$ via an isomorphism which induces an affine homeomorphism between the $\mathrm{KMS
}_{\beta}$ states of $(\calO(E,C), \sigma^c)$ and $(\calO(E_1, C^1), \sigma^{c^1})$. 
Moreover, distinct points in the polytope $\calP$ of \cite[Equation (4.13)]{PV2026} yield distinct homogeneous $\mathrm{KMS}_{\beta^*}$ states on $\left(\calO(E(m,n)_1, C(m,n)^1), \sigma^{c^1}\right)$, and consequently distinct (non-homogeneous) $\mathrm{KMS}_{\beta^*}$ states on $(\calO_{m,n}, \sigma^c)$. 
\end{thmIntro}

We now summarize the organisation of this article. In Section~\ref{section_2:preliminaries}, we recall the necessary preliminaries on separated graphs, groupoid $C^*$-algebras, and KMS states. Section~\ref{section_3:KMS_states_separated_graphs} is devoted to the configuration space $\Omega(E,C)$ and the description of the groupoid model $\calG_{\theta}$ for the tame algebra $\calO(E,C)$. In Section~\ref{section_4:construction-of-measure}, we introduce the $\rho$-homogeneous measures $\mu_{\lambda,\rho}$ on $\Omega(E,C)$, and determine the exact conditions under which they are $c^{-\beta}$-
quasi-invariant. Section~\ref{section_5:fields_of_states} introduces Condition~(L) for separated graphs and establishes our main characterization theorem regarding the uniqueness of the KMS states associated with the homogeneous measures $\mu_{\lambda,\rho}$. In Section~\ref{section_6:specific_example}, we apply our results to the tame $(m,n)$-algebras $\calO_{m,n}$; we construct the unique homogeneous $\mathrm{KMS}_{\beta^{\ast}}$ state on $\calO_{m,n}$ and prove that its lift to $C^*(m,n)$ is genuinely distinct from the state obtained in \cite{ACGL2026a0}, even though both states restrict to the exact same 
KMS state on the directed-graph subalgebras associated to each colour. Section~\ref{section:recoding} recalls the procedure of recoding a bipartite separated graph and shows that this converts homogeneous KMS states for $(\calO(E_1, C^1), \sigma^{c^1})$ into (non-homogeneous) KMS states for $(\calO(E, C), \sigma^c)$.  
 Consequently, as we show in Theorem~\ref{theorem:infinitely-many_KMSs}, there are infinitely many (non-homogeneous) KMS states for $(\calO(E, C), \sigma^c).$  

\vspace{2mm}\noindent
{\bf \emph{AI Use:} At no point in the investigation or writing of this article was any generative AI model used.}

\section{Preliminaries}\label{section_2:preliminaries}

This section is devoted to the background material and notation necessary for the exposition that follows.  We review separated graphs in Section~\ref{section_2.1:separated_graphs}.  Partial actions and the associated groupoids are reviewed in Section~\ref{section_2.2:partial_actions_groupoids}, preparatory to the discussion of the groupoid model of $\calO(E, C)$ in Section~\ref{section_3:KMS_states_separated_graphs}.  KMS states (in particular, on groupoid $C^*$-algebras) are introduced in Section~\ref{section_2.3:KMS_states}.

\subsection{Separated graphs and their \texorpdfstring{$C^*$}{}-algebras}\label{section_2.1:separated_graphs}
For the description of the first central notion in this article we mainly follow the presentation and conventions of \cite{AE2014,AL2018}. A directed graph is a quadruple $E = (E^0,E^1,r,s)$ consisting of two sets $E^0$ (the vertex set) and $E^1$ (the edge set), together with two maps $r,s \colon E^1 \to E^0$, termed the \textit{range} and \textit{source} maps, respectively. A vertex $v \in E^0$ is called a \textit{source vertex} if $r^{-1}(v) = \emptyset$, and a \textit{sink vertex} if $s^{-1}(v) = \emptyset$.

A path $\mu$ in the directed graph $E$ is a sequence of edges $\mu = e_1 e_2 \cdots e_n$ for some $n \in \N$ such that $s(e_i) = r(e_{i+1})$ for all $i \in \{1,\dots,n-1\}$. The \textit{length} of $\mu = e_1 e_2 \cdots e_n$ is defined as $|\mu| := n$. We identify paths of length $0$ with vertices $v \in E^0$.

For a subset of edges $F \subseteq E^1$ and $k \in \N \cup \{0\}$, we denote by $F^k$ the set of paths of length $k$ consisting of edges from $F$, referred to as \textit{$F$-paths}. By convention, we set $F^0 := E^0$ and define $\mathrm{Path}(F) := \bigsqcup_{k=0}^{\infty} F^k$ to be the set of all $F$-paths. The source and range maps extend naturally to $F$-paths via $s(\mu) = s(e_n)$ and $r(\mu) = r(e_1)$ whenever $\mu = e_1 e_2 \cdots e_n$, and via $s(v) = r(v) = v$ for paths $v \in E^0$ of zero length. (We warn the reader that different conventions are used in other sources as, for example, in \cite{AG2012,ABDC2025}.)

The \textit{double graph} $\wh{E}$ of a directed graph $E$ has vertex set $\wh{E}^0 = E^0$ and edge set $\wh{E}^1 = E^1 \sqcup \{e^{-1} \mid e \in E^1\}$, retaining the original range and source maps on $E^1$, while setting $r(e^{-1}) = s(e)$ and $s(e^{-1}) = r(e)$. We write $E^{-1}$ for $(E^1)^{-1} := \{e^{-1} \mid e \in E^1\}$, and refer to edges $e^{-1} \in E^{-1}$ as \textit{ghost} edges.

Throughout this paper, all graphs are assumed to be directed and finite (meaning the sets $E^0$ and $E^1$ are finite).

\begin{definition}\label{definition:separated_graph}
A \textit{separated graph} is a pair $(E,C)$ consisting of a directed graph $E = (E^0,E^1,r,s)$ and a partition $C$ of the edge set $E^1$ written as
$$C = \bigsqcup_{v \in E^0} C_v,$$
where each $C_v$ is a partition of $r^{-1}(v)$ into pairwise disjoint, non-empty subsets for each vertex $v \in E^0$. If $r^{-1}(v) = \emptyset$, we set $C_v := \emptyset$.
\end{definition}

\begin{figure}[H]
\begin{tikzpicture}
\node[label=below:$w_1$,circle,fill=black,scale=0.4] (W1) at (-1.5,0) {};
\node[label=below:$w_2$,circle,fill=black,scale=0.4] (W2) at (1.5,0) {};
\node[label=above:$v$,circle,fill=black,scale=0.4] (V) at (0,2) {};
\draw[dashed,thick,red,postaction={on each segment={mid arrow=red}}] (W1) to [out=90,in=180, bend left = 20, looseness=1.2] node[right=0pt] {$y_2$} (V);
\draw[dashed,thick,red,postaction={on each segment={mid arrow=red}}] (W1) to [out=90,in=180, bend left = 50, looseness=1.2] node[left=0pt] {$y_1$} (V);
\draw[dashed,thick,red,postaction={on each segment={mid arrow=red}}] (W2) to [out=0,in=0, bend right = 50] node[right=0pt] {$y_3$} (V);
\draw[-,thick,blue,postaction={on each segment={mid arrow=blue}}] (W1) to [out=60,in=180, bend right = 20, looseness=1.3] node[right=-2pt] {$x_1$} (V);
\draw[-,thick,blue,postaction={on each segment={mid arrow=blue}}] (W2) to [out=0,in=0, bend left = 20] node[right=0pt] {$x_2$} (V);
\end{tikzpicture}
\caption{An example of a separated graph.}
\label{fig:1}
\end{figure}
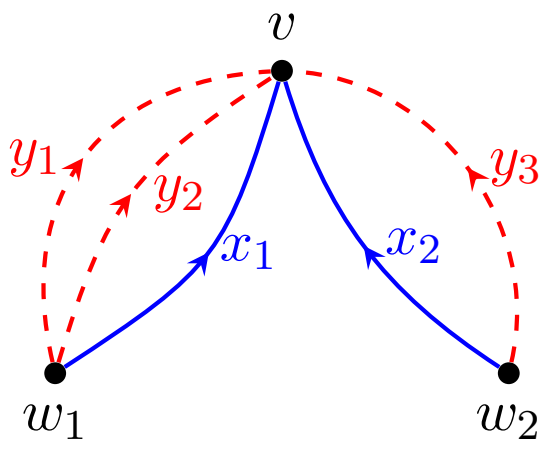

For $v \in E^0$, the blocks of the partition $C_v$ are called the \textit{colours} at $v$ (or simply \textit{colours}). For example, a separated graph with three vertices $\{v,w_1,w_2\}$ and five edges $\{x_1,x_2,y_1,y_2,y_3\}$ may have edge partitions implicitly defined by the colours red and blue, given by $C = C_v = \{ X := \{x_1,x_2\}, Y:= \{y_1,y_2,y_3\}\}$, as shown in Figure~\ref{fig:1}.

{Almost all examples of separated graphs presented in this paper will have only two colours: blue and red. Blue edges will be drawn solid and red edges dashed or dotted.}

We now introduce our algebras of interest, namely the Leavitt path algebra and the $C^*$-algebra of a separated graph $(E,C)$. (See \cite{AG2011,AG2012} for additional background and motivation.)

\begin{definition}\label{definition:leavitt_path_algebra}
The \textit{Leavitt path algebra} of the separated graph $(E,C)$ with coefficients in a field $K$ equipped with an involution $*$, denoted by $L_K(E,C)$, is the $*$-algebra with generators $E^0 \sqcup E^1$ subject to the following relations:
\begin{enumerate}
\item[(V)] $vw = \delta_{v,w} v$, and $v = v^*$ for all $v,w \in E^0$;
\item[(E)] $r(e) \, e = e \, s(e) = e$ for all $e \in E^1$;
\item[(SCK1)] $e^* f = \delta_{e,f} s(e)$ for all $e,f \in Y$ and all $Y\in C$;
\item[(SCK2)] $v = \sum_{e \in Y} ee^*$ for every (finite) $Y \in C_v$ and $v \in E^0$.
\end{enumerate}
\end{definition}

\begin{definition}\label{definition:C-star_algebra}
The \textit{$C^*$-algebra} of the separated graph $(E,C)$, denoted by $C^*(E,C)$, is the universal $C^*$-algebra generated by $E^0 \sqcup E^1$ subject to relations (V),(E),(SCK1) and (SCK2) from Definition~\ref{definition:leavitt_path_algebra}. In other words, $C^*(E,C)$ is the enveloping $C^*$-algebra of $L_{\C}(E,C)$.
\end{definition}

When considering the \textit{trivial separation} $C_v = \{r^{-1}(v)\}$ for all non-source vertices $v \in E^0$ and $C_v = \emptyset$ for all source vertices $v \in E^0$, the algebras $L_K(E,C)$ and $C^*(E,C)$ reduce to the standard Leavitt path algebra and graph $C^*$-algebra of the directed graph $E$, respectively.
Consequently, for each $X \in C$, the graph $C^*$-algebra $C^*(X) := C^*(E_X)$ associated to the directed graph $E_X$ with vertices $E^0$ and edges in $X$ is a sub-$C^*$-algebra of $C^*(E, C)$.

A notable difference between classic graph $C^*$-algebras and $C^*$-algebras of separated graphs is that, in the latter, the partial isometries associated to the edges $E^1$ are generally not \textit{tame} — that is, products of edges and their adjoints are not necessarily partial isometries (cf. \cite[\S 12]{Exel2017}). For instance, if $e \in X \in C$ and $f \in Y \in C$ with $X \neq Y$ and $|X|,|Y| \geq 2$ share the range vertex $r(e) = r(f)$, then $e^*f$ is not a partial isometry because the projections $ee^*$ and $ff^*$ do not commute. Consequently, $C^*$-algebras of separated graphs exhibit a richer combinatorial structure than traditional graph $C^*$-algebras.

For this reason, it is often useful to consider the \textit{tame} $C^*$-algebra of a separated graph $(E,C)$.

\begin{definition}\label{definition:tame_C-star_algebra}
Let $S \subseteq L_{\C}(E,C)$ be the multiplicative semigroup generated by $E^1 \sqcup (E^1)^*$, and let $J$ be the closed two-sided ideal of $C^*(E,C)$ generated by all commutators of the form $[uu^*,vv^*]$ for $u,v \in S$. The quotient
$$\calO (E,C) := C^*(E,C)/J$$
is called the \textit{tame} $C^*$-algebra of the separated graph $(E,C)$.
\end{definition}

An important class of examples is provided by bipartite separated graphs.
\begin{definition}
    \label{def:bipartite}
A separated graph $(E,C)$ is \textit{bipartite} if $E^0$ can be partitioned into two non-empty sets $E^{0,0}$ and $E^{0,1}$ such that $s(E^1) = E^{0,1}$ and $r(E^1) = E^{0,0}$. 
\end{definition}
Finite bipartite separated graphs have been studied in various contexts (see \cite{AE2015, AL2018, AC2024}) and serve as key examples in the theory. Moreover, by \cite[Proposition 9.1]{AE2014}, the (tame) separated graph $C^*$-algebra of any separated graph $(E,C)$ is Morita equivalent to the (tame) separated graph $C^*$-algebra of an associated bipartite separated graph $(\widetilde{E},\widetilde{C})$. Thus, no generality is lost at the $C^*$-algebraic level by restricting focus to bipartite separated graphs. While our main theorems are stated for general separated graphs, most illustrative examples feature bipartite separated graphs.

By \cite[Theorem 6.20]{ABDC2025} (see also \cite[Corollary 6.12 and Section 8]{AE2014}), the algebra $\calO(E,C)$ can be realized as a partial crossed product
$$\calO(E,C) \cong C(\Omega(E,C)) \rtimes_{\theta^{\ast}} \mathbb{F}$$
for a suitable totally disconnected compact metric space $\Omega(E,C)$ called the \textit{configuration space}, and a suitable partial action $\theta$ of $\mathbb{F} = \mathbb{F}(E^1)$ (the free group on $E^1$) on $\Omega(E,C)$. Section~\ref{section_3.1:configuration_space} provides a detailed description of $\theta$ and $\Omega(E,C)$ tailored to our purposes.

\subsection{Partial actions and groupoids}\label{section_2.2:partial_actions_groupoids}

We follow the presentation in \cite{Exel2017}. A \textit{partial action} of a group $G$ on a set $D$ is a pair $\theta = (\{D_g\}_{g \in G}, \{\theta_g\}_{g \in G})$ consisting of subsets $D_g \subseteq D$ and bijections $\theta_g \colon D_{g^{-1}} \to D_g$ satisfying:
\begin{enumerate}
\item[a)] $D_1 = D$ and $\theta_1 = \mathrm{id}_D$, where $1 \in G$ is the identity element;
\item[b)] $\theta_g(D_{g^{-1}} \cap D_h) = D_g \cap D_{gh}$ for all $g,h \in G$;
\item[c)] $\theta_g(\theta_h(x)) = \theta_{gh}(x)$ for all $x \in D_{h^{-1}} \cap D_{(gh)^{-1}}$.
\end{enumerate}
For shorthand, we write $\theta = (D_g,\theta_g)_{g \in G}$.

A \textit{topological partial action} (resp. \textit{$C^*$-algebraic partial action}) of $G$ on a topological space $X$ (resp. a $C^*$-algebra $A$) is a partial action $\theta$ where each $X_g$ is open in $X$ (resp. each $A_g$ is a closed two-sided ideal of $A$) and each map $\theta_g$ is a homeomorphism (resp. a $*$-isomorphism).

Any topological partial action $\theta$ of $G$ on $X$ induces a $C^*$-algebraic partial action $\theta^*$ of $G$ on $C_0(X)$ (the continuous functions $X \to \C$ vanishing at infinity) by setting $C_0(X)_g = C_0(X_g)$ and $\theta_g^*(f) := f \circ \theta_{g^{-1}}$ for $f \in C_0(X)_{g^{-1}}$.

As with global actions, a $C^*$-algebraic partial action $\theta = (A_g, \theta_g)_{g \in G}$ gives rise to a \textit{partial crossed product} $C^*$-algebra $A \rtimes_{\theta} G$.

\begin{definition}\label{definition:algebraic_crossed_product}
The \textit{algebraic crossed product} of the $C^*$-algebraic partial action $\theta = (A_g, \theta_g)_{g \in G}$, denoted by $A \rtimes_{\theta,\mathrm{alg}} G$, is the $*$-algebra consisting of finite formal linear combinations
$$\sum_{g \in G} a_g \, \delta_g, \quad a_g \in A_g\;,\; g \in G.$$
Addition and scalar multiplication are defined componentwise. Multiplication is defined on basic terms by
$$(a_g \, \delta_g) \cdot (a_h \, \delta_h) = \theta_g(\theta_{g^{-1}}(a_g) \, a_h) \, \delta_{gh}, \quad a_g \in A_g\;,\; g \in G,$$
and extended bilinearly. The involution $*$ is defined on basic terms by
$$(a_g \, \delta_g)^* = \theta_{g^{-1}}(a_g^*) \, \delta_{g^{-1}}, \quad a_g \in A_g\;,\; g \in G,$$
and extended conjugate-linearly.
\end{definition}

\begin{definition}\label{definition:crossed_product}
The \textit{crossed product} $C^*$-algebra of a $C^*$-algebraic partial action $\theta = (A_g,\theta_g)_{g \in G}$, denoted by $A \rtimes_{\theta} G$, is the enveloping $C^*$-algebra of $A \rtimes_{\theta,\mathrm{alg}} G$.
\end{definition}

Given a groupoid $\calG$, we write $\calG^{(2)}$ for the set of composable pairs of $\calG$, and $\calG^{(0)}$ for the unit space of $\calG$. The range and domain maps are denoted by $r \colon \calG \to \calG^{(0)}$ and $d \colon \calG \to \calG^{(0)}$, respectively.

For $x \in \calG^{(0)}$, set $\calG^x := r^{-1}(x)$, $\calG_x := d^{-1}(x)$, and $\calG_x^x := \calG^x \cap \calG_x$. The set $\calG_x^x$ is a group called the \textit{isotropy group of $\calG$ at $x$}. The \textit{isotropy subgroupoid} of $\calG$ is
$$\mathrm{Iso}(\calG) := \bigcup_{x \in \calG^{(0)}} \calG_x^x.$$

For us, a \textit{topological groupoid} is a groupoid $\calG$ endowed with a second-countable, locally compact Hausdorff topology such that the range, domain, inverse, and multiplication maps are continuous. For a thorough exposition on topological groupoids we refer the reader to \cite{Renault1980,SSW2020}.

A topological groupoid is \textit{étale} if its range map is a local homeomorphism. In this case, it follows that the domain map is also a local homeomorphism, and that the unit space $\calG^{(0)}$ is open in $\calG$ \cite[Lemma 8.4.2]{SSW2020}.

An open subset $\calU \subseteq \calG$ is an \textit{open bisection} if $r(\calU)$ and $d(\calU)$ are open subsets of $\calG^{(0)}$, and the restricted maps $r|_{\calU} \colon \calU \to r(\calU)$ and $d|_{\calU} \colon \calU \to d(\calU)$ are homeomorphisms. Note that a topological groupoid is étale if and only if it has a basis of open bisections. We call $\calG$ an \textit{ample groupoid} if its topology admits a basis of \textit{compact} open bisections.

Throughout this paper, $\calG$ denotes an ample groupoid.

\begin{definition}\label{definition:Steinberg_algebra}
The \textit{Steinberg algebra} of an ample groupoid $\calG$, denoted by $A(\calG)$, is the $*$-algebra of all locally constant, compactly supported functions $f \colon \calG \to \C$. Multiplication in $A(\calG)$ is given by convolution:
$$(f \ast g)(\gamma) = \sum_{\alpha \, \beta = \gamma} f(\alpha) \, g(\beta), \quad f,g \in A(\calG)\;,\; \gamma \in \calG,$$
and the involution $*$ is defined by
$$f^*(\gamma) = \overline{f(\gamma^{-1})}, \quad f \in A(\calG)\;,\; \gamma \in \calG.$$
\end{definition}

Every element of $A(\calG)$ can be written as a finite linear combination of characteristic functions $\mathds{1}_{\calU_i}$, where $\{\calU_i\}_{i \in I}$ is a finite family of pairwise disjoint compact open bisections.

\begin{definition}\label{definition:groupoid_C-star_algebra}
The \textit{(full) groupoid $C^*$-algebra} of $\calG$, denoted by $C^*(\calG)$, is the enveloping $C^*$-algebra of $A(\calG)$.
\end{definition}
This formulation coincides with Renault's standard definition of the full groupoid $C^*$-algebra \cite{Renault1980} (see also \cite[Lemma 9.2.4]{SSW2020} and \cite[Theorem 7.1(1)]{CZ2024}).

Let $X$ be a totally disconnected compact metric space, and let $\theta = (X_g,\theta_g)_{g \in G}$ be a topological partial action of a group $G$ on $X$. In \cite{Abadie04}, Abadie constructed a groupoid model for the crossed product $C^*$-algebra $C(X) \rtimes_{\theta^*} G$, which we now describe.

Define the groupoid
$$\calG_{\theta} := \{(y,g,x) \mid x,y \in X, g \in G, x \in X_{g^{-1}}, y = g \cdot x\} \subseteq X \times G \times X,$$
where a pair of elements $((y',h,x'), (y,g,x)) \in \calG_{\theta} \times \calG_{\theta}$ is composable when $x' = y$, with product
$$(y',h,x') \cdot (y,g,x) = (y',hg,x).$$
The inverse of $(y,g,x) \in \calG_{\theta}$ is $(x,g^{-1},y)$, and the unit space is $\calG_{\theta}^{(0)} = \{(x,1,x) \mid x \in X\} \simeq X$. The domain and range maps are $d(y,g,x) = x$ and $r(y,g,x) = y$, respectively.

Under the relative topology from $X \times G \times X$ (with $G$ discrete), $\calG_{\theta}$ becomes a Hausdorff ample groupoid. A basis of compact open bisections consists of the cylinder sets 
\begin{equation} Z(g,K) = \{(g \cdot x, g, x) \mid x \in K \cap X_{g^{-1}}\}
\label{eq:cylinder-groupoid-xprod}
\end{equation}
for $g \in G$ and clopen subsets $K \subseteq X$.

The $*$-isomorphism given below was originally established in \cite{Abadie04}; the concrete mapping presented here can also be found in \cite[Proposition 2.2]{Li2017}.

\begin{theorem}[{\cite[Section 3]{Abadie04}}]\label{theorem:abadie}
There is a $*$-isomorphism
$$C(X) \rtimes_{\theta^*} G \cong C^*(\calG_{\theta})$$
mapping $\mathds{1}_K \, \delta_g$ to $\mathds{1}_{Z(g,g^{-1} \cdot K)}$ for all $g \in G$ and clopen subsets $K \subseteq X$, where $\mathds{1}_K \in C(X)$ (resp. $\mathds{1}_Z \in A(\calG_{\theta})$) denotes the characteristic function of $K \subseteq X$ (resp. of $Z \subseteq \calG_{\theta}$).
\end{theorem}

\subsection{KMS states}\label{section_2.3:KMS_states}

Let $A$ be a $C^*$-algebra, and let $\alpha \colon \R \to \Aut(A)$ be a strongly continuous one-parameter group of automorphisms of $A$, which we refer to as a \textit{dynamics} on $A$. The pair $(A,\alpha)$ is termed a \textit{$C^*$-dynamical system}. An element $a \in A$ is \textit{analytic} for $\alpha$ if the map $\R \ni t \mapsto \alpha_t(a) \in A$ extends to an entire function on $\C$. The set of analytic elements forms a dense $*$-subalgebra of $A$ (\cite[Chapter 8]{Pedersen1979}), which we denote by $A^{\mathrm{an}}$.

For $\beta \in \R$ (known as the \textit{inverse temperature}), a state $\varphi$ on $A$ is called a \textit{$\mathrm{KMS}_{\beta}$ state} for $\alpha$ if it is $\alpha$-invariant (in the sense that $\varphi\circ \alpha_t = \varphi $ for all $t \in \R$) and satisfies the KMS condition
\begin{equation}\label{equation:KMS_condition}
\varphi(ab) = \varphi(b \, \alpha_{i\beta}(a))
\end{equation}
for all elements $a,b$ in a dense, $\alpha$-invariant $*$-subalgebra of $A^{\mathrm{an}}$. The set of $\mathrm{KMS}_{\beta}$ states for $\alpha$ is a weak$*$-compact convex subset of the state space of $A$ \cite[Theorem 5.3.30]{BR1997}, denoted by $K_{\beta}(A,\alpha)$.

For $\beta \neq 0$, the KMS condition automatically implies $\alpha$-invariance \cite[Proposition 8.12.4]{Pedersen1979}, rendering explicit invariance redundant. For $\beta = 0$, the KMS condition reduces to the trace property $\varphi(ab) = \varphi(ba)$ for all $a,b \in A^{\mathrm{an}}$, so $K_0(A,\alpha)$ is precisely the set of $\alpha$-invariant tracial states on $A$.

Let $\calG$ be an ample groupoid. In \cite{Neshveyev2013} Neshveyev characterized all $\mathrm{KMS}_{\beta}$ states of the $C^*$-dynamical system $(C^*(\calG),\sigma^{\frak{c}})$, where the dynamics $\sigma^{\frak{c}}$ is induced by a $1$-cocycle $\frak{c}$, i.e. a continuous homomorphism $\frak{c} \colon \calG \to \R$, via 
$$\sigma_t^{\frak{c}}(f)(\gamma) = e^{it \, \frak{c}(\gamma)} \, f(\gamma), \quad f \in A(\calG)\;,\; \gamma \in \calG .$$ 
We recall this characterization below\footnote{While we deal exclusively with ample groupoids, Neshveyev's characterization holds more generally for Hausdorff étale groupoids.}.

A finite Borel measure $\mu$ on $\calG^{(0)}$ is \textit{quasi-invariant with Radon-Nikodym cocycle} $e^{\frak{c}}$ (or simply $e^{\frak{c}}$-quasi-invariant) if
$$\int_{\calG^{(0)}} \sum_{\gamma \in \calG^x} f(\gamma) \, d\mu(x) = \int_{\calG^{(0)}} \sum_{\gamma \in \calG_x} f(\gamma) \, e^{\frak{c}(\gamma)} \, d\mu(x)$$
holds for all $f \in A(\calG)$. Equivalently, for every compact open bisection $\calU \subseteq \calG$,
$$\mu(r(\calU)) = \int_{s(\calU)} e^{\frak{c}(s_{\calU}^{-1}(x))} \, d\mu(x),$$
where $s_{\calU}^{-1}$ is the inverse of the source map restricted to $\calU$.

\begin{theorem}[{\cite[Theorem 1.3]{Neshveyev2013}}]\label{theorem:neshveyev}
Let $\{u_g\}_{g \in \calG_x^x}$ denote the generators of the group $C^*$-algebra $C^*(\calG_x^x)$, and fix $\beta \in \R$. There exists a one-to-one correspondence between $\mathrm{KMS}_{\beta}$ states of $(C^*(\calG),\sigma^{\frak{c}})$ and pairs $(\mu,\{\varphi_x\}_{x \in \calG^{(0)}})$ consisting of a probability measure $\mu$ on $\calG^{(0)}$ and a field of states $\varphi_x$ on $C^*(\calG_x^x)$ such that:
\begin{enumerate}
\item[(1)] $\mu$ is $e^{-\beta \frak{c}}$-quasi-invariant;
\item[(2)] $\{ \varphi_x\}_{x\in \calG^{(0)}}$ is $\mu$-measurable: for every $f \in A(\calG),$ the function
$$F \colon \calG^{(0)} \to \C, \quad F(x) = \sum_{g \in \calG_x^x} f(g) \, \varphi_x(u_g)$$
is measurable with respect to the $\mu$-completion of the Borel $\sigma$-algebra on $\calG^{(0)}$;
\item[(3)] $\{ \varphi_x\}_{x\in \calG^{(0)}}$ is $\calG_{\bullet}$-invariant: $\varphi_x(u_g) = \varphi_{r(\gamma)}(u_{\gamma g \gamma^{-1}})$ for $\mu$-almost every $x \in \calG^{(0)}$ and all $g \in \calG_x^x$, $\gamma \in \calG_x$;
\item[(4)] $\varphi_x(u_g) = 0$ for $\mu$-almost every $x \in \calG^{(0)}$ and all $g \in \calG_x^x \setminus \frak{c}^{-1}(0)$.
\end{enumerate}
Explicitly, the state corresponding to $(\mu,\{ \varphi_x\}_{x\in \calG^{(0)}})$ is given by
$$\varphi(f) = \int_{\calG^{(0)}} \sum_{g \in \calG_x^x} f(g) \, \varphi_x(u_g) \, d\mu(x), \quad f \in A(\calG).$$
\end{theorem}

\begin{remark}\label{remark:isotropy_measure_zero}
Let $\mu$ be a $e^{-\beta \frak{c}}$-quasi-invariant probability measure on $\calG^{(0)}$. By \cite[Corollary 1.2]{Neshveyev2013}, if the points with non-trivial isotropy are contained in a set of $\mu$-measure zero, then the unique $\mathrm{KMS}_{\beta}$ state $\varphi$ extending $\mu_{\ast} \colon C_0(\calG^{(0)}) \to \C$ is given by pre-composing $\mu_{\ast}$ with the canonical conditional expectation $E \colon C^*(\calG) \to C_0(\calG^{(0)})$, $E(f) = f|_{\calG^{(0)}}$:
$$\varphi(f) = \int_{\calG^{(0)}} f(x) \, d\mu(x).$$
This corresponds to taking $\varphi_x$ to be the canonical trace on $C^*(\calG_x^x)$ for all $x \in \calG^{(0)}$.
\end{remark}

\section{Coloured dynamics and \texorpdfstring{$\mathrm{KMS}_{\beta}$}{} states on separated graphs}\label{section_3:KMS_states_separated_graphs}

In this section, we introduce the specific dynamics we consider on the $C^*$-algebra of a separated graph, which we call the \textit{coloured dynamics}. We then describe the configuration space $\Omega(E,C)$ and construct the groupoid model for the tame $C^*$-algebra $\calO(E,C)$, completing the setup promised in Section~\ref{section_2:preliminaries}.

Throughout this work, we make the following non-restrictive assumption.

\begin{assumption}\label{assumption:non_empty_no_isolated_vertices}
From now on, we assume that the separated graph $(E,C)$ is non-empty and contains no isolated vertices.
\end{assumption}

\begin{definition} 
\label{def:colour-function}
Let $c \colon E^1 \to (0,+\infty)$ be a map on the edge set such that $c|_X$ is constant for each $X \in C$ (so that we can also think of $c\colon C \to (0, +\infty)$). We write $c_X$ for this constant value and abbreviate $c(e)$ as $c_e$. We refer to such maps $c$ as \textit{colour functions}.

For a ghost edge $e^{-1} \in E^{-1}$, we set $c_{e^{-1}} := c_e^{-1}$. We also set $c_v := 1$ for any vertex $v \in E^0$. More generally, we extend $c$ to paths in the double graph $\wh{E}$ by setting
$$c_{\mu} := \prod_{i=1}^n c_{x_i}$$
for any path $\mu = x_1 x_2 \cdots x_n$ of edges in $\wh{E}^1$.
\end{definition}

Colour functions give rise to the dynamics $\sigma^c$  on $C^*(E, C)$ whose KMS states we study in this article.

\begin{definition}\label{definition:coloured_dynamics}
For a separated graph $(E,C)$ and a colour function $c \colon E^1 \to (0,+\infty)$, the $C^*$-dynamical system $(C^*(E,C), \R, \sigma^c)$ defined on generators by
$$\sigma^c_t(v) = v \quadtext{and} \sigma_t^c(e) = c_e^{it} \, e$$
\end{definition}

The $\ast$-subalgebra of $C^*(E,C)$ given by the linear span of the set
\begin{equation}
\label{eq:analytic-set}
\left\{ \mu_1 \nu_1^* \cdots \mu_r \nu_r^* \mid r \in \N, \mu_i, \nu_i \in \weg{X_i} \text{ with } X_i \in C, X_i \not= X_{i+1} \text{ for all } i \right\}\end{equation}
is a dense, $\sigma^c$-invariant $\ast$-subalgebra consisting of analytic elements for $\sigma^c$ (see \cite[Lemma~4.1]{ACGL2026a0}).

Recalling Definition~\ref{definition:tame_C-star_algebra}, the tame $C^*$-algebra $\calO(E,C)$ is the canonical quotient of $C^*(E,C)$ by the closed two-sided ideal $J$ generated by all commutators $[uu^*,vv^*]$ for $u,v \in S$, where $S$ is the multiplicative semigroup generated by $E^1 \sqcup (E^1)^*$. Since $\sigma^c_t(J) \subseteq J$ for all $t \in \R$, the coloured dynamics descends to a dynamics, also denoted by $\sigma^c$, given by $\sigma^c_t(a+J) = \sigma^c_t(a)+J$. The following proposition is then immediate.

\begin{proposition}\label{proposition:extension_KMS_quotients}
If $a \in C^*(E,C)$ is analytic with respect to $\sigma^c$, then $a+J \in \calO(E,C)$ is analytic with respect to $\sigma^c$. In particular, any $\mathrm{KMS}_{\beta}$ state for $(\calO(E,C),\sigma^c)$ lifts to a $\mathrm{KMS}_{\beta}$ state for $(C^*(E,C),\sigma^c)$, for any $\beta \in \R$.
\end{proposition}

The following basic fact will be used throughout. See \cite[Proposition 4.3]{ACGL2026a0} for a proof. 

\begin{proposition}\label{proposition:BASIC-LAMBDAS-EQUATION}
Let $(E,C)$ be a finite separated graph with coloured dynamics $c$, and let $A$ be either $C^*(E,C)$ or $\calO (E,C)$. Then any $\mathrm{KMS}_{\beta}$ state $\varphi$ on $A$ with respect to $\sigma^c$ determines a probability measure $\lambda = (\lambda_v)_{v \in E^0}$ on $E^0$,
with $\lambda _v:= \varphi (v)$, such that  
\begin{equation*}
\lambda_{v} = c_X^{-\beta} \, \sum_{e \in X} \lambda_{s(e)}\quad \text{for all } v\in r(E^1) \text{ and } X\in C_v.
\end{equation*}
\end{proposition}

\subsection{The configuration space \texorpdfstring{$\Omega(E,C)$}{}}\label{section_3.1:configuration_space}

As mentioned in Section~\ref{section_2.1:separated_graphs}, the tame $C^*$-algebra $\calO(E,C)$ can be realized as a partial crossed product $C(\Omega(E,C)) \rtimes_{\theta^{\ast}} \F$ for a suitable totally disconnected compact metric space $\Omega(E,C)$ and a partial action $\theta$ of the free group $\F = \F(E^1)$ on $\Omega(E,C)$. In this section, we describe the configuration space $\Omega(E,C)$ and the partial action $\theta$, following primarily \cite[Section 8]{AE2014} (see also \cite{AL2018}, \cite[Section 5.3]{AC2024} and \cite{ABDC2025}, noting that certain references reverse the roles of range and source in their definition of $C^*(E,C)$).

\begin{notation}\label{notation:cdot-versus-concatenation}
For any set $D$, the free group $\F(D)$ on $D$ is defined as the set of reduced words in the free monoid $\mathrm{FM}(D \sqcup D^{-1})$. Multiplication in $\F(D)$ is given by $\alpha \cdot \gamma = \mathrm{red}(\alpha\gamma)$, where $\alpha\gamma$ denotes concatenation in $\mathrm{FM}(D \sqcup D^{-1})$ and $\mathrm{red}(-)$ denotes word reduction.
\end{notation}

\begin{definition}\label{definition:local_configurations}
Let $\F = \F(E^1)$ be the free group on $E^1$. Given a subset $P \subseteq \F$ and $\alpha \in P$, the \textit{local configuration} $P_{\alpha}$ of $P$ at $\alpha$ is the finite set
$$P_{\alpha} := \{ \sigma \in E^1 \sqcup E^{-1} \mid \alpha \cdot \sigma \in P\}.$$
\end{definition}

\begin{definition}[cf. {\cite[Definition 2.11]{AL2018}}]\label{definition:space_configurations}
The \textit{configuration space} $\Omega(E,C)$ is the space of all \textit{configurations}, which are subsets $\xi \subseteq \F$ satisfying:
\begin{enumerate}
\item[a)] $1 \in \xi$;
\item[b)] $\xi$ is \textit{left-convex}, i.e., if $x_1 \cdots x_n \in \xi$ is a reduced word in $\F$, then $x_1 \cdots x_m \in \xi$ for all $1 \leq m \leq n$;
\item[c)] for each $\alpha \in \xi$, there exists $v\in E^0$ such that the local configuration $\xi_{\alpha}$ takes the form
$$\xi_{\alpha} = \left(s^{-1}(v)\right)^{-1} \sqcup \{e_X \mid X\in C_v\},$$
where $e_X \in X$ is a uniquely chosen edge for each $X \in C_v$, and $\left(s^{-1}(v)\right)^{-1}= \{e^{-1} \mid s(e)= v\}$. 
\end{enumerate}
\end{definition}
In short, $\Omega(E,C)$ consists of all left-convex subsets $\xi \subseteq \F$ containing $1$ whose local configuration at every element $\alpha$ consists of all ghost edges originating from a vertex $v \in E^{0}$ together with exactly one edge $e_X \in X$ for each colour $X \in C_v$.

\begin{remark}\label{remark:bipartite}
For bipartite separated graphs, condition (c) of Definition~\ref{definition:space_configurations} simplifies: each local configuration $\xi_{\alpha}$ is either of type (c.1) $\xi_{\alpha} = (s^{-1}(v))^{-1}$ or type (c.2) $\xi_{\alpha} = \{e_X \mid X \in C_v\}$. This recovers the description in \cite[Section 8]{AE2015}.
\end{remark}

\begin{example}\label{examples:extreme}
We consider the configuration space in two degenerate bipartite settings:
\begin{enumerate}
\item[(i)] If there is only one colour ($|C| = 1$), then $E^0 = E^{0,0} \sqcup E^{0,1}$ with $E^{0,0}= \{v\}$ and $E^{0,1} = \{w_1,\dots ,w_r\}$. The edge set is $E^1 = \{e_{ij} \mid 1 \leq i \leq r, 1 \leq j \leq a_i\}$, where $a_i \geq 1$ and $\{e_{ij} \mid 1 \leq j \leq a_i\}$ are all the edges from $w_i$ to $v$. Then
$$|\Omega(E,C)| = a_1 + \cdots + a_r + r,$$
comprising $r$ configurations whose local configuration at $1$ is of type (c.1), and $a_1 + \cdots + a_r$ configurations whose local configuration at $1$ is of type (c.2).
\item[(ii)] Consider $(E,C)$ with two colours, as follows: $E^{0,0}= \{v\}$ and $E^{0,1}=\{w_{11},w_{12},w_{21},w_{22}\}$, with each source vertex emitting a single edge: $s^{-1}(w_{1j}) = \{x_j\}$ and $s^{-1}(w_{2j}) = \{y_j\}$ for $j \in \{1,2\}$, and partitions $C= \{\{x_1,x_2\}, \{y_1,y_2\}\}$ (see Figure~\ref{figure:finite-config}).
\begin{figure}[H]
\begin{tikzpicture}[scale=0.7]
\node[label=above:$v$, circle, fill=black, scale=0.4] (V) at (0,3) {};
\node[label=below:$w_{11}$, circle, fill=black, scale=0.4] (W1) at (-3,0) {};
\node[label=below:$w_{12}$, circle, fill=black, scale=0.4] (W2) at (-1,0) {};
\node[label=below:$w_{21}$, circle, fill=black, scale=0.4] (W3) at (1,0) {};
\node[label=below:$w_{22}$, circle, fill=black, scale=0.4] (W4) at (3,0) {};
\draw[blue, thick, mid arrow=blue] (W1) to [out=90, in=180, bend left=30] node[midway, left] {$x_1$} (V);   
\draw[blue, thick, mid arrow=blue] (W2) to [out=90, in=190, bend left=15] node[midway, left] {$x_2$} (V);
\draw[dashed, red, thick, mid arrow=red] (W3) to [out=90, in=350, bend right=15] node[midway, right] {$y_1$} (V);
\draw[dashed, red, thick, mid arrow=red] (W4) to [out=90, in=0, bend right=30] node[midway, right] {$y_2$} (V);
\end{tikzpicture}
\caption{The separated graph $(E,C)$ from Example~\ref{examples:extreme}(ii). 
}
\label{figure:finite-config}
\end{figure}
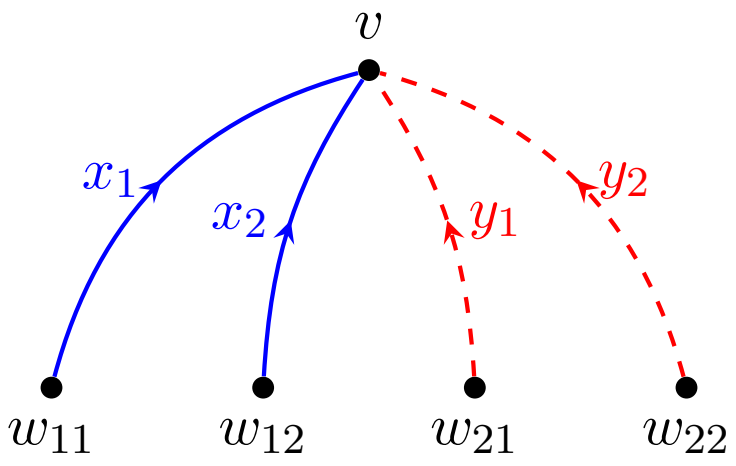
In this case, there are four configurations in $\Omega(E,C)$ whose local configuration at $1$ is of type (c.1), namely
$$\xi^{(v;i,j)} = \{1,x_i,y_j\} \quadtext{for} i,j \in \{1,2\},$$
and eight configurations whose local configuration at $1$ is of type (c.2):
$$\xi^{(w_{1j};k)} = \{1,x_j^{-1},x_j^{-1} y_k\} \quadtext{and} \xi^{(w_{2j};k)} = \{1,y_j^{-1},y_j^{-1} x_k\} \quadtext{for} j,k \in \{1,2\}.$$
\end{enumerate}
\end{example}

\begin{example}\label{example:another_one}
Consider the bipartite separated graph $(E,C)$ with $E^{0,0} = \{v\}$, $E^{0,1} = \{w_1,w_2\}$, and $C_v = \{X_v,Y_v\}$, where $X_v = \{x_1,x_2\}$ and $Y_v = \{y_1,y_2,y_3\}$. The source map is given by $s(x_1) = s(y_1) = s(y_2) = w_1$ and $s(x_2) = s(y_3) = w_2$. Figure~\ref{figure-example3} illustrates the separated graph $(E,C)$.
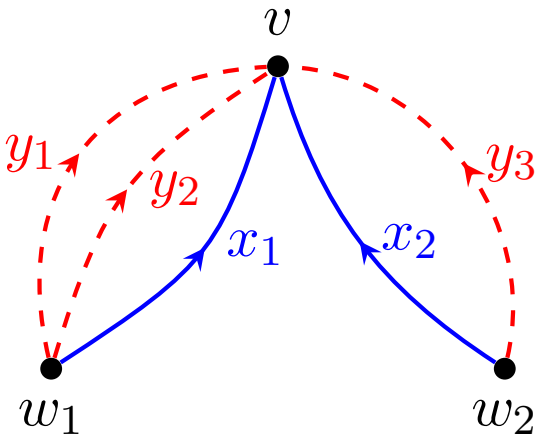
\begin{figure}[H]
\begin{tikzpicture}
\node[label=below:$w_1$,circle,fill=black,scale=0.4] (W1) at (-1.5,0) {};
\node[label=below:$w_2$,circle,fill=black,scale=0.4] (W2) at (1.5,0) {};
\node[label=above:$v$,circle,fill=black,scale=0.4] (V) at (0,2) {};
\draw[dashed, thick, red,postaction={on each segment={mid arrow=red}}] (W1) to [out=90,in=180, bend left = 20, looseness=1.2] node[right] {$y_2$} (V);
\draw[dashed, thick, ,red,postaction={on each segment={mid arrow=red}}] (W1) to [out=90,in=180, bend left = 50, looseness=1.2] node[left] {$y_1$} (V);
\draw[dashed, thick, ,red,postaction={on each segment={mid arrow=red}}] (W2) to [out=0,in=0, bend right = 50] node[right] {$y_3$} (V);
\draw[-,thick, blue,postaction={on each segment={mid arrow=blue}}] (W1) to [out=60,in=180, bend right = 20, looseness=1.3] node[right] {$x_1$} (V);
\draw[-,thick, blue,postaction={on each segment={mid arrow=blue}}] (W2) to [out=0,in=0, bend left = 20] node[right] {$x_2$} (V);
\end{tikzpicture}
\caption{The separated graph $(E,C)$ from Example~\ref{example:another_one}. 
}
\label{figure-example3}
\end{figure}

The possible local configurations are:

\begin{figure}[H]
\centering
\begin{subfigure}[t]{0.4\textwidth}
\centering
\begin{tikzpicture}
\path [thick, dashed, draw=red,postaction={on each segment={mid arrow=red}}]
(0,0) -- node[above,left,red]{\scriptsize $y_1$} (-0.707,0.707)
(0,0) -- node[above,right,red]{\scriptsize $y_2$} (0.707,0.707);
\path [thick, draw=blue,postaction={on each segment={mid arrow=blue}}]
(0,0) -- node[above,right,blue]{\scriptsize $x_1$} (0,-1);
\node[circle,fill=black,scale=0.4] () at (0,0) {};
\end{tikzpicture}
\caption{At $w_1$ of type (c.1).}
\end{subfigure}
\begin{subfigure}[t]{0.4\textwidth}
\centering
\begin{tikzpicture}
\path [thick, dashed, draw=red,postaction={on each segment={mid arrow=red}}]
(0,0) -- node[below,left,red]{\scriptsize $y_3$} (0,1);
\path [thick, draw=blue,postaction={on each segment={mid arrow=blue}}]
(0,0) -- node[above,right,blue]{\scriptsize $x_2$} (0,-1);
\node[circle,fill=black,scale=0.4] () at (0,0) {};
\end{tikzpicture}
\caption{At $w_2$ of type (c.1).}
\end{subfigure}
\begin{subfigure}[t]{0.4\textwidth}
\centering
\begin{tikzpicture}
\path [thick, draw=blue,postaction={on each segment={mid arrow=blue}}]
(-2.5,1) -- node[right,blue]{\scriptsize $x_1$} (-2.5,0)
(-1.5,1) -- node[right,blue]{\scriptsize $x_1$} (-1.5,0)
(-0.5,1) -- node[right,blue]{\scriptsize $x_1$} (-0.5,0)
(0.5,1) -- node[right,blue]{\scriptsize $x_2$} (0.5,0)
(1.5,1) -- node[right,blue]{\scriptsize $x_2$} (1.5,0)
(2.5,1) -- node[right,blue]{\scriptsize $x_2$} (2.5,0);
\path [thick, dashed, draw=red,postaction={on each segment={mid arrow=red}}]
(-2.5,-1) -- node[right,red]{\scriptsize $y_1$} (-2.5,0)
(-1.5,-1) -- node[right,red]{\scriptsize $y_2$} (-1.5,0)
(-0.5,-1) -- node[right,red]{\scriptsize $y_3$} (-0.5,0)
(0.5,-1) -- node[right,red]{\scriptsize $y_1$} (0.5,0)
(1.5,-1) -- node[right,red]{\scriptsize $y_2$} (1.5,0)
(2.5,-1) -- node[right,red]{\scriptsize $y_3$} (2.5,0);
\node[circle,fill=black,scale=0.4] () at (-2.5,0) {};
\node[circle,fill=black,scale=0.4] () at (-1.5,0) {};
\node[circle,fill=black,scale=0.4] () at (-0.5,0) {};
\node[circle,fill=black,scale=0.4] () at (0.5,0) {};
\node[circle,fill=black,scale=0.4] () at (1.5,0) {};
\node[circle,fill=black,scale=0.4] () at (2.5,0) {};
\end{tikzpicture}
\caption{At $v$ of type (c.2).}
\end{subfigure}
\caption{The different possible local configurations for $(E,C)$. 
}
\label{figure:3_example_3_2}
\end{figure}
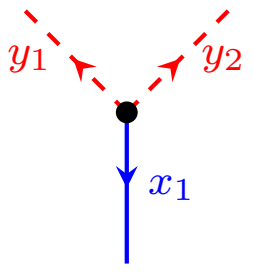
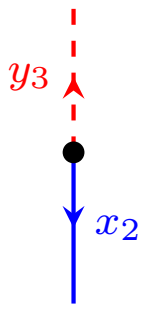
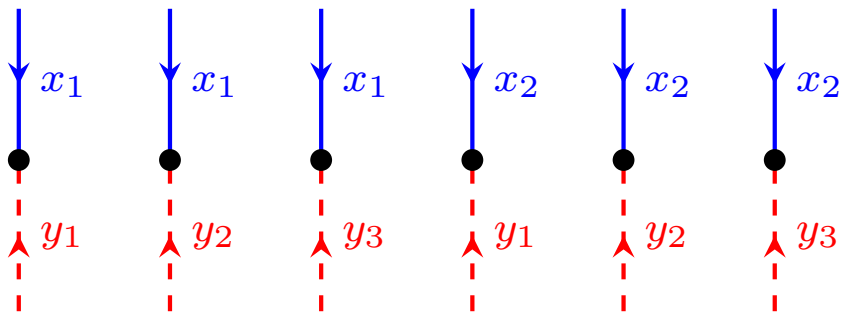
\end{example}

In both cases in Example~\ref{examples:extreme}, the configuration space is finite, and each configuration consists of finitely many words. In general, however, $\Omega(E,C)$ is infinite, and individual configurations typically contain infinitely many elements. For instance, this is the case in Example 
\ref{example:another_one} and in the examples given in Section~\ref{section_6:specific_example}.

The following notions are central to the measure-theoretic analysis of the configuration space carried out in Section~\ref{section_4:construction-of-measure}.

\begin{definition}[cf. {\cite[Definition 2.9]{Lolk2017}}]\label{definition:animal}
Let $(E,C)$ be a separated graph.

\begin{enumerate}
\item[a)] A reduced word $\alpha = x_1 \cdots x_n \in \F \backslash \{1\}$ is a \textit{path} if, upon identifying each $x_i$ with an edge in $\wh{E}$, the sequence $x_1 x_2 \cdots x_n$ forms a path in $\wh{E}$. Range and source maps $r(\alpha)$ and $s(\alpha)$ are defined accordingly.
\item[b)] A word $\alpha \in \F\setminus \{1\}$ is a \textit{$C$-separated path} if $\alpha$ is a path and contains no subword of the form $x^{-1}y$ for distinct edges $x,y$ belonging to the same colour set $X \in C$.
\item[c)] An \textit{$(E,C)$-animal} is a left-convex subset $T \subseteq \F$ containing $\{1\}$ as a proper subset, and such that $\alpha^{-1} \cdot \beta $ is a $C$-separated path for every pair of distinct elements $\alpha, \beta \in T$. An $(E,C)$-animal $T$ is  \textit{finite} if $|T| < +\infty.$
\end{enumerate}
We denote by $\gotA = \gotA(E,C)$ the set of all finite $(E,C)$-animals of $(E,C)$. When $(E,C)$ is clear from context, we simply refer to an $(E,C)$-animal as an \textit{animal}.
\end{definition}

Geometrically, $(E,C)$-animals correspond to subtrees of the Cayley graph of $\F$ rooted at $1$, characterized by the property that the geodesic path between any two vertices in the subtree is a $C$-separated path.

We order the family of $(E,C)$-animals by set inclusion. An animal $T'$ is then an \textit{extension} of an animal $T$ if $T \subseteq T'$. A \textit{maximal} $(E,C)$-animal is one that admits no proper extensions.

\begin{lemma}\label{lemma:maximal-animals}
Let $(E,C)$ be a separated graph.
\begin{enumerate}
\item[(a)] A subset $\xi \subseteq \F$ is a configuration if and only if $\xi$ is a maximal $(E,C)$-animal.
\item[(b)] Every $(E,C)$-animal can be extended to a configuration.
\end{enumerate}
\end{lemma}
\begin{proof}
(a) Suppose $\xi$ is a configuration. We first verify that each $\alpha \in \xi \setminus \{1\}$ is a $C$-separated path. Write $\alpha = x_1 \cdots x_n$ in reduced form with $x_i \in \widehat{E}^1$. For any $i$, the local configuration $\xi_{x_1 \cdots x_i}$ contains $x_i^{-1}$ and $x_{i+1}$. If $x_{i+1} = e \in X \in C$, Definition~\ref{definition:space_configurations}(c) dictates that $e$ is the unique element in $\xi_{x_1 \cdots x_i}$ belonging to $X$. Thus $x_i^{-1} \notin X$, proving that $\alpha$ is $C$-separated.

Now take distinct $\alpha, \beta \in \xi$ and write $\alpha = \tau \gamma$, $\beta = \tau \delta$, where $\tau$ is their longest common left-most subpath. Then $\alpha^{-1} \cdot \beta = \gamma^{-1} \delta$. The structure of the local configuration $\xi_{\tau}$ implies, as in the previous paragraph, that $\alpha^{-1} \cdot \beta = \gamma^{-1}\delta$ is a $C$-separated path. Hence $\xi$ is an animal.

To show maximality, suppose $\xi'$ is an animal properly containing $\xi$. Choose $\alpha \in \xi' \setminus \xi$ of minimal length, so $\alpha = \beta x$ for some $\beta \in \xi$ and $x \in \widehat{E}^1$. If $x = e \in X \in C$, the local configuration $\xi_{\beta}$ already contains a unique $f \in X$, so $\beta \cdot f \in \xi$. Then $e, f \in \xi'_\beta$ with $e \neq f$ and $e, f \in X$, contradicting the assumption that $\xi'$ is an animal. If $x = e^{-1} \in E^{-1}$, then $x = e^{-1} \in \xi_{\beta}$ by Definition~\ref{definition:space_configurations}(c), another contradiction. Thus $\xi$ is maximal.

Conversely, let $\xi$ be a maximal animal. For any $\alpha \in \xi \setminus \{1\}$ with $v := s(\alpha)$, we have
$$\xi_{\alpha} \subseteq \left(s^{-1}(v)\right)^{-1} \sqcup \bigsqcup_{X \in C_v} X.$$
Since $\xi$ is an animal, $\xi_{\alpha}$ contains at most one element from each $X \in C_v$. If $\xi_\alpha$ fails Definition~\ref{definition:space_configurations}(c), either some $Y \in C_v$ satisfies $Y \cap \xi_\alpha = \emptyset$, or some $f \in s^{-1}(v)$ satisfies $f^{-1} \notin \xi_\alpha$. In the former case, choosing any $f \in Y$ makes $\xi' := \xi \cup \{\alpha f\}$ an animal properly containing $\xi$; in the latter case, $\xi' := \xi \cup \{\alpha f^{-1}\}$ is an animal properly containing $\xi$. Both cases contradict maximality of $\xi$. Thus $\xi$ is a configuration.

(b) This follows from a simple application of Zorn's lemma.
\end{proof}

\begin{definition}\label{definition:base}
Fix an $(E,C)$-animal $T \subseteq \F$. The \textit{base} of $T$, denoted by $\mathrm{base}(T)$, is the unique vertex $v \in E^0$ such that either $e^{-1} \in T_1$ for some $e \in s^{-1}(v)$ or $f\in T_1$ for some $f\in r^{-1}(v)$ (where both conditions may hold simultaneously).
\end{definition}

By Lemma~\ref{lemma:maximal-animals} and Definition~\ref{definition:space_configurations}(c), the base of an $(E,C)$-animal $T$ is well-defined.\\

We now describe the topology that we will consider on the space $\Omega(E, C)$ of configurations. We equip $\Omega(E, C)$ with the topology whose basic open sets are the \textit{cylinder sets}
$$\Omega_T := \{ \xi \in \Omega(E,C) \mid T \subseteq \xi\}$$
for finite subsets $T \subseteq \F$. For singletons $T = \{ \alpha\}$, we write $\Omega_{\alpha}$ for $\Omega_{\{\alpha\}}$. For $v \in E^0$, $\Omega_v$ denotes the set of all configurations with base $v$.

We denote the set of cylinder sets together with $\emptyset$ by $\calZ(E,C)$.

\begin{remark}\label{remark:observations_cylinders}
Although $\Omega_v$ is generally not a cylinder set, it lies in the $\sigma$-algebra generated by $\calZ(E,C)$. Specifically, $\Omega_v = \bigsqcup_{e \in X} \Omega_{\{1,e\}}$ for any $X \in C_v$ when $C_v \neq \emptyset$, and $\Omega_v = \Omega_{\{1\} \cup S^{-1}}$ for any non-empty subset $S \subseteq s^{-1}(v)$ when $C_v = \emptyset$ and $s^{-1}(v) \neq \emptyset$.
\end{remark}

Different finite subsets of $\F$ can define the same cylinder set, as Example~\ref{example:n=3_m=2} below shows. In Lemma~\ref{lemma:cylinders_characterization} a canonical representative of those finite subsets of $\mathbb{F}$ defining the same non-empty cylinder set is introduced.

\begin{example}\label{example:n=3_m=2}
Consider the bipartite separated graph $(E(2,3),C(2,3))$ defined as follows. We set $E(2,3)^{0,0} = \{v\}$, $E(2,3)^{0,1} = \{w\}$, $C(2,3)_v = \{X_v,Y_v\}$, $X_v = \{x_1,x_2\}$ and $Y_v = \{y_1,y_2,y_3\}$. It is illustrated in Figure~\ref{figure-example2}.
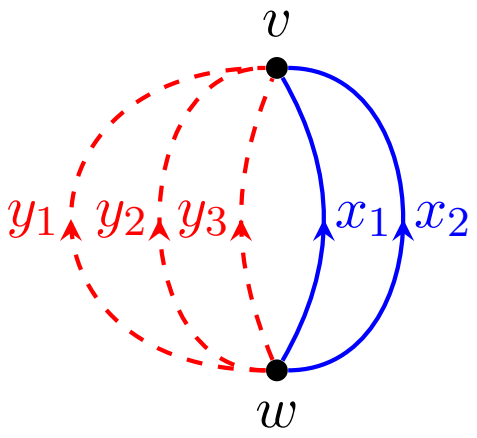
\begin{figure}[H]
\begin{tikzpicture}
\node[label=below:$w$,circle,fill=black,scale=0.4] (W) at (0,0) {};
\node[label=above:$v$,circle,fill=black,scale=0.4] (V) at (0,2) {};
\draw[dashed,thick,red,postaction={on each segment={mid arrow=red}}] (W) to [out=180,in=180, bend left = 90, looseness=2.2] node[left=-2pt] {$y_1$} (V);
\draw[dashed,thick,red,postaction={on each segment={mid arrow=red}}] (W) to [out=90+22.5+22.5,in=180+22.5+22.5, bend left = 90, looseness=1.2] node[left=-2pt] {$y_2$} (V);
\draw[dashed,thick,red,postaction={on each segment={mid arrow=red}}] (W) to [out=90+22.5,in=180+22.5+22.5+22.5] node[left=-2pt] {$y_3$} (V);
\draw[-,thick,blue,postaction={on each segment={mid arrow=blue}}] (W) to [out=30,in=360-30, bend right = 90, looseness=1.3] node[right=-2pt] {$x_2$} (V);
\draw[-,thick,blue,postaction={on each segment={mid arrow=blue}}] (W) to [out=60,in=360-60] node[right=-2pt] {$x_1$} (V);
\end{tikzpicture}
\caption{The separated graph $(E(2,3),C(2,3))$. 
}
\label{figure-example2}
\end{figure}

The possible local configurations are (cf. Remark~\ref{remark:bipartite}):

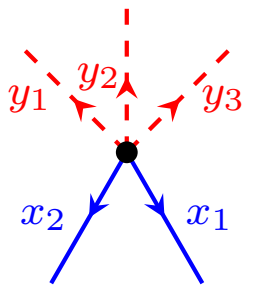
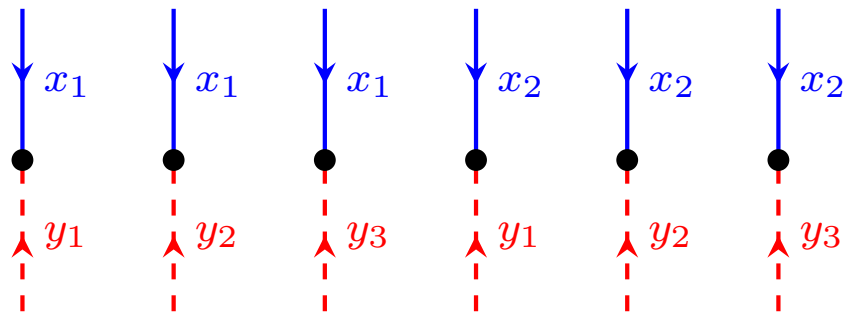
\begin{figure}[H]
\centering
\begin{subfigure}[t]{0.4\textwidth}
\centering
\begin{tikzpicture}
\path [thick,dashed,draw=red,postaction={on each segment={mid arrow=red}}]
(0,0) -- node[above,left,red]{\scriptsize $y_1$} (-0.707,0.707)
(0,0) -- node[left=-3pt,red]{\scriptsize $y_2$} (0,1)
(0,0) -- node[above,right,red]{\scriptsize $y_3$} (0.707,0.707);
\path [thick,draw=blue,postaction={on each segment={mid arrow=blue}}]
(0,0) -- node[above,right,blue]{\scriptsize $x_1$} (0.5,-0.866)
(0,0) -- node[right,left,blue]{\scriptsize $x_2$} (-0.5,-0.866);
\node[circle,fill=black,scale=0.4] () at (0,0) {};
\end{tikzpicture}
\caption{At $w$ of type (c.1).}
\end{subfigure}
\begin{subfigure}[t]{0.4\textwidth}
\centering
\begin{tikzpicture}
\path [thick,draw=blue,postaction={on each segment={mid arrow=blue}}]
(-2.5,1) -- node[right,blue]{\scriptsize $x_1$} (-2.5,0)
(-1.5,1) -- node[right,blue]{\scriptsize $x_1$} (-1.5,0)
(-0.5,1) -- node[right,blue]{\scriptsize $x_1$} (-0.5,0)
(0.5,1) -- node[right,blue]{\scriptsize $x_2$} (0.5,0)
(1.5,1) -- node[right,blue]{\scriptsize $x_2$} (1.5,0)
(2.5,1) -- node[right,blue]{\scriptsize $x_2$} (2.5,0);
\path [thick,dashed,draw=red,postaction={on each segment={mid arrow=red}}]
(-2.5,-1) -- node[right,red]{\scriptsize $y_1$} (-2.5,0)
(-1.5,-1) -- node[right,red]{\scriptsize $y_2$} (-1.5,0)
(-0.5,-1) -- node[right,red]{\scriptsize $y_3$} (-0.5,0)
(0.5,-1) -- node[right,red]{\scriptsize $y_1$} (0.5,0)
(1.5,-1) -- node[right,red]{\scriptsize $y_2$} (1.5,0)
(2.5,-1) -- node[right,red]{\scriptsize $y_3$} (2.5,0);
\node[circle,fill=black,scale=0.4] () at (-2.5,0) {};
\node[circle,fill=black,scale=0.4] () at (-1.5,0) {};
\node[circle,fill=black,scale=0.4] () at (-0.5,0) {};
\node[circle,fill=black,scale=0.4] () at (0.5,0) {};
\node[circle,fill=black,scale=0.4] () at (1.5,0) {};
\node[circle,fill=black,scale=0.4] () at (2.5,0) {};
\end{tikzpicture}
\caption{At $v$ of type (c.2).}
\end{subfigure}
\caption{The different possible local configurations for $(E(2,3),C(2,3))$. 
}
\label{figure:1_example_n=3_m=2}
\end{figure}

For the finite animal 
$$T = \{1,x_2,y_1,y_1 x_2^{-1}, y_1 y_2^{-1}, y_1 x_2^{-1} y_2, y_1 y_2^{-1} x_1\},$$
the cylinder set $\Omega_T$ consists of all configurations containing $T$ (cf. Figure~\ref{figure:2_example_n=3_m=2}). Note that the larger animal $T' = T \cup \{y_1x_1^{-1}, y_1y_3^{-1}\}$ yields exactly the same cylinder set, $\Omega_T = \Omega_{T'}$.

\begin{figure}[H]
\begin{tikzpicture}
\node[label=above:$1$,circle,fill=black,scale=0.6] (1) at (0,0) {};
\node[circle,fill=black,scale=0.4] (R) at (1.5,0) {};
\node[circle,fill=black,scale=0.4] (R1) at ({1.5+1.5*cos(180-72)},{0+1.5*sin(180-72)}) {};
\node[circle,fill=black,scale=0.4] (R2) at ({1.5+1.5*cos(180-2*72)},{0+1.5*sin(180-2*72)}) {};
\node[circle,fill=black,scale=0.4] (R3) at ({1.5+1.5*cos(180-3*72)},{0+1.5*sin(180-3*72)}) {};
\node[circle,fill=black,scale=0.4] (R4) at ({1.5+1.5*cos(180-4*72)},{0+1.5*sin(180-4*72)}) {};
\node[circle,fill=black,scale=0.4] (R11) at ({1.5+3*cos(180-72)},{0+3*sin(180-72)}) {};
\node[circle,fill=black,scale=0.4] (R31) at ({1.5+3*cos(180-3*72)},{0+3*sin(180-3*72)}) {};
\node[circle,fill=black,scale=0.4] (R111) at ({1.5+3*cos(180-72)+1.5},{0+3*sin(180-72)+0}) {};
\node[circle,fill=black,scale=0.4] (R112) at ({1.5+3*cos(180-72)+1.5*cos(72)},{0+3*sin(180-72)+1.5*sin(72)}) {};
\node[circle,fill=black,scale=0.4] (R113) at ({1.5+3*cos(180-72)+1.5*cos(2*72)},{0+3*sin(180-72)+1.5*sin(2*72)}) {};
\node[circle,fill=black,scale=0.4] (R114) at ({1.5+3*cos(180-72)+1.5*cos(3*72)},{0+3*sin(180-72)+1.5*sin(3*72)}) {};
\node[circle,fill=black,scale=0.4] (R311) at ({1.5+3*cos(180-3*72)+1.5*cos(180+36)},{0+3*sin(180-3*72)+1.5*sin(180+36)}) {};
\node[circle,fill=black,scale=0.4] (R312) at ({1.5+3*cos(180-3*72)+1.5*cos(180+36+72)},{0+3*sin(180-3*72)+1.5*sin(180+36+72)}) {};
\node[circle,fill=black,scale=0.4] (R313) at ({1.5+3*cos(180-3*72)+1.5*cos(180+36+2*72)},{0+3*sin(180-3*72)+1.5*sin(180+36+2*72)}) {};
\node[circle,fill=black,scale=0.4] (R314) at ({1.5+3*cos(180-3*72)+1.5*cos(180+36+3*72)},{0+3*sin(180-3*72)+1.5*sin(180+36+3*72)}) {};
\node[circle,fill=black,scale=0.4] (L) at (-1.5,0) {};
\node[circle,fill=black,scale=0.4] (L1) at ({-1.5+1.5*cos(72)},{0+1.5*sin(72)}) {};
\node[circle,fill=black,scale=0.4] (L2) at ({-1.5+1.5*cos(2*72)},{0+1.5*sin(2*72)}) {};
\node[circle,fill=black,scale=0.4] (L3) at ({-1.5+1.5*cos(3*72)},{0+1.5*sin(3*72)}) {};
\node[circle,fill=black,scale=0.4] (L4) at ({-1.5+1.5*cos(4*72)},{0+1.5*sin(4*72)}) {};
\path [line width=0.9mm, draw=blue,postaction={on each segment={mid arrow=blue}}]
(L) -- node[above,blue]{\footnotesize $x_2$} (1)
(R11) -- node[above,blue,xshift=-5pt,yshift=-10pt]{\footnotesize $x_1$} (R1)
(R) -- node[above,blue,xshift=5pt]{\footnotesize $x_2$} (R3);
\path [thick, draw=blue,postaction={on each segment={mid arrow=blue}}]
(L) -- node[above,blue,xshift=-6pt]{\footnotesize $x_1$} (L1)
(R) -- node[above,blue,xshift=5pt,yshift=-10pt]{\footnotesize $x_1$} (R4)
(R31) -- node[below,blue,xshift=-5pt]{\footnotesize $x_1$} (R313)
(R31) -- node[above,blue,xshift=-5pt,yshift=-10pt]{\footnotesize $x_2$} (R312)
(R11) -- node[above,blue]{\footnotesize $x_2$} (R111);
\path [dashed, line width=1mm, draw=red,postaction={on each segment={mid arrow=red}}]
(R) -- node[above,red]{\footnotesize $y_1$} (1)
(R) -- node[above,red,xshift=7pt,yshift=-5pt]{\footnotesize $y_2$} (R1)
(R31) -- node[above,red,xshift=5pt]{\footnotesize $y_2$} (R3);
\path [dashed, thick, draw=red,postaction={on each segment={mid arrow=red}}]
(L) -- node[above,red]{\footnotesize $y_1$} (L2)
(L) -- node[above,red]{\footnotesize $y_2$} (L3)
(L) -- node[above,red,xshift=7pt,yshift=-5pt]{\footnotesize $y_3$} (L4)
(R) -- node[above,red]{\footnotesize $y_3$} (R2)
(R31) -- node[above,red]{\footnotesize $y_1$} (R311)
(R31) -- node[above,red,xshift=7pt,yshift=-5pt]{\footnotesize $y_3$} (R314)
(R11) -- node[above,red,xshift=-5pt]{\footnotesize $y_1$} (R112)
(R11) -- node[below,red]{\footnotesize $y_2$} (R113)
(R11) -- node[below,red,xshift=2pt]{\footnotesize $y_3$} (R114);
\draw[black,dashed] (L4) -- ({-1.5+2.25*cos(4*72)},{0+2.25*sin(4*72)});
\draw[black,dashed] (L3) -- ({-1.5+2.25*cos(3*72)},{0+2.25*sin(3*72)});
\draw[black,dashed] (L2) -- ({-1.5+2.25*cos(2*72)},{0+2.25*sin(2*72)});
\draw[black,dashed] (L1) -- ({-1.5+1.8*cos(72)},{0+1.8*sin(72)});
\draw[black,dashed] (R311) -- ({1.5+3*cos(180-3*72)+2.25*cos(180+36)},{0+3*sin(180-3*72)+2.25*sin(180+36)});
\draw[black,dashed] (R312) -- ({1.5+3*cos(180-3*72)+2.25*cos(180+36+72)},{0+3*sin(180-3*72)+2.25*sin(180+36+72)});
\draw[black,dashed] (R313) -- ({1.5+3*cos(180-3*72)+2.25*cos(180+36+2*72)},{0+3*sin(180-3*72)+2.25*sin(180+36+2*72)});
\draw[black,dashed] (R314) -- ({1.5+3*cos(180-3*72)+2.25*cos(180+36+3*72)},{0+3*sin(180-3*72)+2.25*sin(180+36+3*72)});
\draw[black,dashed] (R2) -- ({1.5+2.25*cos(180-2*72)},{0+2.25*sin(180-2*72)});
\draw[black,dashed] (R4) -- ({1.5+2.25*cos(180-4*72)},{0+2.25*sin(180-4*72)});
\draw[black,dashed] (R111) -- ({1.5+3*cos(180-72)+2.25},{0+3*sin(180-72)+0});
\draw[black,dashed] (R112) -- ({1.5+3*cos(180-72)+2.25*cos(72)},{0+3*sin(180-72)+2.25*sin(72)});
\draw[black,dashed] (R113) -- ({1.5+3*cos(180-72)+2.25*cos(2*72)},{0+3*sin(180-72)+2.25*sin(2*72)});
\draw[black,dashed] (R114) -- ({1.5+3*cos(180-72)+1.8*cos(3*72)},{0+3*sin(180-72)+1.8*sin(3*72)});
\end{tikzpicture}
\caption{Part of a configuration $\xi$ belonging to $\Omega_T$, where $T$ is represented with thicker edges. 
}
\label{figure:2_example_n=3_m=2}
\end{figure}
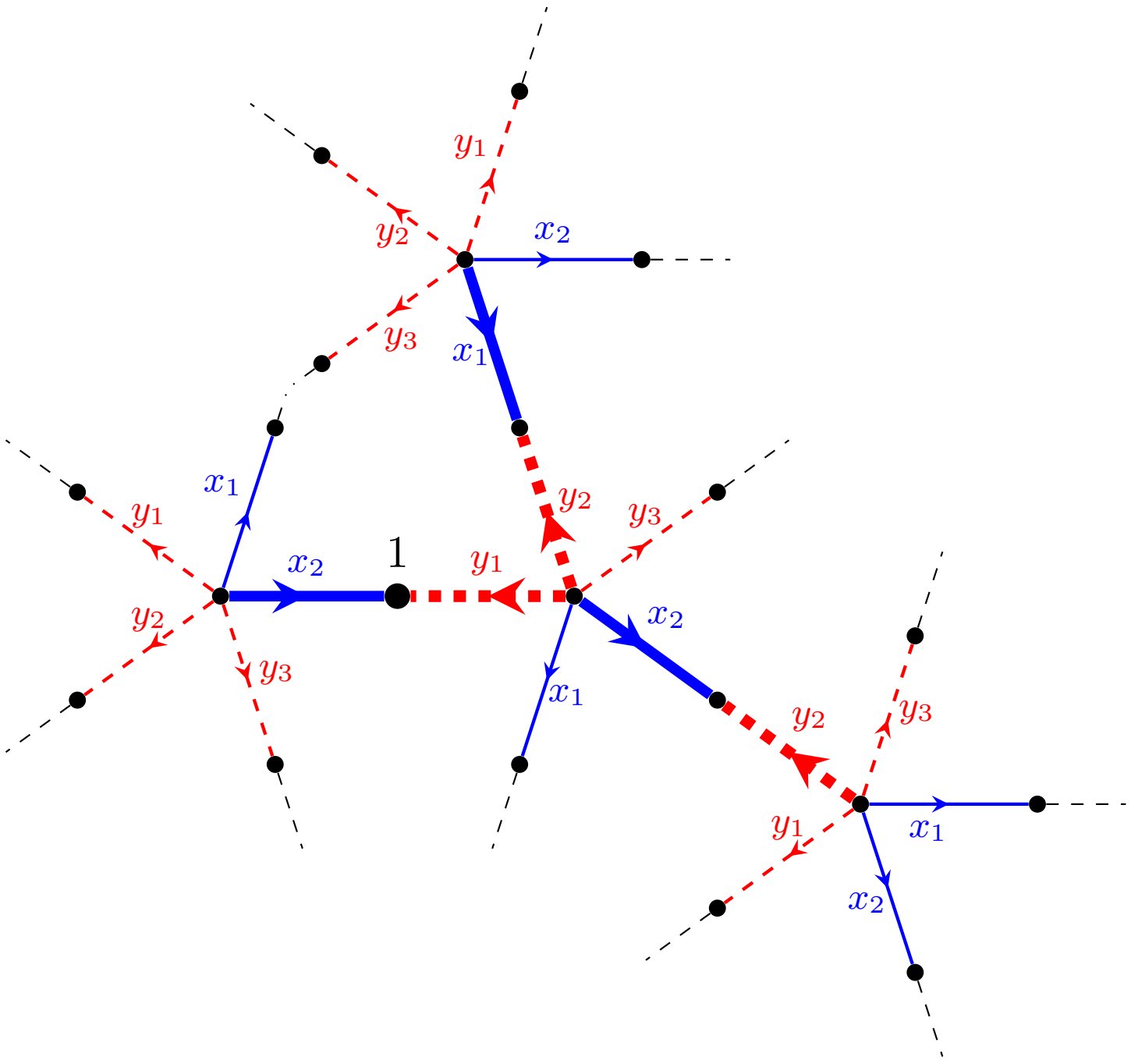
\end{example}

Having described the configuration space $\Omega(E,C)$, the partial action $\theta$ of $\F$ on $\Omega(E,C)$ is given as follows: for each $\alpha \in \F$, the compact open domain is $\Omega_{\alpha^{-1}}$, and the action map is
\begin{equation}\label{eq:partial-act}
\theta_{\alpha} \colon \Omega_{\alpha^{-1}} \to \Omega_{\alpha}, \quad \theta_{\alpha}(\xi) = \alpha \cdot \xi = \{\alpha \cdot \beta \mid \beta \in \xi\}\;.
\end{equation}
Note that $\Omega_1 = \Omega(E,C)$ and $\theta_1 = \mathrm{id}_{\Omega(E,C)}$.

Under this setup, the $*$-isomorphism $\calO(E,C) \cong C(\Omega(E,C)) \rtimes_{\theta^{\ast}} \F$ is explicitly given on generators by $e + J \mapsto \mathds{1}_{\Omega_e} \delta_e$ for $e \in E^1$
(see \cite[Corollary 6.12 and Section 8]{AE2014} and \cite[Theorem 2.10]{Lolk2017}).

\subsection{Groupoid model for the tame algebra \texorpdfstring{$\calO(E,C)$}{}}\label{section_3.2:groupoid_model_tame}

By Abadie's theorem ~\ref{theorem:abadie}, the partial crossed product $C(\Omega(E,C)) \rtimes_{\theta^{\ast}} \F$ admits a groupoid model $C^*(\calG_{\theta})$. In this section, we describe the underlying groupoid $\calG_{\theta}$ and analyse how the coloured dynamics transfers to its $C^*$-algebra.

The groupoid $\calG_{\theta}$ is given as a subgroupoid of $\Omega(E,C) \times \F \times \Omega(E,C)$ by
$$\calG_{\theta} = \{(\zeta, \alpha, \xi) \mid \xi,\zeta \in \Omega(E,C), \, \alpha \in \F, \, \xi \in \Omega_{\alpha^{-1}}, \, \zeta = \alpha \cdot \xi \}.$$
The unit space is canonically identified with $\Omega(E,C)$ via the embedding $\xi \mapsto (\xi,1,\xi)$, and the domain and range maps are given by $d(\zeta, \alpha, \xi) = \xi$ and $r(\zeta, \alpha, \xi) = \zeta = \alpha \cdot \xi$, respectively. Multiplication is defined by $(\zeta', \alpha', \xi') \cdot (\zeta, \alpha, \xi) = (\zeta', \alpha' \cdot \alpha, \xi)$ whenever $\xi' = \zeta$, and the inverse of an element $(\zeta, \alpha, \xi)$ is given by $(\xi, \alpha^{-1}, \zeta)$.

The topology on $\calG_{\theta}$ is generated by the basis of compact open bisections consisting of the cylinder sets
\begin{equation}
   Z(\alpha,T) := \{(\alpha \cdot \xi, \alpha, \xi) \mid \xi \in \Omega_{T}\}
    \label{eq:cylinder-configuration-for-groupoid}
\end{equation}
for $T$ a finite $(E,C)$-animal and $\alpha \in \mathbb F$ with $\alpha^{-1}\in T$. Note that $\alpha \cdot T := \{\alpha \cdot \beta \mid \beta \in T\}$ is another finite $(E,C)$-animal containing $\alpha$. 

\begin{remark}\label{remark:change_notation}
\text{ }

\begin{enumerate}
\item[(1)] With this notation, $Z(1,T)$ is identified with $\Omega_T$.
\item[(2)] The notation \eqref{eq:cylinder-configuration-for-groupoid} is not entirely consistent with the notation used in Eq.~\eqref{eq:cylinder-groupoid-xprod} for the cylinder sets of the groupoid $\calG_{\theta}$. Consistency would dictate using the notation $Z(\alpha,\Omega_T)$ in Eq.~\eqref{eq:cylinder-configuration-for-groupoid} above. However, we can have $\Omega_T = \Omega_S$ although $T \not= S$ (see Lemma~\ref{lemma:cylinders_characterization} below), and it facilitates some of our later analysis to emphasise the role of the prefix $T$ in the cylinder set $Z(\alpha, T).$
\end{enumerate}
   
\end{remark}

Under the composition of isomorphisms
\begin{equation}\label{equation:composition_isomorphisms}
\calO(E,C) \cong C(\Omega(E,C)) \rtimes_{\theta^{\ast}} \F \cong C^*(\calG_\theta),
\end{equation}
the generator $e+J$ is mapped to $\mathds{1}_{Z(e,\{1,e^{-1}\})}$. It is also instructive to derive an explicit formula for the image of a vertex $v \in E^0$ under this $*$-isomorphism. For $v \in E^0$, we denote by $Z(v) \subseteq \calG_{\theta}$ the open set
$$Z(v) = \{(\xi,1,\xi) \mid \xi \in \Omega_v\}.$$
If $v$ is not a sink, there exists $e \in E^1$ with $e^* e = s(e) = v$. Then $Z(1,\{1,e^{-1}\}) = Z(v)$ by Remark~\ref{remark:observations_cylinders}, and $v + J$ is mapped to
\begin{align*}
\mathds{1}_{Z(e^{-1},\{1,e\})} \ast \mathds{1}_{Z(e,\{1,e^{-1}\})} & = \mathds{1}_{Z(1,\{1,e^{-1}\})} = \mathds{1}_{Z(v)}.
\end{align*}
Similarly, if $v$ is not a source, choose any $X \in C_v$ and use relation (SCK2) from Definition~\ref{definition:leavitt_path_algebra} to write $v = \sum_{e \in X} e \, e^*$. Therefore $v + J$ is mapped to
\begin{align*}
\sum_{e \in X} \mathds{1}_{Z(e,\{1,e^{-1}\})} \ast \mathds{1}_{Z(e^{-1},\{1,e\})} = \sum_{e \in X} \mathds{1}_{Z(1,\{1,e\})} = \mathds{1}_{\bigsqcup_{e \in X} Z(1,\{1,e\})} = \mathds{1}_{Z(v)},
\end{align*}
where we have again used Remark~\ref{remark:observations_cylinders} which shows that $\Omega_v = \bigsqcup_{e \in X} \Omega_e$.

We next state a useful formula for computing the product of two basic compact open bisections in $C^*(\calG_\theta )$. Recall that $\gotA$ denotes the set of all finite $(E,C)$-animals (cf. Definition~\ref{definition:animal}).
\begin{lemma}\label{lemma:product-ocb}
Let $T,S \in \gotA$, and let $\alpha,\beta \in \F$ with $\alpha^{-1} \in T$ and $\beta^{-1} \in S$. We then have:
\begin{enumerate}
\item[(a)] $Z(\alpha,T)\, Z(\beta, S) = \begin{cases}
            Z(\alpha \cdot \beta, \beta^{-1} \cdot T \cup S) & \text{ if } \beta^{-1}\cdot T \cup S \in \gotA, \\[1mm]
            \emptyset \qquad \qquad \qquad & \text{ otherwise; }
        \end{cases}$
    \vspace{4mm}
\item[(b)] $\mathds{1}_{Z(\alpha,T)} * \mathds{1}_{Z(\beta,S)} = \begin{cases}
            \mathds{1}_{Z(\alpha \cdot \beta, \beta^{-1} \cdot T \cup S)} & \text{ if } \beta^{-1} \cdot T \cup S \in \gotA, \\[1mm]
            0 \qquad \qquad \qquad & \text{ otherwise. }
        \end{cases}$
    \end{enumerate}
\end{lemma}

\begin{proof}
Since $Z(\alpha,T)$ and $Z(\beta,S)$ are bisections, it suffices to verify (a).

If $Z(\alpha,T) \, Z(\beta, S) \ne \emptyset$, there exists $\xi \in \Omega_S$ such that $\beta \cdot \xi \in \Omega_T$, so $S \subseteq \xi $ and $\beta^{-1} \cdot T \subseteq \xi$. Hence $\beta^{-1} \cdot T \cup S \subseteq \xi$, which implies that $\beta^{-1} \cdot T \cup S$ is a finite $(E,C)$-animal. Moreover, for every such $\xi$, we have
$$(\alpha\cdot (\beta \cdot \xi), \alpha, \beta \cdot \xi)(\beta \cdot \xi, \beta, \xi) = ((\alpha \cdot \beta) \cdot \xi, \alpha \cdot \beta, \xi)\, ,$$
which shows that $ Z(\alpha,T) \, Z(\beta, S) \subseteq  Z(\alpha \cdot \beta, \beta^{-1} \cdot T \cup S)$.

Conversely, assume that $\beta^{-1} \cdot T \cup S \in \gotA$, and take $\xi \in \Omega_{\beta^{-1}\cdot T \cup S}$. Then $\zeta:= \beta \cdot \xi \in \Omega _T$, and since $\alpha^{-1} \in T$, we have $(\alpha \cdot \zeta, \alpha, \zeta) \in Z(\alpha, T)$.  Moreover, 
$$((\alpha \cdot \beta) \cdot \xi, \alpha \cdot \beta, \xi) = (\alpha \cdot \zeta, \alpha, \zeta) (\zeta, \beta, \xi) \in Z(\alpha,T) \, Z(\beta,S).$$
Hence,
$$\emptyset \neq Z(\alpha \cdot \beta, \beta^{-1} \cdot T \cup S) \subseteq Z(\alpha,T) \, Z(\beta, S),$$
which completes the proof. 
\end{proof}

We transfer the dynamics $\widehat{\sigma}^c$ on $\calO(E,C)$ to a dynamics on $C^*(\calG_{\theta})$, which we denote again by $\sigma^c$, using the isomorphisms in \eqref{equation:composition_isomorphisms}.

\begin{lemma}\label{lemma:dynamics_on_groupoid}
Fix $\alpha \in \F$ and an animal $T \in \gotA$ containing $\alpha^{-1}$. Then
$$\sigma_t^c\left(\mathds{1}_{Z(\alpha, T)}\right) = c_{\alpha}^{it} \cdot \mathds{1}_{Z(\alpha, T)},$$
where $c_{\alpha} = 1$ for $\alpha = 1$.
\end{lemma}
\begin{proof}
First, note that since $T$ is an animal containing $\alpha^{-1}$, necessarily $\alpha$ is a $C$-separated path in $\wh{E}$. Thus, $c_{\alpha}$ is well-defined.

We use Lemma~\ref{lemma:product-ocb} to observe that, if $\alpha = x_1 \cdots x_n$ is a $C$-separated path, then
$$\mathds{1}_{Z(\alpha, T)} = \mathds{1}_{Z(x_1, x_2 \, \cdots \, x_n \cdot T)} \ast \mathds{1}_{Z(x_2, x_3 \, \cdots \, x_n \cdot T)} \ast \cdots \ast \mathds{1}_{Z(x_{n-1}, x_n \cdot T)} \ast \mathds{1}_{Z(x_n, T)}.$$
As a consequence, by the multiplicativity of $c$, it is enough to prove the statement for $\alpha = 1$ and $\alpha \in \widehat{E}^1 = E^1 \sqcup E^{-1}$. Furthermore, since $\left(\mathds{1}_{Z(\alpha, T)}\right)^* = \mathds{1}_{Z(\alpha^{-1}, \alpha \cdot T)}$ and $c_{\alpha^{-1}} = c_{\alpha}^{-1}$, we can restrict our attention to $\alpha = 1$ and $\alpha = e \in E^1$.

We start with $\alpha = 1$, so the cylinder set in question is $Z(1,T)$. By Lemma~\ref{lemma:product-ocb},  if $T,S \in \gotA$ and $T \cup S\in \gotA$, then
$$\mathds{1}_{Z(1, T \cup S)} = \mathds{1}_{Z(1, T)} \ast \mathds{1}_{Z(1, S)}.$$
Since $c_1 = 1$, this enables us to reduce the study to the case where $T$ has the form
$$T = (x_1x_2\cdots x_n)^\downarrow = \{1,x_1, x_1 x_2,\ldots ,x_1 \cdots x_n\},$$
where $n \geq 1$. Lemma~\ref{lemma:product-ocb} now implies 
$$\mathds{1}_{Z(1, T)} = \mathds{1}_{Z(x_1,\{1,x_1^{-1}\})} \ast \cdots \ast \mathds{1}_{Z(x_n,\{1,x_n^{-1}\})} \ast \mathds{1}_{Z(x_n,\{1,x_n^{-1}\})}^* \ast \cdots \ast \mathds{1}_{Z(x_1,\{1,x_1^{-1}\})}^*.$$
Again by multiplicativity of $c$, we reduce to the case where the cylinder set is of the form $Z(e,\{1,e^{-1}\})$.

Now consider $\alpha = e \in E^1$, so the cylinder set in question is $Z(e, T)$, where $T \in \gotA$ and $e^{-1} \in T$. Applying Lemma~\ref{lemma:product-ocb} gives the formula
$$Z(e, T) = Z(e,\{1,e^{-1}\}) \, Z(1,T) \, ,$$
which again reduces the situation to $T = \{1,e^{-1}\}$ and $\alpha = e\in E^1$.

Finally, recall that $\mathds{1}_{Z(e,\{1,e^{-1}\})} \in C^*(\calG_\theta)$ is the image, under the isomorphism Eq.~\eqref{equation:composition_isomorphisms}, of $e + J \in \calO(E,C)$, whose dynamics is given by
$$\widehat{\sigma}_t^c(e+J) = c_e^{it} \, (e+J).$$
The result immediately follows, and this completes the proof.
\end{proof}

Due to Lemma~\ref{lemma:dynamics_on_groupoid}, the colour dynamics is induced by a continuous homomorphism $\mathfrak{c}\colon \calG_{\theta} \to \R$, which is specifically given by the natural logarithm of the colour function $c$, namely $\mathfrak{c}(\zeta,\alpha,\xi) := \ln(c_{\alpha})$. Thus, by specialising Theorem~\ref{theorem:neshveyev} to $C^*(\calG_{\theta}) \cong \calO(E,C)$, we obtain a characterisation of all $\mathrm{KMS}_{\beta}$ states on the $C^*$-algebra $\calO(E,C)$ with respect to $\sigma^c$. Namely, these states are parametrised by $e^{-\beta \frak{c}}$-quasi-invariant measures on $\calG_\theta^{(0)} \cong \Omega(E, C)$, and fields of states on the isotropy groups of $\calG_\theta$.

Although we do not identify all the KMS states on $\calO(E, C)$, we construct the most tractable ones. In Section~\ref{section_4:construction-of-measure} we characterise a particularly well behaved family of quasi-invariant measures on $\Omega(E, C)$, which we call {\em homogeneous} quasi-invariant measures.  For these measures, we use the graph-theoretic Condition~(L) to describe, in Section~\ref{section_5:fields_of_states}, exactly when they admit non-trivial measurable fields of states.

\section{Quasi-invariant probability measures on \texorpdfstring{$\Omega(E,C)$}{}}\label{section_4:construction-of-measure}

In this section, we aim to construct concrete quasi-invariant Borel probability measures $\mu = \mu_{\lambda,\rho}$ on $\Omega(E,C)$. We give the formula for these measures in Definition~\ref{definition:measure_choices} below, and confirm that $\mu_{\lambda, \rho}$ is indeed a measure in Theorem~\ref{theorem:pre-measure_measure}. The measure $\mu_{\lambda,\rho}$ is the unique measure on $\Omega(E, C)$ satisfying a natural colour homogeneity, as we establish in Theorem~\ref{theorem:existence-and-uniqueness-of-mu-m}.  Moreover, in many cases (identified in Theorem~\ref{theorem:main-result}), $\mu_{\lambda,\rho}$ is quasi-invariant and hence yields $\mathrm{KMS}_{\beta}$ states on the tame $C^*$-algebra that lift to $\mathrm{KMS}_{\beta}$ states on $C^*(E,C)$ annihilating the ideal $J$.

\subsection{Existence of homogeneous measures}\label{section_4.1:construction}

We start by constructing probability measures on $(\Omega(E,C),\sigma(\calZ(E,C)))$, where $\sigma(\calZ(E,C))$ is the Borel $\sigma$-algebra on $\Omega (E,C)$, i.e., the $\sigma$-algebra generated by the collection $\calZ(E,C)$ of cylinder sets. The measures constructed in this section are examples of {\em homogeneous} measures (a concept defined in Definition~\ref{definition:homogeneous} below).

To describe when a cylinder set $\Omega_T$ is non-empty, we recall the  \textit{prefix order} $\le_p$ on $\F$.

\begin{definition}\label{defn:maximal}
For $\alpha, \beta \in \F$, we write  $\alpha\le_p \beta $ if and only if there exists $\gamma \in \F$ such that $\beta = \alpha \gamma$.  For a left-convex subset $\xi $ of $\F$ containing $1$, a \textit{maximal element} of $\xi$ is an element $\alpha \in \xi$ which is maximal with respect to the prefix order $\le_p$.
\end{definition}

\begin{remark}
\text{ }

\begin{enumerate}
\item The left-convex subsets of $\F$ containing $1$ are exactly the non-empty lower sets with respect to the order $\le_p$.
\item If $\xi$ is finite, then $\xi$ is determined by its maximal elements (the leaves of the finite tree represented by $\xi$). If $\xi$ is infinite, it might not contain maximal elements.
\end{enumerate}
\end{remark}

For a non-empty subset $A$ of $\F$, we denote by $A^\downarrow$ the smallest left-convex subset of $\F$ containing $A$ and $1$ (the lower set generated by $A$). When $A = \{\alpha \}$ for $\alpha \in \F$, we write $\alpha^\downarrow$ for $A^\downarrow$. For instance, if $\alpha= x_1\cdots x_n$ is a reduced word, then $\alpha^\downarrow = \{1,x_1,x_1x_2,\dots, x_1x_2\cdots x_n\}$.

\begin{lemma}\label{lemma:nonempty_cylinder}
Let $T \subseteq \mathbb{F}$ be a finite set strictly containing $1$. Then $\Omega_T \neq \emptyset$ if and only if $T^{\downarrow}$ is a finite $(E,C)$-animal. In this case, $\Omega_T = \Omega_{T^{\downarrow}}$.
\end{lemma}
\begin{proof}
This follows immediately from Lemma~\ref{lemma:maximal-animals}.
\end{proof}

To identify when two finite $(E,C)$-animals define the same cylinder set, we first introduce a canonical representative called a \textit{Leavitt animal}.

\begin{definition}[{\cite[Definition 3.13]{ABDC2026}}]\label{definition:equivalence-relation}
For $g \in \F$, write $g = g_Lw$, where $g_L$ is either trivial or its right-most edge is of the form $e \in E^1$ for $e \in X \in C$ with $|X| \geq 2$, and $w = x_1 \cdots x_r$ with $r \ge 0$ and either $x_i \in E^{-1}$ or $\{x_i\} \in C$.

For a finite $(E,C)$-animal $T$, $T_L$ denotes the lower set $\{g_L \mid g \in T\}^\downarrow$.

A finite $(E,C)$-animal $T$ is a \textit{Leavitt $(E,C)$-animal} if $T = T_L$. Equivalently, a finite $(E,C)$-animal is Leavitt if and only if for every maximal element, its right-most edge belongs to some colour $X \in C$ satisfying $|X| \ge 2$. The set of all finite Leavitt $(E,C)$-animals is denoted by $\gotA_L = \gotA_L(E,C)$.
\end{definition}

Note that for the animals $T,T'$ considered in Example~\ref{example:n=3_m=2} we have $(T')_L = T_L = T$, so $T$ is Leavitt whereas $T'$ is not.

\begin{remark}\label{remark:roots}
Let $T,S \subseteq \F$ be finite $(E,C)$-animals.
\begin{enumerate}
\item[(1)] If $\Omega_S \cap \Omega_T \neq \emptyset$, then $\mathrm{base}(T) = \mathrm{base}(S)$. Indeed, choose any $\xi \in \Omega_T \cap \Omega_S$. Then $\xi_1 \supseteq T_1 \cap S_1$ and $\xi_1$ is of the form prescribed by Definition~\ref{definition:space_configurations}(c) for a single vertex $v \in E^0$. Thus $\mathrm{base}(T) = v = \mathrm{base}(S)$.
\item[(2)] $T_L$ is either another finite animal with $\mathrm{base} (T_L)= \mathrm{base} (T)$, or $T_L= \{1\}$.
\item[(3)] It holds that $\Omega_T = \Omega_{T_L}$ if $T_L \ne \{1\}$, and $\Omega_T = \Omega_{\mathrm{base}(T)}$ if $T_L = \{1\}$. Indeed, suppose that $T_L \neq \{1\}$. The inclusion $\Omega_T \subseteq \Omega_{T_L}$ follows from $T_L \subseteq T$. Conversely, if $T_L \subseteq \xi$ for $\xi \in \Omega(E,C)$, then $\xi \in \Omega_{\mathrm{base}(T_L)} = \Omega_{\mathrm{base}(T)}$. If $g \in T$, then $g_L \in T_L \subseteq \xi$, which implies $g \in \xi$ by definition of $g_L$, so $T \subseteq \xi$. The case $T_L = \{1\}$ is left to the reader.
\end{enumerate}
\end{remark}

With this notion in place, we obtain a precise criterion for the equality of cylinder sets (see also \cite{ABDC2026}).

\begin{lemma}\label{lemma:cylinders_characterization}
Let $T,S \subseteq \mathbb{F}$ be two finite $(E,C)$-animals with the same base. Then $\Omega_T = \Omega_S$ if and only if $T_L = S_L$.
\end{lemma}

\begin{proof}
If $T_L = S_L$, then $\Omega_T = \Omega _S$ by Remark~\ref{remark:roots}(3).

Conversely, suppose $\Omega_T = \Omega_S$. Then $\Omega_{T \cup S} = \Omega_T = \Omega_S$. To derive a contradiction, suppose $T_L \nsubseteq S_L$. Choose $\gamma \in \max(T_L) \setminus S_L$. By definition of $T_L$, $\gamma = \gamma_1 e$ where $e \in X \in C$ with $|X| \ge 2$. Since $T \cup S$ is a finite animal and $\gamma_1 e \in T_L \subseteq T$, $\gamma_1 x \notin S$ for all $x \in X$.

Since $|X| \ge 2$, choose $f \in X$ with $f \ne e$. Because $S \cup \{\gamma_1 \}^{\downarrow} \subseteq S \cup T$, it holds that $S \cup \{\gamma_1\}^{\downarrow}$ is a finite animal. But $\gamma_1 x \notin S$ for all $x \in X$ as deduced in the previous paragraph. Thus, $S' := S \cup \{\gamma_1 f\}^\downarrow$ is also a finite animal. Extend $S'$ to a configuration $\xi \in \Omega(E,C)$ (Lemma~\ref{lemma:maximal-animals}(b)). Then $\xi \in \Omega_S$ but $\xi \notin \Omega_T$ because $(\gamma_1 e)^{-1} \cdot (\gamma_1 f) = e^{-1}f$ is not $C$-separated, a contradiction.

Thus $T_L \subseteq S_L$. By interchanging the roles of $T$ and $S$ we deduce that $S_L \subseteq T_L$. The desired equality is therefore proved.
\end{proof}

A key property we shall require is that the collection of cylinder sets $\calZ(E,C)$ forms a \textit{semialgebra of sets}. 

\begin{proposition}\label{proposition:cylinders_semiring}
The following properties hold:
\begin{enumerate}
\item[(i)] $\emptyset, \Omega(E,C) \in \calZ(E,C)$.
\item[(ii)] If $\Omega_T, \Omega_S \in \calZ(E,C)$, then $\Omega_T \cap \Omega_S \in \calZ(E,C)$.
\item[(iii)] If $\Omega_T \in \calZ(E,C)$, then there exist disjoint cylinder sets $\Omega_{T_1},\dots,\Omega_{T_n} \in \calZ(E,C)$ such that
$$\Omega(E,C) \backslash \Omega_T = \Omega_{T_1} \sqcup \cdots \sqcup \Omega_{T_n}\;.$$
\end{enumerate}
In particular, each $\Omega_T \in \calZ(E,C)$ is a clopen subset of $\Omega(E,C)$.
\end{proposition}
\begin{proof}
(i) $\emptyset \in \calZ(E,C)$ and $\Omega_{1} = \Omega(E,C) \in \calZ(E,C)$ by definition.

(ii) Follows from $\Omega_T \cap \Omega_S = \Omega_{T \cup S}$.

(iii) Assume, without loss of generality, that $\emptyset \neq \Omega_T \subsetneq \Omega(E,C)$, so $T$ is a finite $(E,C)$-animal and $\mathrm{base}(T)$ is defined. By Remark~\ref{remark:roots}(3), we can further assume that either $T$ is a Leavitt animal or $T_L= \{1\}$, in which case $\Omega_T = \Omega_{\mathrm{base}(T)}$. The strategy is as follows: we show there exist finite, left-convex sets $T_1,\dots,T_m,S \subseteq \F$ containing $1$ and satisfying
\begin{equation*}
\Omega_S = \Omega_T \sqcup \bigsqcup_{j=1}^m \Omega_{T_j}
\end{equation*}
with $|S| < |T|$. Let us call this procedure \textbf{Reduct}. The result will follow by iterating \textbf{Reduct} and arriving at $S = \{1\}$, in which case $\Omega_S = \Omega_1 = \Omega(E,C)$.

First assume $T_L = \{1\}$. We use the decomposition
\begin{equation}\label{equation:first-space-decomposition}
\Omega_{\mathrm{base}(T)} \sqcup \bigsqcup_{\substack{v \in E^0 \\ v \neq \mathrm{base}(T)}} \Omega_v = \Omega(E,C)
\end{equation}
and Remark~\ref{remark:observations_cylinders} which tells us that each $\Omega_v$ is a finite disjoint union of cylinder sets. Setting $T_j$ be those cylinder sets and $S = \{1\}$ shows \textbf{Reduct} for the case $T_L = \{1\}$.

We shall assume from now on that $T = T_L$ is a non-trivial Leavitt animal.

If $|T| = 2$, then $T = \{1,e\}$ with $e \in X \in C$ and $|X| \ge 2$. Write $X = \{e_1, e_2, \dots, e_r\}$ with $e_1 = e$. By Remark~\ref{remark:observations_cylinders} we have $\Omega_{\mathrm{base}(T)} = \Omega_T \sqcup \bigsqcup_{j=2}^r \Omega_{T_j}$. Together with \eqref{equation:first-space-decomposition} and the argument given above, we have completed the $|T| = 2$ case.

If $|T| > 2$, let $\gamma = x_1 \cdots x_t$ be a maximal element of $T$. Since $T$ is a Leavitt animal, $x_t = e \in X \in C$ with $|X| \ge 2$. Write $X = \{e_1, e_2, \dots, e_r\}$ with $e_1 = e$, and set $S = T \setminus \{\gamma\}$ and $T_j = S \sqcup \{x_1 \cdots x_{t-1} e_j\}$ for $j \in \{2,\dots,r\}$. Then $S$ is a finite animal (not necessarily Leavitt), each $T_j$ is a finite Leavitt animal, and it holds
$$\Omega_S = \Omega_T \sqcup \bigsqcup_{j=2}^r \Omega_{T_j}.$$
Since $|S| < |T|$, we have completed the induction step.

Statement (iii) implies each cylinder set is clopen, so the proof is concluded.
\end{proof}

The following corollary now follows by standard set-theoretic arguments.
\begin{corollary}\label{cor:algebra-of-sets}
The collection $\calF_0$ of finite disjoint unions of cylinder sets is an algebra: it contains $\Omega(E, C)$ and is closed under finite unions and complements.
\end{corollary}

We now define the  homogeneous measures $\mu_{\lambda, \rho}$ on $\calZ(E,C)$ which are our main objects of interest (Definition~\ref{definition:measure_choices} below).  These measures are constructed by quantifying the edge choices in a finite $(E,C)$-animal $T \in \gotA$.  It is non-trivial to verify that Definition~\ref{definition:measure_choices} does indeed yield a measure; this is established in Theorem~\ref{theorem:pre-measure_measure} below.

\begin{definition}\label{definition:valuation_edges}
For $e \in E^1$ and $\alpha \in \F$ we define
$$\nu_e (\alpha) := \begin{cases} 1\;, & \text{ if } \alpha = x_1 \cdots x_n \text{ with } x_n = e,
\\ 0\;, & \text{ otherwise.}\end{cases}$$
For $T \in \gotA$, the \textit{number of choices of $e$ for $T$} is
$$\mathrm{ch}(e,T) := \sum_{\alpha \in T} \nu_e (\alpha).$$
\end{definition}
Intuitively, $\mathrm{ch}(e, T)$ counts how many times $e$ appears as the right-most edge of a word in $T$.

Let $\rho = (\rho_e)_{e\in E^1}$ where $\rho_e \geq 0$ and $\sum_{e \in X} \rho_e = 1$ for each $X \in C$. We call $\rho$ a set of \textit{edge weights} for $(E,C)$.  Note that this gives a probability measure on each set $X \in C$.

\begin{definition}[Measure on cylinder sets]\label{definition:measure_choices}
Let $\lambda = (\lambda_v)_{v \in E^0}$ be a probability measure on $E^0$ and $\rho = (\rho_e)_{e \in E^1}$ a set of edge weights for $(E,C)$. For a cylinder set $Z \in \calZ(E,C)$:
\begin{enumerate}
\item[a)] If $Z = \emptyset$, define $\mu_{\lambda,\rho}(Z) := 0$;
\item[b)] If $Z = \Omega(E,C)$, define $\mu_{\lambda,\rho}(Z) := 1$.
\item[c)] If $\emptyset \neq Z \subsetneq \Omega(E,C)$, so $Z = \Omega_T$ for $T \in \gotA$ with $T_L \neq \{1\}$ (cf. Lemma~\ref{lemma:nonempty_cylinder}, also Remark~\ref{remark:roots}), define
\begin{equation*}\label{equation:mu-sub-m-definit}
\mu_{\lambda,\rho} (\Omega_T) := \lambda_{\mathrm{base} (T)} \cdot \prod_{e \in E^1} \rho_e^{\ch (e,T)}. 
\end{equation*}
\end{enumerate}

If $\rho_e = 1/{|X_e|}$ for all $e \in E^1$ (where $e \in X_e \in C$), $\rho$ is called the {\textit{uniform} set of edge weights, denoted $\rho = \rho^{u}$, and $\mu_\lambda^u := \mu_{\lambda, \rho^{u}}$ is the {\it uniform measure}. Setting $\ch(X,T) := \sum_{e \in X} \ch(e,T)$, we can express
\begin{equation*}\label{equation:mu-sub-m-definit-equidistributed}
\mu_{\lambda}^u(\Omega_T) := \lambda_{\mathrm{base}(T)} \cdot \prod_{X \in C} |X|^{-\ch(X,T)}.
\end{equation*}}
\end{definition}

\begin{example}\label{example:continuation}
In Example~\ref{example:n=3_m=2} we considered the finite animal based at $v$:
$$T = \{1,x_2,y_1,y_1 x_2^{-1}, y_1 y_2^{-1}, y_1 x_2^{-1} y_2, y_1 y_2^{-1} x_1\}.$$
In this case the choice values of $T$ are $\ch(x_1,T) = \ch(x_2,T) = \ch(y_1,T) = \ch(y_2,T) = 1$ and $\ch(y_3,T) = 0$, and the measure of $\Omega_T$ is
$$\mu_{\lambda,\rho}(\Omega_T) = \lambda_v \cdot \rho_{x_1} \rho_{x_2} \rho_{y_1} \rho_{y_2}.$$
{For uniform weights we have $\rho_{x_i}^u = 1/2$ for $i \in \{1,2\}$ and $\rho_{y_j}^u = 1/3$ for $j \in \{1,2,3\}$, so
$$\mu_{\lambda}^u(\Omega_T) = \lambda_v \cdot \frac{1}{2^2 \cdot 3^2}.$$}
\end{example}

Before demonstrating that Definition~\ref{definition:measure_choices} defines a pre-measure on $\calZ(E,C)$, we must verify that $\mu_{\lambda,\rho}$ is well-defined. This relies on the following properties.

\begin{lemma}\label{lemma:set_function_well_defined}
Let $T, S \in \gotA$ with $\Omega_T = \Omega_S$. Then $\mathrm{base}(T) = \mathrm{base}(S)$, and $\ch(e,T) = \ch(e,S)$ for every $e \in E^1$ with $|X_e| \geq 2$.
\end{lemma}
\begin{proof}
The fact that $\mathrm{base}(T) = \mathrm{base}(S)$ follows from Remark~\ref{remark:roots}(1). By Lemma~\ref{lemma:cylinders_characterization}, $T_L = S_L$, so it suffices to show that $\ch(e,T) = \ch(e,T_L)$ for all $e \in E^1$ such that $|X_e| \ge 2$. This follows immediately from the definitions, since if $T \setminus T_L$ contains a word $x_1 \cdots x_n$ with $x_n = e \in E^1$, then $|X_e| = 1$.
\end{proof}

The preceding lemma already implies our claim.

\begin{corollary}\label{corollary:set_function_well_defined}
The map $\mu_{\lambda,\rho} \colon \calZ(E,C) \to \R^+$ is a well-defined set function.
\end{corollary}

We now devote the final part of the section to show that $\mu_{\lambda,\rho}$ defines a pre-measure using the concept of an \textit{$R$-ball}.

\begin{definition}\label{definition:balls}
For $\xi \in \Omega(E,C)$ and $R \in \N$, the \textit{$R$-ball} $\xi^R$ of $\xi$ is defined by
$$\xi^R := \xi \cap \{ \alpha \in \F \mid |\alpha| \leq R\},$$
where $|\alpha|$ is the reduced word length of $\alpha$. The collection of $R$-balls is denoted $\calB_R(\Omega(E,C))$, or simply $\calB_R$. The set of $R$-balls based at $v \in E^0$ is denoted by $\calB_R(v)$.
\end{definition}

Note that the set $\calB_R$ is finite, and that $\calB_R(v) = \{\xi^R \mid \xi \in \Omega_v\} \subseteq \calB_R$. 
\vspace{2mm}

The next proposition relates the measure of $\Omega_T$ with the measures of all $R$-balls containing $T \in \gotA$.

\begin{proposition}\label{proposition:measure_using_balls}
Fix $v \in E^0$.
\begin{enumerate}
\item[(i)] Let $T \in \gotA$ with base $v$, and fix $R \geq \max\{|\alpha| \mid \alpha \in T\}$. Then the following formula holds:
\begin{equation}\label{equation:measure_sum_balls}
\mu_{\lambda,\rho}(\Omega_T) = \sum_{\substack{B \in \calB_R(v) \\ T \subseteq B}} \mu_{\lambda,\rho} (\Omega_B).
\end{equation}
\item[(ii)] For any $R \in \N$, it holds:
\begin{equation}\label{equation:measure_sum_balls_vertices}
\lambda_v = \sum_{B \in \calB_R(v)} \mu_{\lambda,\rho} (\Omega_B).
\end{equation}
\end{enumerate}
\end{proposition}
\begin{proof}
(i) Extend $T$ to a configuration $\xi$ (Lemma~\ref{lemma:maximal-animals}(b)). Then $\xi^R \in \calB_R(v)$ contains $T$, so the sum in \eqref{equation:measure_sum_balls} is non-empty.

Consider the set
$$\calA_R(T,v) := \left\{F \subseteq \mathbb{F} \mid F \text{ left-convex, } T \subseteq F \text{ and there exists } B \in \calB_R(v) \text{ containing }F\right\},$$
partially ordered by set inclusion. Maximal elements of $\calA_R(T,v)$ are precisely the $R$-balls $B \in \calB_R(v)$ containing $T$.  

We prove by reverse induction that for all $F \in \calA_R(T,v)$, it holds that
\begin{equation}\label{equation:measure_sum_balls-F}
\mu_{\lambda,\rho}(\Omega_F) = \sum_{\substack{B \in \calB_R(v) \\ F \subseteq B}} \mu_{\lambda,\rho}(\Omega_B)\;.
\end{equation}

First, note that Eq.~\eqref{equation:measure_sum_balls-F} holds for maximal elements since if $F = B$ is an $R$-ball containing $T$, then $B$ is the only $R$-ball containing itself.

Fix now a non-maximal element $F \in \calA_R(T,v)$ and assume Eq.~\eqref{equation:measure_sum_balls-F} holds for all $F' \in \calA_R(T,v)$ strictly containing $F$. We must show that Eq.~\eqref{equation:measure_sum_balls-F} holds for $F$.

Take an $R$-ball $B = \xi^R \in \calB_R(v)$ containing $F$. Since $F$ is not maximal, we can choose $\gamma = \alpha x \in \xi^R \setminus F$ with $\alpha\in F$ and $x\in \widehat{E}^1$. Set $F' := F \cup \{\gamma\}^{\downarrow} = F \cup \{\gamma\}$. By construction $F \subsetneq F' \subseteq \xi^R$ and $F' \in \calA_R(T,v)$. The induction hypothesis applied to $F'$ then gives
$$\mu_{\lambda,\rho} (\Omega_{F'}) = \sum_{\substack{B \in \calB_R(v) \\ F' \subseteq B}} \mu_{\lambda,\rho} (\Omega_B).$$
We now distinguish two cases.

\noindent\textbf{Case 1:} $x \in E^{-1}$. Here $\ch(e,F') = \ch(e,F) + \nu_e(\gamma) = \ch(e,F)$ for all $e \in E^1$, so
$$\mu_{\lambda,\rho}(\Omega_F) = \lambda_v \cdot \prod_{e \in E^1} \rho_e^{-\ch(e,F)} = \lambda_v \cdot \prod_{e \in E^1} \rho_e^{-\ch(e,F')} = \mu_{\lambda,\rho}(\Omega_{F'}) = \sum_{\substack{B \in \calB_R(v) \\ F' \subseteq B}} \mu_{\lambda,\rho} (\Omega_B).$$
We observe that, because $\gamma$ ends with a ghost edge, any $R$-ball containing $F$ must also contain $\gamma$, and hence $F'$. Consequently, the set of balls in $\calB_R(v)$ containing $F'$ coincides exactly with the set of balls in $\calB_R(v)$ containing $F$, and so
$$\mu_{\lambda,\rho}(\Omega_F) = \sum_{\substack{B \in \calB_R(v) \\ F' \subseteq B}} \mu_{\lambda,\rho} (\Omega_B) = \sum_{\substack{B \in \calB_R(v) \\ F \subseteq B}} \mu_{\lambda,\rho}(\Omega_B),$$
proving Eq.~\eqref{equation:measure_sum_balls-F}.

\noindent\textbf{Case 2:} $x \in E^1$. Let $X \in C$ be such that $x \in X$. We enumerate $X = \{e_1, \dots ,e_r\}$ with $e_1 := x$. Define $F^{(i)} := F \cup \{\alpha e_i\}$ for $i \in \{1,\dots,r\}$, and note that $F^{(1)} = F'$. Clearly $\alpha e_i \notin F$ for $i \in \{2, \dots, r\}$ (if it were true, then $\alpha x$ and $\alpha e_i$ would be two elements in $F' \subseteq \xi^R$, contradicting the fact that $\xi^R$ is a finite animal). It follows that, for all $i \in \{1,\dots,r\}$, $F^{(i)} \in \calA_R(T,v)$ and strictly contains $F$, so we can use our induction hypothesis:
$$\mu_{\lambda,\rho} (\Omega_{F^{(i)}}) = \sum_{\substack{B \in \calB_R(v) \\ F^{(i)} \subseteq B}} \mu_{\lambda,\rho} (\Omega_B).$$
Observe that
\begin{equation}\label{equation:decomposition_for_balls}
\{B \in \calB_R(v) \mid F \subseteq B\} = \bigsqcup_{i=1}^r \{B \in \calB_R(v) \mid F^{(i)} \subseteq B\}.
\end{equation}
Indeed, take $B = \xi^R \in \calB_R(v)$ containing $F$. Then $F \subseteq B \subseteq \xi$, so $\alpha \in \xi$. Then the local configuration $\xi_{\alpha}$ must contain exactly one element from the colour $X$, namely $e_i \in \xi_{\alpha}$ for some $i \in \{1,\dots,r\}$. Then $\alpha e_i \in \xi$, and $F^{(i)} \subseteq \xi$. This implies that $F^{(i)} \subseteq \xi^R = B$, as required. The reverse inclusion is clear since $F \subseteq F^{(i)}$ for all $i \in \{1,\dots,r\}$. Finally, the disjointness of the right-hand side union follows from the fact that local configurations of configurations $\xi$ must contain exactly one element from each colour $Y \in C$.

Eq.~\eqref{equation:decomposition_for_balls} then gives
$$\sum_{\substack{B \in \calB_R(v) \\ F \subseteq B}} \mu_{\lambda, \rho} (\Omega_B) = \sum_{i=1}^r \sum_{\substack{B \in \calB_R(v) \\ F^{(i)} \subseteq B}}  \mu_{\lambda, \rho} (\Omega_B) = \sum_{i=1}^r \mu_{\lambda,\rho}(\Omega_{F^{(i)}}).$$
Since $\ch(e_i,F^{(i)}) = \ch(e_i,F) + 1$ and $\ch(f,F^{(i)}) = \ch(f,F)$ for $f \neq e_i$, we compute
\begin{align*}
\sum_{i=1}^r \mu_{\lambda,\rho} (\Omega_{F^{(i)}}) & = \sum_{i=1}^r \lambda_{\mathrm{base}(F^{(i)})} \cdot \prod_{f \in E^1} \rho_f^{\ch(f,F^{(i)})} \\
& = \lambda_{\mathrm{base}(F)} \cdot  \sum_{i=1}^r \rho_{e_i} \cdot \prod_{f\in E^1} \rho_f^{\ch(f,F)} \\
& = \lambda_{\mathrm{base}(F)} \cdot \prod_{f\in E^1} \rho_f ^{\ch (f, F)} = \mu_{\lambda,\rho} (\Omega_F).
\end{align*}
This completes the induction step.

Taking $F = T$ yields Eq.~\eqref{equation:measure_sum_balls}.

(ii) If $C_v \neq \emptyset$ then
$$\sum_{e \in X} \mu_{\lambda,\rho}(\Omega_{\{1,e\}}) = \sum_{e \in X} \lambda_v \cdot \rho_e = \lambda_v$$
for any $X \in C_v$, and part (i) applied to $T = \{1,e\}$, for each $e\in X$, yields
$$\sum_{e \in X} \sum_{\substack{B \in \calB_R(v) \\ e \in B}} \mu_{\lambda,\rho}(\Omega_B) = \lambda_v.$$
Eq.~\eqref{equation:measure_sum_balls_vertices} then follows since
\begin{equation}\label{equation:decomposition_for_balls_2}
\calB_R(v) = \bigsqcup_{e \in X} \{B \in \calB_R(v) \mid e \in B\}
\end{equation}
for any $X \in C_v$, whose proof is completely analogous to the proof of Eq.~\eqref{equation:decomposition_for_balls}. If $C_v = \emptyset$ but $s^{-1}(v) \neq \emptyset$, then
$$\mu_{\lambda,\rho}(\Omega_{\{1,e^{-1}\}}) = \lambda_v$$
for any $e \in s^{-1}(v)$, and once again we apply part (i) to $T = \{1,e^{-1}\}$ together with the fact that any $R$-ball must contain $(s^{-1}(v))^{-1}$.
\end{proof}

We can now show $\sigma$-additivity of $\mu_{\lambda,\rho}$ and state the main result of this section.

\begin{theorem}\label{theorem:pre-measure_measure}
The set function $\mu_{\lambda,\rho} \colon \calZ(E,C) \to \R^+$ satisfies:
\begin{enumerate}
\item[(1)] $\mu_{\lambda,\rho}(\emptyset) = 0$;
\item[(2)] $\mu_{\lambda,\rho}$ satisfies finite additivity: if $Z = \bigsqcup_{i=1}^n Z_i$ in $\calZ(E,C)$, then
$$\mu_{\lambda,\rho}(Z) = \sum_{i=1}^n \mu_{\lambda,\rho}(Z_i);$$
\item[(3)] $\mu_{\lambda,\rho}$ satisfies $\sigma$-additivity: if $Z = \bigsqcup_{i=1}^{\infty}Z_i$ in $\calZ(E,C)$, then
$$\mu_{\lambda,\rho}(Z) = \sum_{i=1}^{\infty} \mu_{\lambda,\rho}(Z_i).$$
\end{enumerate}
Consequently, $\mu_{\lambda,\rho}$ extends uniquely to a probability measure on $\sigma(\calZ(E,C))$.
\end{theorem}
\begin{proof}
(1) follows by definition. To show (2) we only need to consider the case $Z \neq \emptyset$ and we can assume that $Z_i \neq \emptyset$ for all $i \in \{1, \dots, n\}$. First suppose that $Z = \Omega_T \neq \Omega(E,C)$ with $T \in \gotA$. This implies that $Z_i = \Omega_{T_i} \neq \Omega(E,C)$ with $T_i \in \gotA$ for all $i \in \{1, \dots, n\}$. From Remark~\ref{remark:roots}(1) we have that $\mathrm{base}(T) = \mathrm{base}(T_i)$ for all $i \in \{1, \dots, n\}$ and we denote this common vertex by $v$. The result follows immediately from the equality
\begin{equation}\label{equation:decomposition_for_balls_3}
\left\{B \in \calB_R(v) \mid T \subseteq B \right\} = \bigsqcup_{i=1}^n \left\{B \in \calB_R(v) \mid T_i \subseteq B\right\},
\end{equation}
which holds for $R \geq \max\{|\alpha| \mid \alpha \in T \cup T_1 \cup \cdots \cup T_n\}$, and applying Proposition~\ref{proposition:measure_using_balls}(ii) twice. The proof of Eq.~\eqref{equation:decomposition_for_balls_3} is direct and we omit it (note the similarity of Eqs.~\eqref{equation:decomposition_for_balls_3} and \eqref{equation:decomposition_for_balls}).

We now suppose that $Z = \Omega(E,C) = \bigsqcup_{v \in E^0} \Omega_v$. We can assume without loss of generality that $Z_i = \Omega_{T_i} \neq \Omega(E,C)$ with $T_i \in \gotA$ for all $i \in \{1, \dots, n\}$. Thus
$$\bigsqcup_{v \in E_0} \Omega_v = Z = \bigsqcup_{i=1}^n \Omega_{T_i},$$
and so $\Omega_v = \bigsqcup_{\{i \mid \mathrm{base}(T_i) = v\}} \Omega_{T_i}$ for all $v \in E^0$. Using that, for large $R$, the following equality holds:
\begin{equation}\label{equation:decomposition_for_balls_4}
\calB_R(v) = \bigsqcup_{\{i \mid v_i = v\}} \{B \in \calB_R(v) \mid T_i \subseteq B\},
\end{equation}
an application of Proposition~\ref{proposition:measure_using_balls}(ii) yields the result:
\begin{align*}
\mu_{\lambda,\rho}(Z) & = 1 = \sum_{v \in E^0} \lambda_v \\
& = \sum_{v \in E^0} \sum_{B \in \calB_R(v)} \mu_{\lambda,\rho}(\Omega_B) \\
& = \sum_{i=1}^n \sum_{\substack{B \in \calB_R(v) \\ T_i \subseteq B}} \mu_{\lambda,\rho}(\Omega_B) \\
& = \sum_{i=1}^n \mu_{\lambda,\rho}(\Omega_{T_i}) = \sum_{i=1}^n \mu_{\lambda,\rho}(Z_i).
\end{align*}

(3) By Proposition~\ref{proposition:cylinders_semiring}, any cylinder set is compact. Thus there exists $N \in \N$ such that $Z = \bigsqcup_{i=1}^N Z_i$, and consequently $Z_i = \emptyset$ for all $i > N$. So $\sigma$-additivity of $\mu_{\lambda,\rho}$ follows from finite additivity of $\mu_{\lambda,\rho}$.

As $\mu_{\lambda, \rho}(\Omega(E,C)) = 1$, the last assertion now follows from applying Carathéodory's Extension Theorem \cite[Theorem 1.3.10]{Ash2000} to the algebra $\calF_0$ of finite disjoint unions of cylinder sets, since $\sigma(\calF_0) = \sigma(\calZ(E, C))$ (recall Corollary~\ref{cor:algebra-of-sets}).
\end{proof}

\subsection{Uniqueness of homogeneous measures}\label{section_4.2:uniqueness}

In this subsection, we establish a uniqueness result for the measure $\mu_{\lambda,\rho}$ constructed in Section~\ref{section_4.1:construction}. To this end, we introduce the notion of \textit{$\rho$-homogeneity}, which characterizes $\mu_{\lambda,\rho}$ uniquely among all probability measures on $\Omega(E,C)$.

\begin{definition}\label{definition:homogeneous}
Let $\rho = (\rho_e)_{e \in E^1}$ be a set of edge weights for $(E,C)$, and let $\mu$ be a measure on $\Omega(E,C)$. We say that $\mu$ is \textit{$\rho$-homogeneous} if for any finite $(E,C)$-animal $T$ and any maximal element $\gamma = \alpha e \in T$ with $e \in E^1$,
$$\mu(\Omega_T) = \rho_e \cdot \mu(\Omega_{T \setminus \gamma}).$$
Here, $T \setminus \gamma := T \setminus \{\gamma\}$ if $T \neq \{1,e\}$, and $T \setminus \gamma = \{\mathrm{base}(T)\} = \{r(e)\}$ when $T = \{1,e\}$ (and $\gamma = e$).
\end{definition}

Note that if $\mu$ is a $\rho$-homogeneous measure, then $\mu\left(\Omega_{e^\downarrow}\right) = \mu(\Omega_{r(e)}) \cdot \rho_e$ for every $e \in E^1$.

We can now state our uniqueness result.

\begin{proposition}\label{proposition:uniqueness-of-mu-m}
Let $(E,C)$ be a finite separated graph, let $\lambda = (\lambda_v)_{v \in E^0}$ be a probability measure on $E^0$, and let $\rho = (\rho_e)_{e \in E^1}$ be a set of edge weights for $(E,C)$. There is at most one $\rho$-homogeneous measure $\mu$ on $\Omega(E,C)$ satisfying
$$\mu(\Omega_v) = \lambda_v \quadtext{and} \mu(\Omega_{e^\downarrow }) = \lambda_{r(e)} \cdot \rho _e$$
for all $v \in E^0$ and $e \in E^1$.
\end{proposition}
\begin{proof}
Suppose $\mu_1$ and $\mu_2$ are two $\rho$-homogeneous measures on $\Omega(E,C)$ such that $\mu_1(\Omega_v)= \lambda_v = \mu_2(\Omega_v)$ for all $v \in E^0$ and $\mu_1(\Omega_{e^\downarrow}) = \lambda_{r(e)} \cdot \rho_e = \mu_2(\Omega_{e^\downarrow})$ for all $e \in E^1$. Then $\mu_1$ and $\mu_2$ agree on all sets $\Omega_T$, where $|T| \le 2$. An easy inductive argument, using that both $\mu_1$ and $\mu_2$ are $\rho$-homogeneous, shows that they agree on all sets $\Omega_T$ for a finite left-convex subset $T$ of $\F$.

Since the semiring of cylinder sets $\calZ(E,C)$ generates the $\sigma$-algebra $\sigma(\calZ(E,C))$, the uniqueness part of Carathéodory's Extension Theorem (\cite[Theorem 1.3.10]{Ash2000}) implies $\mu_1 = \mu_2$. 
\end{proof}

Combining Theorem~\ref{theorem:pre-measure_measure} and Proposition~\ref{proposition:uniqueness-of-mu-m}, we obtain existence and uniqueness of homogeneous measures:

\begin{theorem}\label{theorem:existence-and-uniqueness-of-mu-m}
Let $(E,C)$ be a finite separated graph, let $\lambda = (\lambda_v)_{v\in E^0}$ be a probability measure on $E^0$, and let $\rho = (\rho_e)_{e \in E^1}$ be a set of edge weights for $(E,C)$. Then there exists a unique $\rho$-homogeneous measure $\mu$ on $\Omega(E,C)$ satisfying
$$\mu(\Omega_v) = \lambda_v \quadtext{and} \mu(\Omega_{e^\downarrow }) = \lambda_{r(e)} \cdot \rho _e$$
for all $v \in E^0$ and $e \in E^1$. This measure is precisely $\mu_{\lambda,\rho}$.

In particular, for a fixed set of edge weights $\rho$, the simplex of $\rho$-homogeneous measures on $\Omega(E,C)$ is a classical finite-dimensional simplex.
\end{theorem}
\begin{proof}
By Theorem~\ref{theorem:pre-measure_measure}, $\mu_{\lambda,\rho}$ is a well-defined measure on $\Omega(E,C)$, satisfying $\mu_{\lambda,\rho}(\Omega_v) = \lambda_v$ for all $v \in E^0$ and $\mu_{\lambda,\rho}(\Omega_{e^\downarrow}) = \lambda_{r(e)} \cdot \rho_e$ for all $e \in E^1$.

To verify $\rho$-homogeneity, let $T$ be a finite animal and $\gamma = \alpha e \in \max(T)$ with $e \in E^1$. We have $\ch(e,T) = \ch(e,T \setminus \gamma)+1$, while $\ch(f,T) = \ch(f,T \setminus \gamma)$ for all $f \neq e$. Therefore,
\begin{align*}
\mu_{\lambda,\rho}(\Omega_{T}) & = \lambda_{\mathrm{base}(T)} \cdot \prod_{f \in E^1} \rho_f^{\ch(f,T)} \\
& = \rho_e \cdot \left( \lambda_{\mathrm{base}(T \setminus \gamma)} \cdot \prod_{f \in E^1} \rho_f^{\ch (f,T \setminus \gamma)} \right) \\
& = \rho_e \cdot \mu_{\lambda,\rho}(\Omega_{T\setminus \gamma}).
\end{align*}
This proves that $\mu_{\lambda,\rho}$ is $\rho$-homogeneous. Uniqueness follows directly from Proposition~\ref{proposition:uniqueness-of-mu-m}. The final claim follows because any $\rho$-homogeneous measure $\mu$ is uniquely determined by its values $\lambda_v = \mu(\Omega_v)$ on the finite set $E^0$.
\end{proof}

\begin{remark}\label{remark:many-more-measures}
The simplex of Borel probability measures $M_1(\Omega(E,C))$, which is the state space of $C(\Omega(E,C))$, is typically infinite-dimensional and contains many measures that are not $\rho$-homogeneous for any set of edge weights $\rho$. For instance, Dirac measures $\delta_{\xi}$ associated with individual configurations $\xi \in \Omega(E,C)$ are generally not $\rho$-homogeneous for any choice of $\rho$, except in degenerate cases such as when $E$ consists of a single loop (where $\Omega(E,C)$ is a singleton and $M_1(\Omega(E,C))$ is trivial).
\end{remark}

\subsection{Quasi-invariance of homogeneous measures}\label{section_4.3:quasi-invariant}

We now turn to analysing when the measure $\mu_{\lambda,\rho}$ satisfies the quasi-invariance property introduced in Section~\ref{section_2.3:KMS_states}. In our setting, $e^{-\beta \, \mathfrak{c}}$-quasi-invariance is equivalent to the identity
\begin{equation}\label{equation:quasi-mu}
\mu\left(\Omega_{\alpha \cdot T}\right) = c_{\alpha}^{-\beta} \, \mu\left(\Omega_T\right)
\end{equation}
holding for all $\alpha \in \F \setminus \{1\}$ and all finite animals $T \in \gotA$ containing  $\alpha^{-1}$. We will refer to this property as $c^{-\beta}$-quasi-invariance, and we call $\mu$ a \textit{$c^{-\beta}$-quasi-invariant} measure.

Before stating the main theorem, we recall key structural properties of separated graphs.
    
\begin{definition}[{\cite[Definition 4.4]{AL2018},\cite[Definition 6.3]{AG2012}}]\label{definition:hereditary-C-saturated}
Let $(E, C)$ be a finitely separated graph. A subset $H \subseteq E^0$ is said to be:
\begin{enumerate}
\item[a)] \textit{Hereditary} if, for any $e \in E^1$, $r(e) \in H$ implies $s(e) \in H$.
\item[b)] \textit{$C$-saturated} if, for any $v \in E^0$ and $X \in C_v$, $s(X) \subseteq H$ implies $v \in H$.
\end{enumerate}
We denote by $\calH(E,C)$ the lattice of hereditary $C$-saturated subsets of $E^0$.
\end{definition}

Given $H \in \calH(E,C)$, we can form a \textit{quotient separated graph} $(E/H,C/H)$ \cite{AG2012, AL2018}. We have $(E/H)^0 := E^0 \setminus H$ and $(E/H)^1 := \{e \in E^1 \mid s(e) \notin H\}$. For $X \in C$, set $X/H := \{e \in X \mid s(e) \notin H\}$. For $v \in (E/H)^0$, $(C/H)_v := \{X/H \mid X \in C_v\}$ forms a partition of $r^{-1}_{(E/H)^0}(v)$, and $C/H := \bigsqcup_{v \in (E/H)^0} (C/H)_v$.

Let $I(H)$ be the closed two-sided ideal of $\calO(E,C)$ generated by the projections $v \in H$. It can be shown (using \cite[Proposition 9.1]{AE2014} and \cite[Theorem 5.5]{AL2018}) that  $\calO(E,C)/I(H) \cong \calO(E/H,C/H)$. Consequently, the quotient $\calO(E,C)/I(H)$ can also be interpreted as the partial crossed product $C(\Omega(E/H,C/H)) \rtimes \F((E/H)^1) \cong C(\Omega(E/H,C/H)) \rtimes_{\theta|^{\ast}} \F$, where $\Omega(E/H,C/H)$ is identified with the closed invariant subspace of $\Omega(E,C)$ consisting of all configurations $\xi \in \Omega(E,C)$ with base not belonging to $H$ such that $s(\alpha) \notin H$ for all non-trivial $\alpha \in \xi$, and $\theta|$ is the restriction of the partial action $\theta$ to $\Omega(E/H,C/H)$. 

We can now state and prove the main result of this section, which provides sufficient conditions for the existence of a quasi-invariant measure on $\Omega(E,C)$.

\begin{theorem}\label{theorem:main-result}
Let $(E,C)$ be a finite separated graph, let $c \colon E^1 \to (0,+\infty)$ be a colour function, and let $\lambda = (\lambda_v)_{v \in E^0}$ be a probability measure on $E^0$. Fix $\beta \in \R$.

There exists a set of edge weights $\rho$ for $(E,C)$ such that $\mu_{\lambda,\rho}$ is $c^{-\beta}$-quasi-invariant if and only if $\lambda $ satisfies 
\begin{equation}\label{equation:main-condition}
\lambda_{v} = c_X^{-\beta} \, \sum_{e \in X} \lambda_{s(e)}\quad \text{for all } v\in r(E^1) \text{ and } X\in C_v \;.
\end{equation}
In this case, $\rho$ is uniquely determined by the formula
\begin{equation}\label{equation:formula-for-rhoe}
\rho_e = c_e^{-\beta} \, \frac{\lambda_{s(e)}}{\lambda_{r(e)}}
\end{equation}
except for those edges $e$ where  $e \in X \in C_v$ and $\lambda_v = 0$, on which we can take $ \{ \rho_e \mid e \in X \}$ to be an arbitrary probability measure on $X$.
\end{theorem}
\begin{proof}
Suppose first that $\mu_{\lambda,\rho}$ is $c^{-\beta}$-quasi-invariant for a set of edge weights $\rho$. Let $X \in C_v$ for $v \in E^0$. For each $e \in X$, quasi-invariance yields
\begin{equation}\label{eq:equivariant}
\lambda_{r(e)} \cdot \rho_e = \mu_{\lambda,\rho}(\Omega_{\{1,e\}}) = \mu_{\lambda,\rho}(\Omega_{e \cdot \{1,e^{-1}\}})= c_e^{-\beta} \mu_{\lambda,\rho}(\Omega_{\{1,e^{-1}\}}) = c_X^{-\beta} \lambda_{s(e)}.
\end{equation}
Summing up Eq.~\eqref{eq:equivariant} over all $e \in X$ (and noting $\sum_{e \in X} \rho_e = 1$) immediately yields Eq.~\eqref{equation:main-condition}.

Conversely, suppose Eq.~\eqref{equation:main-condition} holds for all $v \in E^0$ and $X \in C_v$. We first suppose that $\lambda_v \neq 0$ for all  $v \in E^0$. Observe that, under this condition, there is a unique set of edge weights $\rho$ that possibly makes the measure $\mu_{\lambda,\rho}$ quasi-invariant. Indeed, if $\mu_{\lambda,\rho}$ is $c^{-\beta}$-quasi-invariant, Eq.~\eqref{eq:equivariant} forces Eq.~\eqref{equation:formula-for-rhoe} to hold. Hence we take the set of edge weights $ \rho = (\rho_e)_{e \in E^1}$ determined by Eq.~\eqref{equation:formula-for-rhoe}. Note that $\sum_{e \in X} \rho_e = 1$ for all $X \in C$ follows directly from Eq.~\eqref{equation:main-condition}.

By Proposition~\ref{proposition:uniqueness-of-mu-m}, $\mu_{\lambda,\rho}$ is the unique $\rho$-homogeneous measure satisfying $\mu_{\lambda,\rho}(\Omega_v) = \lambda_v$ for all $v \in E^0$ and $\mu_{\lambda,\rho}(\Omega_{\{1,e\}}) = \lambda_{r(e)} \cdot \rho_e$ for all $e \in E^1$. To check $c^{-\beta}$-quasi-invariance, we verify Eq.~\eqref{equation:quasi-mu} using induction on $|T|$. The base case $|T| = 2$ is given by Eq.~\eqref{equation:formula-for-rhoe}. Now assume $|T| > 2$ and that Eq.~\eqref{equation:quasi-mu} holds all finite animals $T'$ with $|T'| < |T|$.

Let $\alpha \in \F \setminus \{1\}$ with $\alpha^{-1} \in T$. Choose a maximal element $\gamma = \gamma_1 x \in \max(T)$, and set $T' := T \setminus \{\gamma\}$, which is a finite animal such that $|T'| < |T|$. There are various cases to consider.

First assume $\alpha^{-1} \neq \gamma$. Then $\alpha^{-1} \in T'$, and $\alpha \cdot \gamma$ is maximal in $\alpha \cdot T$. Write $\alpha^{-1} = \alpha_1 \alpha_2$ and $\gamma_1 = \alpha_1 \gamma_2$, where $\alpha_1$ is their longest common left-most subpath. Then $\alpha \cdot \gamma = \alpha_2^{-1} \gamma_2 x \in \max(\alpha \cdot T)$. If $x = e \in E^1$, by $\rho$-homogeneity, the induction hypothesis, and 
Eq.~\eqref{equation:formula-for-rhoe}:
$$\mu_{\lambda,\rho}(\Omega_{\alpha \cdot T}) = \rho_e \cdot \mu_{\lambda,\rho}(\Omega_{\alpha \cdot T'}) = c_{\alpha}^{-\beta} \, \rho_e \, \mu_{\lambda,\rho}(\Omega_{T'}) = c_{\alpha}^{-\beta} \mu_{\lambda,\rho}(\Omega_{T}).$$
If $x = e^{-1}$ with $e \in E^1$, by the induction hypothesis:
$$\mu_{\lambda,\rho}(\Omega_{\alpha \cdot T}) = \mu_{\lambda,\rho}(\Omega_{\alpha \cdot T'})  = c_{\alpha}^{-\beta} \mu_{\lambda,\rho}(\Omega_{T'}) = c_{\alpha}^{-\beta} \mu_{\lambda,\rho}(\Omega_{T}).$$

Finally assume $\alpha^{-1} = \gamma = \gamma_1 x$. If $x = e \in E^1$, then $c_{\alpha}^{-\beta} = c_e^{\beta} \, c_{\gamma_1}^{\beta}$ and $\ch(f,\alpha \cdot T) = \ch(f,\gamma_1^{-1} \cdot T')$ for all $f \in E^1$. We compute:
\begin{align*}
\mu_{\lambda,\rho}(\Omega_{\alpha \cdot T}) & = \lambda_{\mathrm{base}(\alpha \cdot T)} \cdot \prod_{f \in E^1} \rho_f^{\ch(f,\alpha \cdot T)} \\
& = \frac{\lambda_{s(e)}}{\lambda_{r(e)}} \cdot \lambda_{r(e)} \cdot \prod_{f \in E^1} \rho_f^{\ch(f,\gamma_1^{-1}\cdot T')} \\
& = \frac{\lambda_{s(e)}}{\lambda_{r(e)}} \cdot \mu_{\lambda,\rho}(\Omega_{\gamma_1^{-1}\cdot T'}) \\
& \overset{\mathrm{IH}}{=} \frac{\lambda_{s(e)}}{\lambda_{r(e)}} \cdot c_{\gamma_1}^{\beta} \cdot \mu_{\lambda,\rho}(\Omega_{T'}) \\
& \overset{\eqref{equation:formula-for-rhoe}}{=} c_e^{\beta} \cdot \rho_e \cdot c_{\gamma_1}^{\beta} \cdot \mu_{\lambda,\rho}(\Omega_{T'}) \\
& = c_{\alpha}^{-\beta} \mu_{\lambda,\rho}(\Omega_{T}). 
\end{align*}
If $x = e^{-1}$ with $e \in E^1$, then $c_{\alpha}^{-\beta} = c_e^{-\beta} \, c_{\gamma_1}^{\beta}$, $\ch(e,\alpha \cdot T) = \ch(e,\gamma_1^{-1} \cdot T') + 1$ and $\ch(f,\alpha \cdot T) = \ch(f,\gamma_1^{-1} \cdot T')$ for all $f \neq e$. We compute:
\begin{align*}
\mu_{\lambda,\rho}(\Omega_{\alpha \cdot T}) & = \lambda_{\mathrm{base}(\alpha \cdot T)} \cdot \prod_{f \in E^1} \rho_f^{\ch(f,\alpha \cdot T)} \\
& = \frac{\lambda_{r(e)}}{\lambda_{s(e)}} \cdot \lambda_{s(e)} \cdot \rho_e \cdot \prod_{f \in E^1} \rho_f^{\ch(f,\gamma_1^{-1}\cdot T')} \\
& \overset{\eqref{equation:formula-for-rhoe}}{=} c_e^{-\beta} \cdot \mu_{\lambda,\rho}(\Omega_{\gamma_1^{-1}\cdot T'}) \\
& \overset{\mathrm{IH}}{=} c_e^{-\beta} \cdot c_{\gamma_1}^{\beta} \cdot \mu_{\lambda,\rho}(\Omega _{T'}) \\
& = c_{\alpha}^{-\beta} \mu_{\lambda,\rho}(\Omega_{T}).
\end{align*}
This completes the proof for non-zero $\lambda_v$.

We now deal with the case where some $\lambda_v=0$. In this case the set
$$H:= \{v \in E^0 \mid \lambda_v = 0\}$$
is non-empty, and by Eq.~\eqref{equation:main-condition} $H$ is hereditary and $C$-saturated. Indeed, if $\lambda_{r(e)} = 0$ for some $e \in E^1$, then Eq.~\eqref{equation:main-condition} implies that $\lambda_{s(e)} = 0$, showing that $H$ is hereditary. Similarly, if $\lambda_{s(e)} = 0$ for all $e \in X$, where $X \in C$, then Eq.~\eqref{equation:main-condition} implies that $\lambda_{r(X)} = 0$, showing that $H$ is $C$-saturated. Thus $H \in \calH(E,C)$.

Now observe that, if we aim to construct an $c^{-\beta}$-quasi-invariant measure $\mu_{\lambda,\rho}$, then Eq.~\eqref{equation:formula-for-rhoe} must hold for any edge $e \in E^1$ such that $s(e) \notin H$ (which implies $r(e) \notin H$). Hence $\rho_e$ is completely determined for those edges. On the other hand, if $\lambda_{s(e)} = 0$ and $\lambda _{r(e)} \ne 0$ (so that $s(e) \in H$ but $r(e) \notin H$), then $\rho_e = 0$ again by Eq.~\eqref{equation:formula-for-rhoe}. However, the scalars $\rho_e$ are undetermined when both $s(e)$ and $r(e)$ belong to $H$. This is not a problem because the measure $\mu_{\lambda,\rho}$ is independent of the values of $\rho_e$ whenever $s(e), r(e) \in H$.

Hence we set $\rho = (\rho_e)_{e \in E^1}$, where $\rho_e$ is determined by Eq.~\eqref{equation:formula-for-rhoe}  whenever $\lambda_{r(e)} \ne 0$, and $\{\rho_e \mid e \in X\}$ is chosen to be an arbitrary, fixed probability measure on $X$ whenever $r(X) \in H$. Again, Eq.~\eqref{equation:main-condition} guarantees that $\rho$ is a valid set of edge weights for $(E,C)$.

Observe that $\lambda' := (\lambda_v)_{v \in (E/H)^0}$ is a probability measure on $(E/H)^0$ with $\lambda'_v \neq 0$ for all $v \in (E/H)^0$. Moreover, $\rho' := (\rho_e)_{e \in (E/H)^1}$ is a set of edge weights for $(E/H,C/H)$. By the above computations, the measure $\mu_{\lambda',\rho'}$ is a $c^{-\beta}$-quasi-invariant measure on $\Omega(E/H,C/H)$. Since $\Omega(E/H,C/H)$ is identified with a closed subset of $\Omega(E,C)$, we can define a probability measure $\mu$ on $\Omega(E,C)$ by
$$\mu(B) := \mu_{\lambda',\rho'} (B\cap \Omega(E/H,C/H))$$
for each $B \in \sigma(\calZ(E,C))$. The measure $\mu$ is easily seen to be $\rho$-homogeneous and $c^{-\beta}$-quasi-invariant, simply because $\mu(\Omega_T) = 0$ for any animal $T \in \gotA$ for which $s(\alpha) \in H$ for some non-trivial $\alpha \in T$. Since $\mu(\Omega_v) = \lambda_v$ for all $v \in E^0$ and $\mu(\Omega_{e^\downarrow}) = \rho_e \cdot \lambda_{r(e)}$ for all $e \in E^1$, Proposition~\ref{proposition:uniqueness-of-mu-m} implies that $\mu = \mu_{\lambda,\rho}$. It follows that $\mu_{\lambda,\rho}$ is $c^{-\beta}$-quasi-invariant, as desired.
\end{proof}

\begin{example}\label{example:finite_configurations}
As an illustration of the measure on a finite configuration space, we consider Example~\ref{examples:extreme}~(ii). Take a probability measure $\lambda$ on $E^0=\{v,w_{11},w_{12},w_{21},w_{22}\}$.  Using the notation from that example, for the configurations based at $v$ we have:
$$\mu_{\lambda,\rho}(\{\xi^{(v;i,j)}\}) = \mu_{\lambda,\rho}\left(\Omega_{\{1, x_i, y_j\}}\right) = \lambda_v \cdot \rho_{x_i} \, \rho_{y_j} \quadtext{for} i,j \in \{1,2\}.$$
For the configurations based at the source vertices, we obtain:
$$\mu_{\lambda,\rho}(\{\xi^{(w_{1j};k)}\}) = \mu_{\lambda,\rho}\left(\Omega_{\{x_j^{-1} y_k\}^{\downarrow}}\right) = \lambda_{w_{1j}} \cdot \rho_{y_k}$$
and
$$\mu_{\lambda,\rho}(\{\xi^{(w_{2j};k)}\}) = \mu_{\lambda,\rho}\left(\Omega_{\{y_j^{-1} x_k\}^{\downarrow}}\right) = \lambda_{w_{2j}} \cdot \rho_{x_k}$$
for $j,k \in \{1,2\}$.

Setting $c_1 := c_{x_i}$ and $c_2 := c_{y_j}$, Eq~\eqref{equation:main-condition} simplifies to:
$$\lambda_v = c_1^{-\beta} (\lambda_{w_{11}} + \lambda_{w_{12}}) = c_2^{-\beta}(\lambda_{w_{21}} + \lambda_{w_{22}}).$$
The probability measures $\lambda$ satisfying this system form a continuum parametrized by:
$$\lambda_v = \frac{1}{1+c_1^{\beta} + c_2^{\beta}}, \quad \lambda_{w_{11}} + \lambda_{w_{12}} = \frac{c_1^{\beta}}{1+c_1^{\beta} + c_2^{\beta}} \quadtext{and} \lambda_{w_{21}} + \lambda_{w_{22}} = \frac{c_2^{\beta}}{1+c_1^{\beta} + c_2^{\beta}}.$$

It is not hard to see that not every $c^{-\beta}$-quasi-invariant measure on $\Omega(E,C)$ is homogeneous. For example, define $\mu$ by
$$\mu(\{\xi^{(v;i,i)}\}) := \frac{1}{2(1 + c_1^{\beta} + c_2^{\beta})}, \quad \mu(\{\xi^{(v;i,j)}\}) := 0 \quadtext{for} i \neq j,$$
and
$$\mu(\{\xi^{(w_{1i};j)}\}) = c_1^{\beta} \cdot \mu(\{\xi^{(v;i,j)}\}), \quad \mu(\{\xi^{(w_{2j};i)}\}) = c_2^{\beta} \cdot \mu(\{\xi^{(v;i,j)}\}),\quadtext{for} i,j.$$
Then $\mu$ is $c^{-\beta}$-quasi-invariant, but fails homogeneity: if $\mu$ were $\rho$-homogeneous, then
$$\mu(\Omega_{\{1, x_1, y_1\}}) = \rho_{y_1} \cdot \mu(\Omega_{\{1, x_1\}} )  = \rho_{y_1} \cdot (\mu(\Omega_{\{ 1, x_1, y_1\}}) + \mu(\Omega_{\{1, x_1, y_2\}})) = \rho_{y_1} \cdot \mu(\Omega_{\{ 1, x_1, y_1\}}).$$
Since $\mu(\Omega_{\{1, x_1, y_1\}}) \neq 0$, this requires $\rho_{y_1} = 1$. Similarly, $\rho_{y_2} = 1$, contradicting $\rho_{y_1} + \rho_{y_2} = 1$. \end{example}

\section{Fields of states with respect to the measure \texorpdfstring{$\mu_{\lambda,\rho}$}{}}\label{section_5:fields_of_states}

In this section, we first construct a class of $\mathrm{KMS}_\beta$ states on the tame $C^*$-algebra $\calO(E,C)$ for the
coloured dynamics of Definition~\ref{definition:coloured_dynamics} using Neshveyev's Theorem~\ref{theorem:neshveyev}. By Proposition~\ref{proposition:extension_KMS_quotients}, these states can be lifted to $\mathrm{KMS}_\beta$ states on the universal separated graph $C^*$-algebra $C^*(E,C)$. We then determine a condition under which a homogeneous quasi-invariant measure yields a unique KMS state on $\calO (E,C)$ (see Theorem~\ref{teo:main}).

We call the KMS$_{\beta}$ states which arise from homogeneous quasi-invariant measures {\em homogeneous} KMS$_{\beta}$ states (see Definition~\ref{definition:homogeneousKMS} below).
To state this definition, we introduce a bit more of notation and terminology, which will be useful in the sequel.
 
\begin{notation}
\label{notation:quasi-invariant-homogeneous}
Let $(E,C)$ be a finite separated graph equipped with a colour function $c \colon E^1 \to (0,+\infty)$, and fix $\beta \in \R$. We say that a $c^{-\beta}$-quasi-invariant measure $\mu$ on $\Omega (E,C)$ is {\it homogeneous} if $\mu = \mu_{\lambda,\rho}$ for a probability measure $\lambda$ on $E^0$ and a set of edge weights $\rho$ for $(E,C)$.

Note that when $\mu$ is homogeneous, $\lambda$ is completely determined, since $\lambda_v= \mu (\Omega _v)$, and satisfies \eqref{equation:main-condition}
by Theorem~\ref{theorem:main-result}.  

Conversely, as shown in Theorem~\ref{theorem:main-result}, any probability measure $\lambda$ on $E^0$ satisfying \eqref{equation:main-condition} determines a unique homogeneous $c^{-\beta}$-quasi-invariant measure $\mu = \mu_{\lambda}$ on $\Omega (E,C)$, namely $\mu_{\lambda} = \mu_{\lambda,\rho}$ where $\rho$ is any set of edge weights satisfying \eqref{equation:formula-for-rhoe}. {(While the set of edge weights $\{ \rho_e \mid e \in X\}$ satisfying \eqref{equation:formula-for-rhoe} is not  determined by $\lambda$ if $\lambda_{r(X)} = 0,$ these values of $\rho_e$ do not contribute to $\mu_{\lambda,\rho}$.)}
\end{notation} 

\begin{definition}
\label{definition:homogeneousKMS}
Let $\beta \in \mathbb{R}$. A $\mathrm{KMS}_\beta$ state on $\calO(E,C)$ is called \textit{homogeneous} if it is constructed, via Neshveyev's Theorem~\ref{theorem:neshveyev}, from a pair $(\mu,\{\varphi_{\xi}\}_{\xi \in \Omega(E,C)})$ where $\mu$ is a homogeneous $c^{-\beta}$-quasi-invariant measure. We use the same terminology for the lifted $\mathrm{KMS}_\beta$ state on the universal $C^*$-algebra $C^*(E,C)$.
\end{definition}

The following theorem combines the main result of Section~\ref{section_4:construction-of-measure} with Neshveyev's results to provide a characterization of the existence of homogeneous KMS states on the tame graph $C^*$-algebra $\calO (E,C)$.   

\begin{theorem}
\label{theorem:existence-homogKMS}
Let $(E,C)$ be a finite separated graph equipped with a colour function $c \colon E^1 \to (0,+\infty)$ and inverse temperature $\beta \in \R$. For a given probability measure $\lambda$ on $E^0$ satisfying the condition
\[
\lambda_{v} = c_X^{-\beta} \, \sum_{e \in X} \lambda_{s(e)},  \quadtext{for all} v \in r(E^1) \quadtext{and} X \in C_v,
\]
there exists a homogeneous $\mathrm{KMS}_{\beta}$ state $\varphi$ on $\calO(E,C)$ such that $\lambda_v= \varphi (\mathds{1}_{\Omega_v})$. Conversely, any homogeneous $\mathrm{KMS}_{\beta}$ state $\varphi$ on $\calO(E,C)$ determines a probability measure $\lambda $ on $E^0$ satisfying the above relations. 
\end{theorem}

\begin{proof}
Let $\lambda$ be a probability measure on $E^0$ satisfying the stated conditions. 
By Theorem~\ref{theorem:main-result}, there exists a unique homogeneous $c^{-\beta}$-quasi-invariant measure
$\mu$ such that $\lambda_v = \mu (\Omega_v)$. We can now consider the homogeneous $\mathrm{KMS}_{\beta}$ state $\varphi$ on $\calO(E,C)$ determined by the pair $(\mu,\{\varphi_{\xi}\}_{\xi \in \Omega (E,C)})$, where $\{\varphi_{\xi}\}_{\xi \in \Omega (E,C)}$ is the field of states determined by the canonical traces, see Theorem~\ref{theorem:neshveyev} and Remark~\ref{remark:isotropy_measure_zero}. 

The converse holds indeed for each $\mathrm{KMS}_{\beta}$ state (Proposition~\ref{proposition:BASIC-LAMBDAS-EQUATION}).
\end{proof}

Fix a homogeneous $c^{-\beta}$-quasi-invariant measure $\mu := \mu_\lambda = \mu_{\lambda,\rho}$ and let $H := \{v \in E^0 \mid \lambda_v = 0\}$ denote the set of vertices with zero $\lambda$-measure. We now analyse when the measure $\mu$ yields a unique homogeneous $\mathrm{KMS}_{\beta}$ state on $\calO(E,C)$. To this aim, Neshveyev's theorem requires us to examine possible measurable fields of states $\varphi_{\xi}$ on the isotropy group $C^*$-algebras $C^*\!\left((\calG_{\theta})_{\xi}^{\xi}\right)$ for $\xi \in \Omega(E,C)$. Uniqueness holds precisely when every such field of states is trivial $\mu$-almost everywhere (see Remark~\ref{remark:isotropy_measure_zero}).

As we prove in Theorem~\ref{theorem:characterization_no_fields} below, a non-trivial field of states can only arise when the separated graph $(E, C)$ contains cycles without entrances that do not pass through vertices $v$ with $\lambda_v = 0$. Equivalently, uniqueness of the homogeneous $\mathrm{KMS}_\beta$ state for $\mu$ depends on whether the quotient separated graph $(E/H,C/H)$ satisfies a graph-theoretic property known as Condition~(L).

To introduce this condition, we refine standard notions in graph theory (recalling definitions from \cite[Definition 1.9]{Lolk2017} and \cite[Definition 10.2]{AE2014}) to the context of separated graphs.

\begin{definition} 
Let $(E,C)$ be a separated graph. A non-trivial $C$-separated path $\alpha \in \F$ is \textit{closed} if $r(\alpha) = s(\alpha)$. It is called a \textit{cycle} if it is closed and $\alpha^2 := \alpha \alpha$ is $C$-separated (in which case $\alpha^n$ is $C$-separated for all $n \in \Z \setminus \{0\}$). A \textit{simple cycle} is a cycle $\alpha = z_1 \cdots z_n$ such that $s(z_i) \neq s(z_j)$ for all $1 \leq i < j \leq n$.
\end{definition}

We next define when a vertex or cycle has an entrance. 

\begin{definition}\label{def:entrance}
For $v \in E^0$, we write $\calN_L(v)$ for the set of $C$-separated paths $\gamma y$ with range $v$, such that $\gamma = x_1 \cdots x_r$ ($r \geq 0$) with either $x_i \in E^{-1}$ or $\{x_i\} \in C$, and $y \in Y \in C$ with $|Y| \geq 2$.

An \textit{entrance} of a vertex $v \in E^0$ is any element $\gamma \in \calN_L(v)$. We say $v$ \textit{has no entrances} if $\calN_L(v) = \emptyset$.

An \textit{entrance} of a cycle $\alpha = z_1 \cdots z_n$ is an entrance of $s(z_i)$ for some $i \in \{1,\dots,n\}$.
\end{definition}

\begin{lemma}\label{lemma:no_entrances_cycle}
Let $\alpha = z_1 \cdots z_n$ be a cycle of $(E,C)$. If $s(\alpha)$ has no entrances, then every $z_i$ ($i \in \{1,\dots,n\}$) is of the form $e^{\pm 1}$ for some edge $e \in E^1$ satisfying $\{e\} \in C$. Moreover, $\alpha$ has no entrances; that is, $s(z_i)$ has no entrances for all $i \in \{1,\dots,n\}$.
\end{lemma}
\begin{proof}
Suppose first that there is some $i \in \{1,\dots,n\}$ such that $z_i = e$, where $e \in X \in C$ with $|X| \geq 2$. Let $i_0$ be the minimal index with this property. Then
$$z_1 z_2 \cdots z_{i_0-1} z_{i_0} = z_1 z_2 \cdots z_{i_0-1} e$$
is an entrance of $r(z_1) = r(\alpha) = s(\alpha)$, contradicting the hypothesis.

Suppose next that there is some $j \in \{1,\dots,n\}$ such that $z_j = e^{-1}$, where $e \in X \in C$ with $|X| \geq 2$. Let $j_0$ be the maximal index with this property. Then
$$z_n^{-1} \cdots z_{j_0+1}^{-1} z_{j_0}^{-1} = z_n^{-1} \cdots z_{j_0+1}^{-1} e^{-1}$$
is an entrance of $r(z_n^{-1}) = s(z_n) = s(\alpha)$, again a contradiction. This proves the first statement.

For the second statement, suppose $x_1 \cdots x_r y$ is an entrance of $s(z_{i-1})$ for some $i \in \{2,\dots,n\}$. If $r = 0$, then $z_1 \cdots z_{i-1} y$ is an entrance of $r(z_1) = r(\alpha) = s(\alpha)$, a contradiction. If $r > 0$ and $z_{i-1} \neq x_1^{-1}$, then
$$\tau := z_1 \cdots z_{i-1} x_1 \cdots x_r y$$
is an entrance of $r(z_1) = r(\alpha) = s(\alpha)$. Indeed, since each $z_j$ is either an inverse edge or satisfies $\{z_j\} \in C$, the condition $z_{i-1} \neq x_1^{-1}$ ensures that $\tau$ is $C$-separated.

If $r > 0$ and $z_{i-1} = x_1^{-1}$, write
$$\tau = (z_1 \cdots z_{i-1}) \cdot (x_1 \cdots x_r y) = z_1 \cdots z_{i-t-1} x_{t+1} \cdots x_r y$$
after cancelling $t < r$ pairs with $z_{i-t-1} \neq x_{t+1}^{-1}$ (or $\tau = z_1 \cdots z_{i-r-1} y$ if $t = r$). By the same reasoning as in the previous case, $\tau$ is an entrance of $r(z_1) = r(\alpha) = s(\alpha)$, yielding a contradiction.
\end{proof}

Cycles without entrances are crucial because they give rise to isolated points in $\Omega(E,C)$ with non-trivial isotropy.

\begin{lemma}\label{lem:no-entrances-config}
Let $\alpha = z_1 \cdots z_n$ be a cycle of $(E, C)$ with no entrances. Then there exists a unique configuration $\xi$ belonging to $\Omega_{\alpha^\downarrow}$. In fact, $ \alpha^n\in \xi$ for all $n \in \Z$, and $\xi$ is a fixed point for $\theta_{\alpha}$ (see Eq.~\eqref{eq:partial-act}). 
\end{lemma}

\begin{proof}
If $\alpha$ has no entrances, then $s(\alpha)$ has no entrances, so there exists a unique configuration 
$\xi \in \Omega$ based at $s(\alpha)$, by \cite[Theorem 7.7]{ABDC2026}. For any $n \in \Z \setminus \{0\}$, $(\alpha^{n})^\downarrow$ is an $(E,C)$-animal based at $s(\alpha)$, hence extends to a point in $\Omega(E,C)$ by Lemma~\ref{lemma:maximal-animals}(b). Uniqueness then gives that this point must be $\xi$, so $\alpha^n \in \xi$. The identity $\theta_\alpha (\xi)=\xi$ follows by uniqueness again.
\end{proof}

We point out that, while $\alpha^\downarrow $ is always a finite $(E,C)$-animal for any cycle $\alpha$, it is never a Leavitt animal (recall Definition~\ref{definition:equivalence-relation}) when $\alpha $ has no entrances, as guaranteed by Lemma~\ref{lemma:no_entrances_cycle}.

The next lemma establishes the link between entrances of a cycle and entrances of its associated finite Leavitt animals.

\begin{lemma}\label{lemma:entrances_cycle_animals}
Let $\alpha = z_1 \cdots z_n$ be a cycle of $(E,C)$. For each $i \in \{1,\dots,n\}$, set $\alpha_i := z_{i+1} \cdots z_n z_1 \cdots z_i$. The following are equivalent:
\begin{enumerate}
\item[(a)] $\alpha$ has an entrance.
\item[(b)] There exists $i \in \{1,\dots,n\}$ and an element $\gamma y \in \calN_L(s(\alpha_i))$ such that either $\{\alpha_i \gamma y\}^{\downarrow}$ or $\{\alpha_i^{-1} \gamma y\}^\downarrow$ is Leavitt.
\end{enumerate}
\end{lemma}
\begin{proof}
The implication (b) $\implies$ (a) follows directly from Definition~\ref{def:entrance}.

For (a) $\implies$ (b), assume $\alpha$ has an entrance. By (the contrapositive of the second statement of) Lemma~\ref{lemma:no_entrances_cycle}, $s(\alpha)$ has an entrance of the form
$$\tau := z_1 \cdots z_i x_1 \cdots x_r y$$
for some $i,r \geq 0$, where $x_1 \neq z_{i+1}$, $x_j \in E^{-1}$ or $\{x_j\} \in C$ for all $j$, and $y \in Y \in C$ with $|Y| \geq 2$.

If $i \geq 1$, then
$$z_{i+1} \cdots z_n \tau = \alpha_i x_1 \cdots x_r y$$
has its right-most edge in $Y \in C$ with $|Y| \geq 2$, so $\{\alpha_i x_1 \cdots x_r y\}^{\downarrow}$ is Leavitt. 

If $i = 0$ and $r \geq 1$ with $z_n \neq x_1^{-1}$, then
$$\alpha \tau = z_1 \cdots z_n x_1 \cdots x_r y,$$
and $\{\alpha x_1 \cdots x_r y\}^{\downarrow}$ is Leavitt since $z_n x_1$ is $C$-separated whether $x_1 \in E^{-1}$ or $\{x_1\} \in C$.

If $i = 0$ and $r \geq 1$ with $z_n = x_1^{-1}$, write
$$\alpha \cdot \tau = (z_1 \cdots z_n) \cdot (x_1 \cdots x_r y) = z_1 \cdots z_{n-t} x_{t+1} \cdots x_r y$$
after cancelling $t < r$ pairs with $z_{n-t} \neq x_t^{-1}$ (or $\alpha \cdot \tau = z_1 \cdots z_{n-r} y$ if $t = r$ or $r = 0$). In the former case $(t < r$), $\alpha \cdot \tau$ is $C$-separated, and 
$$(z_{n-t+1} \cdots z_n) (\alpha \cdot \tau) = \alpha_{n-t} x_{t+1} \cdots x_r y$$
yields a Leavitt animal $\{\alpha_{n-t} x_{t+1} \cdots x_r y\}^{\downarrow}$. In the latter case ($\alpha \cdot \tau = z_1 \cdots z_{n-r} y$), two cases occur: if $z_{n-r} \neq x^{-1}$ for all $x \in Y$, then $\alpha \cdot \tau = z_1 \cdots z_{n-r} y $ is already $C$-separated and
$$(z_{n-r+1} \cdots z_n) (\alpha \cdot \tau) = \alpha_{n-r} y$$
yields a Leavitt animal $\{\alpha_{n-r} y\}^{\downarrow}$. If $z_{n-r} = x^{-1}$ for some $x \in Y$, then $z_{n-r+1}$ is either an inverse edge or satisfies $Z:=\{z_{n-r+1}\} \in C$, $Z \neq Y$; in either case, the element
$$z_{n-r}^{-1} \cdots z_1^{-1} z_n^{-1} \cdots z_{n-r+1}^{-1} y = \alpha_{n-r}^{-1} y$$
generates a Leavitt animal $\{\alpha_{n-r}^{-1} y\}^{\downarrow}$.

The lemma is now concluded.
\end{proof}

We are now ready to introduce Condition~(L) and characterize the existence of non-trivial $\mu$-measurable isotropy.

\begin{definition}\label{def:cond-L}
A separated graph $(E,C)$ satisfies \textit{Condition~(L)} if every simple cycle has an entrance.
\end{definition}

\begin{remark}{\color{white}, }
\label{remark:L-equivalent}
\begin{enumerate}
\item A sufficient condition for $(E, C)$ to satisfy Condition~(L) is that $|X| \geq 2$ for all $X \in C$.
\item Condition~(L) is equivalent to requiring every cycle of $(E, C)$ to have an entrance. 

Indeed, suppose, by way of contradiction, that $(E,C)$ satisfies Condition~(L) and that there exists a non-simple cycle $\alpha = z_1 \cdots z_n$ without entrances. Then there exist $i < j$ with $s(z_i) = s(z_j)$ and, without loss of generality, we assume that $j-i>0$ is minimal with this property. We show that $\tau:=z_{i+1} \cdots z_j$ is a simple cycle without entrances. It is closed and $C$-separated by construction, so if it were not  a cycle, then $z_j z_{i+1}$ would be of the form $e^{-1} f$ for some $e, f \in X \in C$.  Since $\alpha$ has no entrances Lemma~\ref{lemma:no_entrances_cycle} implies that  $|X| = 1$, i.e., that $z_j = z_{i+1}^{-1}$. But then $s(z_{j-1}) = r(z_j) =s(z_{i+1})$. 
If $j-1 > i+1$, we get a contradiction with the minimality of $j-i$. If $j-1=i+1$, then $z_{j-1}z_j= z_{i+1}z_j = z_j^{-1}z_j$, which is not possible.
If $j-1= i$ then $z_j=z_j^{-1}$, which is not possible. Hence we get a contradiction in any case. 
 Thus $z_{i+1} \cdots z_j$ is a simple cycle, and Condition~(L) implies that $z_{i+1} \cdots z_j$, hence $\alpha$, has an entrance (see Lemma~\ref{lemma:no_entrances_cycle}), contradicting our assumption on $\alpha$. 
\end{enumerate}
\end{remark}

\begin{theorem}\label{theorem:characterization_no_fields}
Let $(E,C)$ be a finite separated graph equipped with a colour function $c \colon E^1 \to (0,+\infty)$, and fix $\beta \in \R$. Let $\lambda = (\lambda_v)_{v \in E^0}$ be a probability measure on $E^0$, and let $\rho = (\rho_e)_{e \in E^1}$ be a set of edge weights for which $\mu_{\lambda,\rho}$ is $c^{-\beta}$-quasi-invariant (cf. Theorem~\ref{theorem:main-result}). Let also $(E/H,C/H)$ be the quotient separated graph, where $H = \{ v\in E^0 \mid \lambda_v = 0\}$.

The following statements are equivalent:
\begin{enumerate}
\item[(1)] $(E/H,C/H)$ satisfies Condition~(L).
\item[(2)] The set of points in $\Omega(E,C)$ with non-trivial isotropy is contained in a set of $\mu_{\lambda,\rho}$-measure zero.
\end{enumerate}
\end{theorem}
\begin{proof}
For brevity, set $\mu := \mu_{\lambda,\rho}$. Recall from the proof of Theorem~\ref{theorem:main-result} that $H$ is hereditary and $C$-saturated.

$(1) \implies (2)$. Let $S \subseteq \Omega(E,C)$ be the set of points with non-trivial isotropy, so $S = \bigcup_{\alpha \in \F \setminus \{1\}} S_{\alpha}$ with $S_{\alpha} = \{\xi \in \Omega(E,C) \mid \alpha^{-1} \in \xi, \alpha \cdot \xi = \xi\}$. Note that $S_{\alpha} = S_{\alpha^{-1}} \subseteq S_{\alpha^n}$ for all $n \in \Z \setminus \{0\}$. We show that each $S_{\alpha}$ is contained in a set of $\mu$-measure zero.

Let $\alpha \neq 1$ for which $S_{\alpha} \neq \emptyset$. By \cite[Lemma 8.3]{ABDC2026}, $\alpha = \delta \gamma \delta^{-1}$ for some $\delta,\gamma \in \F$ where $\gamma $ is a non-trivial cycle and $S_{\alpha} \subseteq \delta \cdot S_{\gamma}$. If $S_{\gamma}$ is contained in a $\mu$-null set $U$, then $S_{\alpha} \subseteq \delta \cdot (U \cap \Omega_{\{\delta^{-1}\}^{\downarrow}})$, which also has $\mu$-measure zero by quasi-invariance. Thus, we may assume without loss of generality that $\alpha$ is a non-trivial cycle.

Write $\alpha = z_1 \cdots z_n$ and $v_i := s(z_i)$. Define $\alpha_i := z_{i+1} \cdots z_n z_1 \cdots z_i$ which is also a cycle, $\alpha_{i;1} := z_1 \cdots z_i$ and $\alpha_{i;2} := z_{i+1} \cdots z_n$. Note that $\alpha = \alpha_{i;1} \alpha_{i;2}$ and $\alpha_i = \alpha_{i;2} \alpha_{i;1}$.

If $v_i \in H$ for some $i \in \{1,\dots,n\}$, then $S_{\alpha} \subseteq \Omega_{\alpha^{\downarrow}} = \alpha_{i;1} \cdot \Omega_{\{\alpha_{i;1}^{-1}, \alpha_{i;2}\}^{\downarrow}}$. Since $\mathrm{base}(\{\alpha_{i;1}^{-1}, \alpha_{i;2}\}^{\downarrow}) = v_i \in H$, quasi-invariance yields
$$\mu(\Omega_{\alpha^{\downarrow}}) = \mu(\alpha_{i;1} \cdot \Omega_{\{\alpha_{i;1}^{-1}, \alpha_{i;2}\}^{\downarrow}}) = c_{\alpha_{i;1}}^{-\beta} \cdot \mu(\Omega_{\{\alpha_{i;1}^{-1}, \alpha_{i;2}\}^{\downarrow}}) = 0,$$
so $S_{\alpha}$ is contained in a set of $\mu$-measure zero.

Therefore, assume $v_i \in E^0 \setminus H = (E/H)^0$ for all $i \in \{1,\dots,n\}$. Then $\alpha$ is a cycle of $(E/H,C/H)$. Condition~(L) (and Remark~\ref{remark:L-equivalent}(2)) implies $\alpha$ has an entrance in $(E/H,C/H)$. By Lemma~\ref{lemma:entrances_cycle_animals}, there exists $i \in \{1,\dots,n\}$ and $\gamma y' \in \calN_L(v_i)$ such that either $\{\alpha_i \gamma y'\}^{\downarrow}$ or $\{\alpha_i^{-1} \gamma y' \}^{\downarrow}$ is in $\gotA_L(E/H,C/H)$. We consider the first case, the second being symmetric.

Write $$\alpha_i \gamma y' =
\alpha_i \, x_1 \cdots x_r \, y' $$
where $r \geq 0$, $x_j \in (E/H)^{-1}$ or $\{x_j\} \in C/H$, and $y' \in Y/H$ with $|Y/H| \geq 2$. Note that we can have $\{x_j\} \notin C$. Let $j_1 < \dots < j_s$ 
be the indices such that $x_{j_k} \in X_{j_k} \in C$ and $|X_{j_k}| \geq 2$. Observe that necessarily $s(e) \in H$ for $e \in X_{j_k} \setminus \{x_{j_k}\}$. Set
$$F := \{ (j_k,e) \mid 1\le k\le s,  e\in X_{j_k} \setminus \{x_{j_k}\} \}$$
or $F := \emptyset$ if $s = 0$.

For $f=(j_k,e) \in F$ (resp. $e \in Y$), define
$$\gamma_{f} = \gamma_{j_k,e} := \alpha_{i;1} \alpha_i x_1 \cdots x_{j_k-1} e = \alpha \alpha_{i;1} x_1 \cdots x_{j_k-1} e \qquad (\text{resp}. \, \gamma_e := \alpha_{i;1} \alpha_i \gamma e = \alpha \alpha_{i;1} \gamma e).$$
Note $\{\gamma_f\}^{\downarrow} \in \gotA_L$ for every $f \in F$ and $\{\gamma_{e}\}^{\downarrow} \in \gotA_L$  for every $e\in Y$.

For $e \in Y$ and $N \geq 0$, define
$$T_{e,N} := \bigcup_{m=0}^N \{\alpha^m \, \gamma_e\}^{\downarrow} \in \gotA_L.$$

\textbf{Claim 1:} For every $f \in F$, $\mu(\Omega_{\gamma_{f}^{\downarrow}}) = 0$. For every $e \in Y$, $\mu(\Omega_{T_{e,N}}) \to 0$ as $N \to +\infty$.

Indeed, if $f = (j_k,e) \in F$ then $\mathrm{base}(\{\gamma_{f}^{-1}\}^{\downarrow}) = s(e) \in H$, so by quasi-invariance
\begin{align*}
\mu(\Omega_{\gamma_{f}^{\downarrow}}) = \mu(\gamma_{f} \cdot \Omega_{\{\gamma_{f}^{-1}\}^{\downarrow}}) = c_{\gamma_{f}}^{-\beta} \cdot \mu(\Omega_{\{\gamma_{f}^{-1}\}^{\downarrow}}) = 0
\end{align*}
For $e \in Y$, we compute 
$$\ch(e,T_{e,N}) = \sum_{m=0}^N \ch(e, \{\alpha^m \, \alpha \alpha_{i;1} \gamma e\}^{\downarrow}) \geq N+1.$$
Thus,
\begin{align*}
\mu(\Omega_{T_{e,N}}) & = \lambda_{r(\alpha)} \cdot \prod_{f \in E^1} \rho_f^{\ch(f,T_{e,N})} \leq \rho_e^{N+1}.
\end{align*}
Since $e \in Y$ and $|Y/H| \geq 2$, at least two edges in $Y$ have sources outside $H$, so $\lambda_{s(f)} > 0$ for at least two edges $f \in Y$. Since $\sum_{f \in Y} \rho_f = 1$, this implies $\rho_e < 1$, so $\rho_e^{N+1} \to 0$ as $N \to +\infty$. \qedsymbol

\textbf{Claim 2:} It holds that
$$S_{\alpha} \subseteq \bigcup_{f \in F} \Omega_{\gamma_f^{\downarrow}} \cup \bigcup_{e \in Y} \bigcap_{N \geq 0} \Omega_{T_{e,N}}.$$
Fix $\xi \in S_{\alpha} \subseteq S_{\alpha^2}$, so $\alpha \alpha_{i;1} \in \xi$. We inspect local configurations of $\xi$ along $\alpha \alpha_{i;1} x_1 \cdots x_r$. Recall that $\{x_{j_1},\dots,x_{j_s}\}$ are the elements in $\{x_1,\dots,x_r\}$ belonging to colours $X_{j_k} \in C$ with $|X_{j_k}| \geq 2$. Therefore, $\xi$ must contain the element $\alpha \alpha_{i;1} x_1 \cdots x_{j_1-1}$. Now, the local configuration of $\xi$ at $\alpha \alpha_{i;1} x_1 \cdots x_{j_1-1}$ must contain an edge belonging to $X_{j_1}$. Thus, either $\xi$ contains $\gamma_{(j_1,e)} = \alpha \alpha_{i;1} x_1 \cdots x_{j_1-1} e$ for some $e \in X_{j_1}\setminus \{x_{j_1}\}$ or $\xi$ contains $\alpha \alpha_{i;1} x_1 \cdots x_{j_1-1} x_{j_1}$. In the latter case, we iterate the argument: either $\xi$ contains $\gamma_{(j_2,e)} = \alpha \alpha_{i;1} x_1 \cdots x_{j_2-1} e$ for some $e \in X_{j_2}\setminus \{x_{j_2}\}$ or $\xi$ contains $\alpha \alpha_{i;1} x_1 \cdots x_{j_2-1} x_{j_2}$. We end up with the following two cases: either $\xi$ contains $\gamma_f$ for some $f \in F$ or $\xi$ contains $\alpha \alpha_{i;1} x_1 \cdots x_r e = \gamma_e$ for some $e \in Y$.

In the first case, $\xi$ belongs to $\Omega_{\gamma_f^{\downarrow}}$. In the second case, we observe $\alpha^m \gamma_e \in \alpha^m \cdot \xi = \xi$ for every $m \geq 0$ because $\xi \in S_{\alpha}$. Consequently, the finite Leavitt animal $T_{e,N} = \bigcup_{m=0}^N \{\alpha^m \gamma_e\}^{\downarrow}$ is contained in $\xi$ for every $N \geq 0$. This implies that $\xi$ belongs to
$$\bigcap_{N \geq 0} \Omega_{T_{e,N}}.$$
Combining these cases yields the desired conclusion. \qedsymbol

By Claim 1, $\mu(\Omega_{\gamma_f^{\downarrow}}) = 0$ for $f \in F$ and $\mu\left( \bigcap_{N \geq 0} \Omega_{T_{e,N}} \right) = \lim_{N \to +\infty} \mu(\Omega_{T_{e,N}}) = 0$ for $e \in Y$. Thus $S_{\alpha}$ is contained in a $\mu$-null set.

$(2) \implies (1)$. If $(E/H,C/H)$ does not satisfy Condition~(L), there exists a cycle $\alpha$ of $(E/H,C/H)$ without entrances. By \cite[Proposition 8.8]{ABDC2026}, $T:=\alpha^{\downarrow}$ extends uniquely to an isolated point $\xi \in \Omega(E/H,C/H) \subseteq \Omega(E,C)$, so $\{\xi\} = \Omega (E/H,C/H)_T$. By Lemma~\ref{lem:no-entrances-config}, $\xi \in S_{\alpha}$. Hence, if $U$ is any $\mu$-measurable set containing $S_\alpha$,
$$\mu(U) \geq \mu(\{\xi\}) = \mu_{\lambda',\rho'}(\Omega(E/H,C/H)_T) = \lambda_{r(\alpha)} > 0,$$
where we have used the notation introduced in the proof of Theorem~\ref{theorem:main-result} and the fact that $r(\alpha) \notin H$. This shows that (2) is false, and completes the proof.
\end{proof}

We apply the previous characterization to show a uniqueness theorem of homogeneous $\mathrm{KMS}_\beta$ states on the tame and the universal $C^*$-algebras of $(E,C)$ under Condition~(L).

\begin{theorem}\label{teo:main}
Let $(E, C)$ be a finite separated graph, $c\colon E^1 \to (0, +\infty)$ a colour function, and fix $\beta \in \R$. Let $(\lambda_v)_{v \in E^0}$ be a probability measure on $E^0$ satisfying \eqref{equation:main-condition}, and set $H = \{v \in E^0 \mid \lambda_v = 0\}$.

If the quotient separated graph $(E/H, C/H)$ satisfies Condition~(L),
then there exists a unique homogeneous $\mathrm{KMS}_{\beta}$ state $\varphi _\lambda$ on $\calO (E,C)$ such that $\varphi_{\lambda}  
(\mathds{1}_{\Omega_v})= \lambda_v $ for all $v\in E^0$.
The state $\varphi_\lambda$ is given by
\begin{equation}\label{eq:omega-lambda-rho}
\varphi_{\lambda}( \mathds{1}_{Z(\alpha, T)}) = \delta_{\alpha, 1} \cdot \mu_{\lambda}(\Omega_T), 
\end{equation}
where $\mu_{\lambda}$ is the unique homogeneous $c^{-\beta}$-quasi-invariant measure on $\Omega(E,C)$ such that $\mu_\lambda (\Omega_v) = \lambda_v$ for all $v\in E^0$.

This state lifts to a homogeneous $\mathrm{KMS}_\beta$ state on $C^*(E,C)$ for the coloured dynamics.
\end{theorem}
\begin{proof}
Notice that, by Theorem~\ref{theorem:main-result}, we have $\mu_\lambda = \mu_{\lambda,\rho}$ for any set of edge weights satisfying \eqref{equation:formula-for-rhoe}.

By Theorem~\ref{theorem:characterization_no_fields}, Condition~(L) on $(E/H, C/H)$ ensures that the set of points with non-trivial isotropy is contained in a set of $\mu_{\lambda}$-measure zero. Hence, any measurable field of states on the isotropy groupoid is trivial $\mu_{\lambda}$-almost everywhere. Remark~\ref{remark:isotropy_measure_zero} then yields uniqueness and the formula \eqref{eq:omega-lambda-rho}. The lifting to $C^*(E,C)$ follows from Proposition~\ref{proposition:extension_KMS_quotients}.
\end{proof}

We now present a separated graph $(E, C)$ and a probability measure $\lambda$ on $E^0$ for which $\mu_{\lambda, \rho}$ yields many different $\mathrm{KMS}_\beta$ states.

\begin{example}\label{example:some_isotropy}
Let $(E,C)$ be the separated graph presented in Figure~\ref{figure:partial_isometry_separated_graph}, where $E^0 = \{v,w_1, w_2, w_3\}$ and $C_v = \{X,Y\}$ with $X = \{x_1,x_2\}$ and $Y = \{y_1,y_2\}$.

\begin{figure}[H]
\begin{tikzpicture}
\node[label=above:$v$,circle,fill=black,scale=0.4] (V) at (0,2) {};
\node[label=below:$w_2$,circle,fill=black,scale=0.4] (W2) at (-2,0) {};
\node[label=below:$w_1$,circle,fill=black,scale=0.4] (W1) at (0,0) {};
\node[label=below:$w_3$,circle,fill=black,scale=0.4] (W3) at (2,0) {};
\draw[dashed,thick,red,postaction={on each segment={mid arrow=red}}] (W1) to [out=0,in=270, bend right = 50, looseness=1] node[right] {$y_1$} (V);
\draw[dashed,thick,red,postaction={on each segment={mid arrow=red}}] (W3) to [out=0,in=0, bend right = 30, looseness=1] node[right] {$y_2$} (V);
\draw[thick,-,blue,postaction={on each segment={mid arrow=blue}}] (W1) to [out=0,in=0, bend left = 50, looseness=1] node[left] {$x_1$} (V);
\draw[thick,-,blue,postaction={on each segment={mid arrow=blue}}] (W2) to [out=0,in=0, bend left = 30, looseness=1] node[left] {$x_2$} (V);
\end{tikzpicture}
\caption{The separated graph $(E,C)$.}
\label{figure:partial_isometry_separated_graph}
\end{figure}
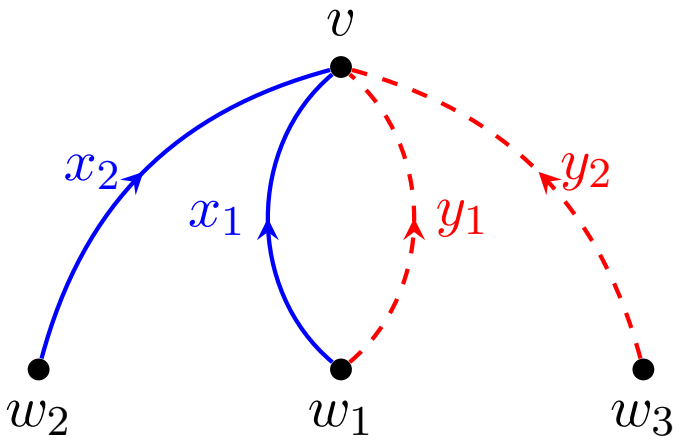

Choose a colour function $c \colon E^1 \to (0,+\infty)$  with $c_X = c_Y =: c$. Fix $\beta \in \R$ and define a probability measure $\lambda$ on $E^0$ by 
$$\lambda_v = \frac{c^{-\beta}}{1 + c^{-\beta}}, \quad \lambda_{w_1} = \frac{1}{1+ c^{-\beta}}, \quad \lambda_{w_2} = \lambda_{w_3} = 0.$$
It follows from Theorem~\ref{theorem:main-result} that the unique set of edge weights making $\mu_{\lambda} = \mu_{\lambda, \rho}$ a $c^{-\beta}$-quasi-invariant measure is $\rho_{x_1} = \rho_{y_1} = 1$ and $\rho_{x_2} = \rho_{y_2} = 0$.

Here $H = \{w_2,w_3\}$, and the quotient separated graph $(E/H,C/H)$ does not satisfy Condition~(L). For instance, the cycles $t := y_1 x_1^{-1}$ and $s := x_1^{-1} y_1$ do not have entrances in $(E/H, C/H)$. Theorem~\ref{theorem:characterization_no_fields} then implies that there exist configurations in $\Omega(E,C)$ with non-trivial isotropy having positive $\mu_{\lambda}$-measure. The only configurations with non-zero measure are those supported away from $w_2$ and $w_3$, namely:
$$\xi^v := \{1,x_1,y_1,x_1y_1^{-1},y_1x_1^{-1},\dots\} = \bigcup_{n \geq 1} \{t^n, t^{-n}\}^{\downarrow}, \quadtext{with} \{\xi^v\} = \bigcap_{n \geq 1} \Omega_{\{t^n, t^{-n}\}^{\downarrow}},$$
and
$$\xi^{w_1} := x_1^{-1} \cdot \xi^v = y_1^{-1} \cdot \xi^v = \bigcup_{n \geq 1} \{s^n, s^{-n}\}^{\downarrow}, \quadtext{with} \{\xi^{w_1}\} = \bigcap_{n \geq 1} \Omega_{\{s^n, s^{-n}\}^{\downarrow}},$$
with measures $\mu_{\lambda}(\{\xi^v\}) = \lim_n \mu_{\lambda}(\Omega_{\{t^n, t^{-n}\}^{\downarrow}}) = \lambda_v$ and $\mu_{\lambda}(\{\xi^{w_1}\}) = \lim_n \mu_{\lambda}(\Omega_{\{s^n, s^{-n}\}^{\downarrow}}) = \lambda_{w_1}$.

Note that $t \cdot \xi^v = \xi^v$ and $s \cdot \xi^{w_1} = \xi^{w_1}$. Moreover, the isotropy groups $(\calG_{\theta})_{\xi^v}^{\xi^v} = \{ (\xi^v, t^n, \xi^v) \mid n \in \Z\}$ and $(\calG_{\theta})_{\xi^{w_1}}^{\xi^{w_1}} = \{ (\xi^{w_1}, s^n, \xi^{w_1}) \mid n \in \Z\}$ are both isomorphic to $\Z$, and for each $n \in \Z$ we have
$$h_n = (\xi^v, t^n\cdot x_1, \xi^{w_1}) \in (\calG_\theta)_{\xi^{w_1}}^{\xi^v}.$$
Indeed, these are all the elements $h$ of $(\calG_\theta)^{\xi_v}_{\xi^{w_1}}$, because for any such element $h = (\xi^v, \alpha, \xi^{w_1})$ we must have $h \cdot h_0^{-1} \in (\calG_\theta)^{\xi^v}_{\xi^v}$, namely $\alpha \cdot x_1^{-1} = t^n$ for some $n\in \Z$, yielding $h = h_n$.

Observe further that
$$h_n \, (\xi^{w_1}, s^m, \xi^{w_1}) \, h_n^{-1} = (\xi^v, t^m, \xi^v).$$
In other words, under the above isomorphism $(\calG_\theta)^\xi_\xi \cong \Z$, conjugation by any $h_n \in (\calG_\theta)_{\xi^{w_1}}^{\xi^v}$ acts as the identity on $\Z$.

By the Riesz representation theorem, any state on $C^*(\Z) \cong C(\T)$ is given by a probability measure $p$ on $\T$. Let us denote the associated state by $p^{\ast}$. Consequently, by Neshveyev's theorem, each such probability measure $p$ gives rise to a $\mathrm{KMS}_\beta$ state $\varphi_p$ on $\calO(E, C)$ affiliated with the measure $\mu_{\lambda}$:
$$\varphi_p(\mathds{1}_{Z(\alpha,T)}) = \sum_{n \in \Z} p^{\ast}(u_n) \left[ \delta_{\alpha,t^n} \, \mathds{1}_{\Omega_T}(\xi^v) \, \lambda_v + \delta_{\alpha,s^n} \, \mathds{1}_{\Omega_T}(\xi^{w_1}) \, \lambda_{w_1} \right];$$
and any state affiliated with $\mu_{\lambda}$ is of this form.
\end{example}

\section{A homogeneous KMS state for the tame $(m,n)$-algebras}\label{section_6:specific_example}

We apply our main results to compute the unique homogeneous $\mathrm{KMS}$ state on the tame $C^*$-algebra $\calO_{m,n} := \calO(E(m,n),C(m,n))$ associated with an important class of separated graphs $(E(m,n),C(m,n))$ that generalize Example~\ref{example:n=3_m=2}. This state lifts to a $\mathrm{KMS}$ state on the full separated graph 
$C^*$-algebra $C^*(m,n) := C^*(E(m,n),C(m,n))$. We note that in \cite[Section~5.1]{ACGL2026a0}, we construct a \textit{different} $\mathrm{KMS}$ state  for this family of examples using conditional expectations. These two KMS states on $C^*(m,n)$ correspond to the same inverse temperature $\beta^*$, and agree on the directed-graph subalgebras $C^*(X), C^*(Y)$ associated to the blocks $X, Y$ of the separation. 

Fix $\beta \in \R$. For integers $1 \leq m \leq n$, we define the separated graph $(E(m,n),C(m,n))$ as follows. The vertex set is $E(m,n)^0 = \{v,w\}$, and the structure of $C$-sets at $v$ is given by $C(m,n) = C(m,n)_v = \{X,Y\}$, where $X = \{x_1,\dots,x_m\}$ and $Y = \{y_1,\dots,y_n\}$, with all edges having range $v$ and source $w$.
\begin{figure}[H]
\begin{tikzpicture}
\node[label=below:$w$,circle,fill=black,scale=0.4] (W) at (0,0) {};
\node[label=above:$v$,circle,fill=black,scale=0.4] (V) at (0,2) {};
\draw[dashed,thick,red,postaction={on each segment={mid arrow=red}}] (W) to [out=180,in=180, bend left = 90, looseness=2.2] node[left=-2pt] {$y_1$} (V);
\draw[dashed,thick,red,postaction={on each segment={mid arrow=red}}] (W) to [out=90+22.5+22.5,in=180+22.5+22.5, bend left = 90, looseness=1.2] node[left=-2pt] {$y_2$} (V);
\draw[dashed,thick,red,postaction={on each segment={mid arrow=red}}] (W) to [out=90+22.5,in=180+22.5+22.5+22.5] node[left=-3pt] {$y_3$} (V);
\draw[thick,-,blue,postaction={on each segment={mid arrow=blue}}] (W) to [out=30,in=360-30, bend right = 90, looseness=1.3] node[right=-2pt] {$x_2$} (V);
\draw[thick,-,blue,postaction={on each segment={mid arrow=blue}}] (W) to [out=60,in=360-60] node[right=-2pt] {$x_1$} (V);
\end{tikzpicture}
\caption{The separated graph $(E(2,3),C(2,3))$. 
}
\label{figure:special_case}
\end{figure}
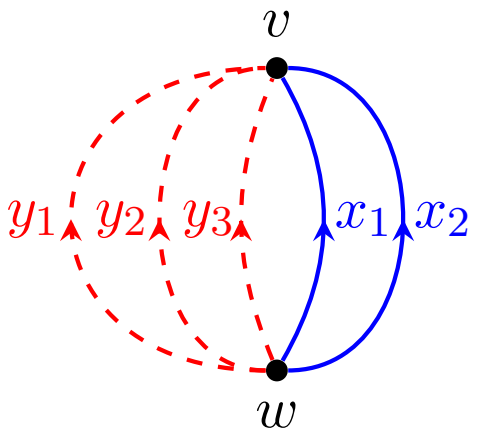

The dynamics on $C^*(m,n)$ is determined by a colour function $c \colon E^1 \to (0,+\infty)$ assigning two colours $c_X := c(X)$ and $c_Y := c(Y)$. Existence of $\mathrm{KMS}_{\beta}$ states for $(C^*(m,n),\sigma^c)$ is analysed in \cite[Proposition 5.3]{ACGL2026a0}. Here we use Theorem~\ref{teo:main} to construct yet another $\mathrm{KMS}_{\beta}$ state $\varphi_{\lambda}$, different from the one constructed in \cite{ACGL2026a0}. For simplicity, we state the result for $c_X \neq c_Y$.

\begin{theorem}\label{theorem:KMS_states_E(m,n)}
Fix $2 \leq m \leq n$ and a colour function $c$ for which $c_X \neq c_Y$. Then there exists a unique homogeneous $\mathrm{KMS}$ state on $\calO_{m,n}$, with 
inverse temperature $\beta^* := \frac{\ln(n/m)}{\ln(c_Y/c_X)}$ and a unique associated probability measure $\lambda$ on $E^0$, defined by setting 
$$\lambda_v = \frac{mc_X^{-\beta^*}}{1 + mc_X^{-\beta^*}} \quadtext{and} \lambda_w = \frac{1}{1 + mc_X^{-\beta^*}}$$
and using the uniform edge weights $\rho^u$.

Moreover, the lifting to $C^*(m,n)$ of this unique homogeneous $\mathrm{KMS}_{\beta^*}$ state, denoted by $\varphi_{\lambda}$, is distinct from the $\mathrm{KMS}_{\beta^*}$ state $\omega_{\lambda,\rho}$ constructed in \cite[Section~5.1]{ACGL2026a0}, although they agree on the directed-graph subalgebras $C^*(X), C^*(Y)$.
\end{theorem}

\begin{proof} It is a straightforward computation to check that the conditions \eqref{equation:main-condition} give that the unique possible value of $\beta$
is precisely $\beta^* =\frac{\ln(n/m)}{\ln(c_Y/c_X)}$. Moreover, using that $\lambda_v+\lambda_w= 1$, the stated expressions for $\lambda_v$
and $\lambda_w$ follow easily. Finally, Eq.~\eqref{equation:formula-for-rhoe} forces the edge weights to be uniformly distributed.

Since $m,n \geq 2$, we have $|X| = m \geq 2$ and $|Y| = n \geq 2$. By Remark~\ref{remark:L-equivalent}(1), the separated graph $(E(m,n),C(m,n))$ satisfies Condition~(L). Furthermore, since $\lambda_v, \lambda_w > 0$, the set of zero-measure vertices is empty ($H = \emptyset$). Hence the quotient graph $(E(m,n)/H,C(m,n)/H) = (E(m,n),C(m,n))$ also satisfies Condition~(L) and Theorem~\ref{teo:main} then yields the uniqueness of the homogeneous $\mathrm{KMS}_{\beta^*}$ state $\varphi_{\lambda}$ on $\calO_{m,n}$, which lifts to $C^*(m,n)$ by Proposition~\ref{proposition:extension_KMS_quotients}.

The states $\varphi_{\lambda}$ and $\omega_{\lambda,\rho}$ are distinct by \cite[Theorem 5.4]{ACGL2026a0}.  {However, as both states assign the same value to the vertices 
of $E(m,n)$, \cite[Proposition 3.4]{ACGL2026a0} implies that they agree on the directed-graph subalgebras $C^*(X), C^*(Y)$.} 
\end{proof}

\begin{remark}
We conclude describing the cases not mentioned in the preceding theorem.
\begin{itemize}
\item[(1)] Observe that when $c_X = c_Y$ and $n > m$, the two equations in \eqref{equation:main-condition} are incompatible and thus there are \emph{no} $\mathrm{KMS}$ states in this case.
\item[(2)] For $c_X \ne c_Y$ and $n=m$, we obtain $\beta^*=0$ in Theorem~\ref{theorem:KMS_states_E(m,n)}, and the unique homogeneous $\mathrm{KMS}$ state is indeed a tracial state on $\calO_{n,n}$.
\item[(3)] When $c_X = c_Y$ and $n = m$, the conclusions of Theorem~\ref{theorem:KMS_states_E(m,n)} hold for any fixed parameter $\beta \in \R$ (cf. \cite[Theorem 5.4]{ACGL2026a0}). Hence there exists a unique homogeneous $\mathrm{KMS}_{\beta}$ state on $\calO_{n,n}$ for each value of $\beta \in \R$. {Note that we obtain the same tracial state as above when $\beta = 0$.}
\end{itemize}
\end{remark}

\section{Recoding and an infinite family of $\mathrm{KMS}_{\beta^*}$ states on $\calO_{m,n}$}\label{section:recoding}

This section was inspired by the recent article \cite{PV2026}, which appeared in preprint form as we were finalising the present paper. Pinto and Viseu study the KMS states on $\calO_{m,n}$ associated to the dynamics which in our notation corresponds to $c_X = m, c_Y = n$ (so that $\beta^* = 1$). In contrast to the unique homogeneous $\mathrm{KMS}_{\beta^*}$ state on $\calO_{m,n}$ we identified in Theorem~\ref{theorem:KMS_states_E(m,n)}, \cite[Proposition 4.11]{PV2026} identifies infinitely many $\mathrm{KMS}_{\beta^*}$ states on $\calO_{m,n}$, parametrized by an $(m-1)(n-1)$-dimensional polytope.

In this section we use the technique of recoding from \cite{AL2018} (see also \cite{AE2014}) to provide a generalisation and alternative proof of 
this result for general bipartite separated graphs (recall Definition~\ref{def:bipartite}). For a finite bipartite 
separated graph $(E,C)$, recoding yields a new separated graph $(E_1, C^1)$ and an isomorphism $\calO(E,C) \cong \calO(E_1,C^1)$. Proposition~\ref{proposition:inducingstates} establishes an affine homeomorphism $\psi$ between the simplices of $\mathrm{KMS}_{\beta}$ states of $(\calO(E,C), \sigma^c)$ and $(\calO(E_1,C^1) \cong \calO(E, C),\sigma^{c^1})$, where $c^1$ is a colour function on $(E_1,C^1)$ induced by $c$ as explained below. As we observe in Theorem~\ref{theorem:infinitely-many_KMSs}, there are infinitely many $\mathrm{KMS}_{\beta^*}$ states on $\calO_{m,n}$ which are homogeneous with respect to the graph $(E(m,n)_1,C(m,n)^1)$ and the dynamics $\sigma^{c^1}$.  These states consequently yield KMS$_{\beta^*}$ states on $(\calO_{m,n}, \sigma^c),$ although they are not homogeneous with respect to $(E(m,n), C(m,n)).$  
The states we identify in Theorem~\ref{theorem:infinitely-many_KMSs} are parametrised by the polytope of \cite[Equation (4.13)]{PV2026}, which Pinto and Viseu related to KMS states on $\calO_{m,n}$ 
via conformal branching models.

We start by recalling the main definition underlying the recoding procedure, which was introduced in \cite{AE2014}.

\begin{definition}
\label{def:Finftyandothers}
 Let $(E,C)$ denote a finite bipartite separated
graph, and write
$$C_u=\{X_1^u,\ldots,X_{k_u}^u\}$$
for all $u \in E^{0,0}$. Its {\em 1-layer graph} $(E_1,C^1)$ is the finite bipartite separated graph defined by
\begin{enumerate}
\item[a)] $E_1^{0,0}:=E^{0,1}$ and $E_1^{0,1}:=\{v(x_1,\ldots,x_{k_u}) \mid u \in E^{0,0}, x_j \in X_j^u\}$,
\item[b)] $E_1^1:=\{\alpha^{x_i}(x_1,\ldots,\widehat{x_i},\ldots,x_{k_u}) \mid u \in E^{0,0}, i=1,\ldots,k_u, x_j \in X_j^u \}$,
\item[c)] $r_1(\alpha^{x_i}(x_1,\ldots,\widehat{x_i},\ldots,x_{k_u})):=s(x_i)$ and $s_1(\alpha^{x_i}(x_1,\ldots,\widehat{x_i},\ldots,x_{k_u})):=v(x_1,\ldots,x_{k_u})$,
\item[d)] $C^1_v:=\{X(x) \mid x \in s^{-1}(v)\}$, where
$$X(x_i):=\{\alpha^{x_i}(x_1,\ldots,\widehat{x_i},\ldots,x_{k_u}) \mid x_j \in X_j^u \text{ for } j \ne i\}.$$
\end{enumerate}
A sequence of finite bipartite separated graphs $\{(E_n,C^n)\}_{n \ge 0}$ with $(E_0,C^0):=(E,C)$ is then defined inductively by letting $(E_{n+1},C^{n+1})$  be the $1$-layer graph of $(E_n,C^n)$. Finally, set $(F_n,D^n) := \bigcup_{i=0}^n (E_i,C^i)$, and $(F_\infty,D^\infty)$ is the infinite layer graph
$$(F_\infty,D^\infty):=\bigcup_{n=0}^{\infty} (F_n,D^n) = \bigcup_{n=0}^\infty (E_n,C^n).$$
Observe that $(F_n,D^n)$ is a finite separated graph, while $(F_\infty,D^\infty)$ is a finitely separated graph.
\end{definition}

\begin{example}
Figure~\ref{figure:one_layer_example} illustrates the graph $(F_1,D^1) = (E,C) \cup (E_1,C^1)$, where $(E,C)$ is the separated graph introduced in Example~\ref{example:another_one}.

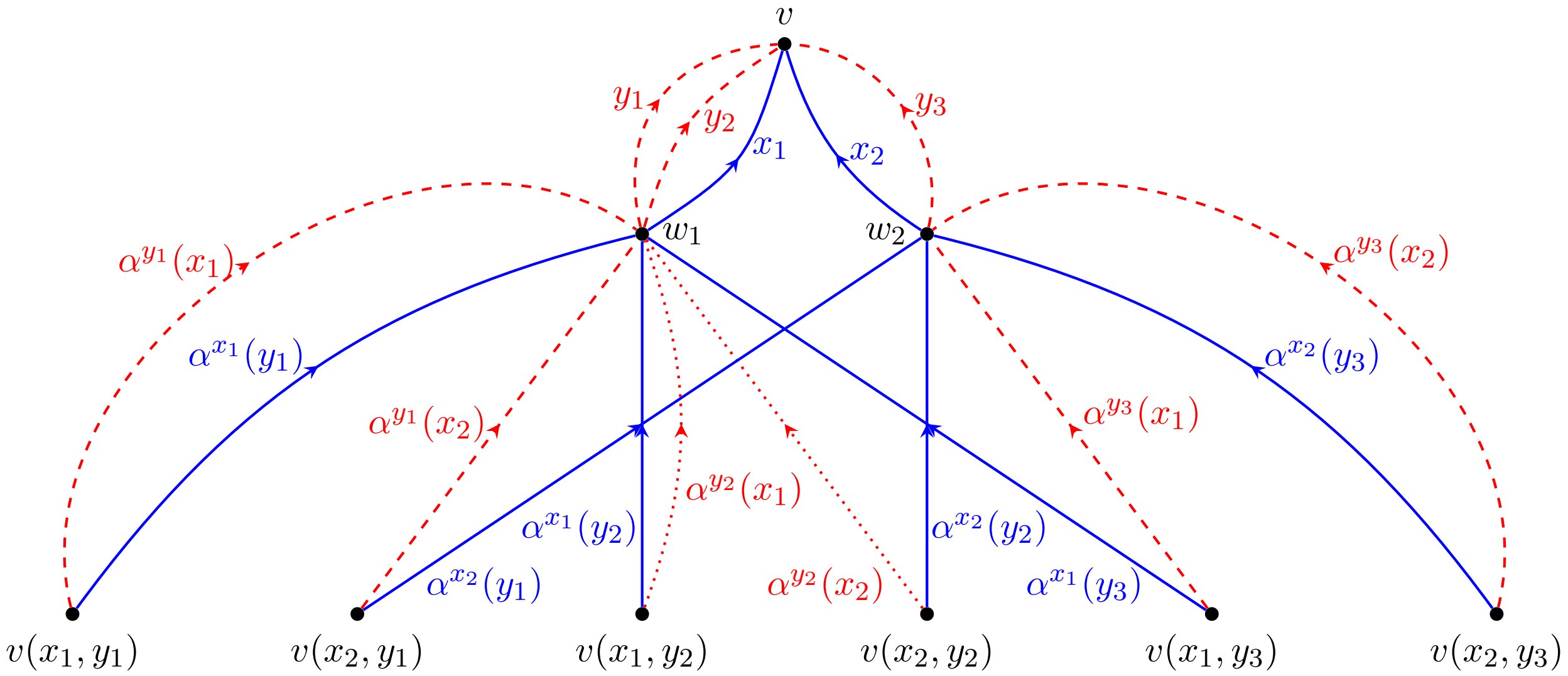
\begin{figure}[H]
\begin{tikzpicture}
\node[label=right:$w_1$,circle,fill=black,scale=0.4] (W1) at (-1.5,0) {};
\node[label=left:$w_2$,circle,fill=black,scale=0.4] (W2) at (1.5,0) {};
\node[label=above:$v$,circle,fill=black,scale=0.4] (V) at (0,2) {};
\node[label=below:${v(x_1,y_1)}$,circle,fill=black,scale=0.4] (V1) at (-7.5,-4) {};
\node[label=below:${v(x_2,y_1)}$,circle,fill=black,scale=0.4] (V2) at (-4.5,-4) {};
\node[label=below:${v(x_1,y_2)}$,circle,fill=black,scale=0.4] (V3) at (-1.5,-4) {};
\node[label=below:${v(x_2,y_2)}$,circle,fill=black,scale=0.4] (V4) at (1.5,-4) {};
\node[label=below:${v(x_1,y_3)}$,circle,fill=black,scale=0.4] (V5) at (4.5,-4) {};
\node[label=below:${v(x_2,y_3)}$,circle,fill=black,scale=0.4] (V6) at (7.5,-4) {};
\draw[dashed, thick, red, postaction={on each segment={mid arrow=red}}] (W1) to [out=90,in=180, bend left = 20, looseness=1.2] node[right,yshift=+0.0cm] {$y_2$} (V);
\draw[dashed, thick, red, postaction={on each segment={mid arrow=red}}] (W1) to [out=90,in=180, bend left = 50, looseness=1.2] node[left] {$y_1$} (V);
\draw[dashed, thick, red, postaction={on each segment={mid arrow=red}}] (W2) to [out=0,in=0, bend right = 50] node[right] {$y_3$} (V);
\draw[dashed, thick, red, postaction={on each segment={mid arrow=red}}] (V1) to [out=0,in=0, bend left = 70] node[left] {${\alpha^{y_1}(x_1)}$} (W1);
\draw[dashed, thick, red, postaction={on each segment={mid arrow=red}}] (V2) to node[left] {${\alpha^{y_1}(x_2)}$} (W1);
\draw[dotted, thick, red, postaction={on each segment={mid arrow=red}}] (V3) to [out=0,in=0, bend right = 20] node[right,xshift=-0.1cm,yshift=-0.7cm] {${\alpha^{y_2}(x_1)}$} (W1);
\draw[dotted, thick, red, postaction={on each segment={mid arrow=red}}] (V4) to node[left,xshift=1.2cm,yshift=-1.7cm] {${\alpha^{y_2}(x_2)}$} (W1);
\draw[dashed, thick, red, postaction={on each segment={mid arrow=red}}] (V5) to node[right,yshift=+0.1cm] {${\alpha^{y_3}(x_1)}$} (W2);
\draw[dashed, thick, red, postaction={on each segment={mid arrow=red}}] (V6) to [out=0,in=0, bend right = 70] node[right,yshift=+0.1cm] {${\alpha^{y_3}(x_2)}$} (W2);
\draw[-, thick, blue, postaction={on each segment={mid arrow=blue}}] (W1) to [out=60,in=180, bend right = 20, looseness=1.3] node[right,yshift=+0.1cm] {$x_1$} (V);
\draw[-, thick, blue, postaction={on each segment={mid arrow=blue}}] (W2) to [out=0,in=0, bend left = 20] node[right] {$x_2$} (V);
\draw[-, thick, blue, postaction={on each segment={mid arrow=blue}}] (V1) to [out=0,in=0, bend left = 20] node[left,yshift=0.1cm] {${\alpha^{x_1}(y_1)}$} (W1);
\draw[-, thick, blue, postaction={on each segment={mid arrow=blue}}] (V2) to node[left,xshift=-0.9cm,yshift=-1.7cm] {${\alpha^{x_2}(y_1)}$} (W2);
\draw[-, thick, blue, postaction={on each segment={mid arrow=blue}}] (V3) to node[left,xshift=0.1cm,yshift=-1.1cm] {${\alpha^{x_1}(y_2)}$} (W1);
\draw[-, thick, blue, postaction={on each segment={mid arrow=blue}}] (V4) to node[right,xshift=-0.1cm,yshift=-1.1cm] {${\alpha^{x_2}(y_2)}$} (W2);
\draw[-, thick, blue, postaction={on each segment={mid arrow=blue}}] (V5) to node[right,xshift=+0.9cm,yshift=-1.7cm] {${\alpha^{x_1}(y_3)}$} (W1);
\draw[-, thick, blue, postaction={on each segment={mid arrow=blue}}] (V6) to [out=0,in=0, bend right = 20] node[right,yshift=+0.1cm] {${\alpha^{x_2}(y_3)}$} (W2);
\end{tikzpicture}
\caption{The $1$-layer graph $(E_1,C^1)$ of $(E,C)$, together with $(E,C)$.}
\label{figure:one_layer_example}
\end{figure}
\end{example}

By \cite[Theorem 5.1 and Theorem 5.7]{AE2014}, there are canonical surjective $*$-homomorphisms
$$ \pi_n\colon C^*(E_n,C^n) \to C^*(E_{n+1},C^{n+1})$$
such that
$$ \calO (E,C) \cong \varinjlim_n \,(C^*(E_n,C^n), \pi_n).$$
We recall here the definition of $\pi_0$; the definition of $\pi_n$ is obtained by applying the definition of 
$\pi_0$ to the finite bipartite separated graph $(E_n,C^n)$. 

The surjective $*$-homomorphism $\pi_0 \colon C^*(E,C) \to C^*(E_1,C^1)$ is defined by
\begin{equation*} 
\pi_0(u) = \sum _{(x_1,\dots ,x_{k_u})\in X_1^u\times \cdots \times X_{k_u}^u} v(x_1,\dots ,x_{k_u}), \qquad \text{ for } u\in E^{0,0},
\end{equation*}
$\pi_0 (w) = w$ for $w\in E^{0,1}$, and for $x_i\in X_i^u$, $1\le i\le k_u $,
\begin{equation}
\pi_0 (x_i) = \sum _{x_j\in X_j^u, j\ne i} \alpha^{x_i} (x_1,\dots,\widehat{x}_i,\dots, x_{k_u})^*.
    \label{eq:pi-1-edges}
\end{equation}
The properties of inductive limits imply that $\pi_0$ induces a $*$-isomorphism $\ol{\pi}_0 \colon \calO (E,C) \to \calO (E_1,C^1)$ defined by
$\ol{\pi}_0(\ol{z}) = \ol{\pi_0(z)}$, where $\ol{y}$ denotes the image of $y$ in the direct limit. By formulas (5.3) and (5.4) in \cite{AE2014}, we have
\begin{equation}\label{eq:inverse-map}
\ol{\pi}_0^{-1} (v(x_1,\dots, x_{k_u})) = \prod_{j=1}^{k_u} (x_jx_j^*),\qquad  \ol{\pi}_0^{-1} (\alpha^{x_i}(x_1,\dots ,\widehat{x}_i,\dots , x_{k_u})) = x_i^*\prod_{j= 1}^{k_u} (x_jx_j^*)
\end{equation}
for $(x_1,\dots , x_{k_u}) \in X_1^u\times \cdots \times X^u_{k_u}$, $u\in E^{0,0}$.

We need the following result, whose straightforward proof is left to the reader.
\begin{proposition}
\label{proposition:general-isomorphism}
Let $(A,\sigma^A)$ be a unital $C^*$-algebra with dynamics $\sigma^A$. Let $\pi\colon A\to B$ be a $*$-isomorphism from $A$ to another $C^*$-algebra $B$, and let $\beta$ be a real number. Set $\sigma^B_t = \pi\circ \sigma^A_t\circ \pi^{-1}$. Then the map 
 $$\Theta\colon K_\beta (A,\sigma^A)\to K_\beta (B,\sigma^B),\qquad  \Theta (\phi) = \phi\circ \pi^{-1} $$
is an affine homeomorphism with inverse $\Theta ^{-1} (\psi) = \psi\circ \pi$.
\end{proposition}
Let $c\colon E^1 \to (0,+\infty)$ be a colour function for a finite bipartite separated graph $(E,C)$. We then consider the colour function $c^1$ on $(E_1,C^1)$ given by  $c^1_{X(e)} = c_{e}^{-1}$ for $e\in E^1$.
\begin{proposition}\label{proposition:inducingstates}
Let $c\colon E^1 \to (0,+\infty)$ be a colour function for a finite bipartite separated graph $(E,C)$. Then the map 
$$\Theta \colon K_\beta(\calO(E,C),\sigma^c) \mapsto K_\beta(\calO(E_1,C^1),\sigma^{c^1}), \qquad \phi \mapsto \phi \circ \ol{\pi}_0^{-1}$$
is an affine homeomorphism, with inverse given by $\Theta^{-1} (\phi) = \phi\circ \ol{\pi}_0$ for $\phi \in K_\beta (\calO(E_1,C^1),\sigma^{c^1})$. 
\end{proposition}
\begin{proof}
By Proposition~\ref{proposition:general-isomorphism}, we need to show that $\sigma ^{c^1} = \ol{\pi}_0 \circ \sigma^c \circ \ol{\pi}_0^{-1}$. Now, for a given $t\in \R$, $\sigma ^{c^1}_t$ and  $\ol{\pi}_0 \circ \sigma^c_t \circ \ol{\pi}_0^{-1}$ are two $*$-automorphisms of $\calO (E_1,C^1)$, hence in order to show that they are equal, it is enough to show that they agree on $E_1^1$ (by (SCK1) and (SCK2)). 
Let $f= \alpha ^{x_i} (x_1,\dots, \widehat{x}_i, \dots, x_{k_u})$ be an edge of $E_1$.  
Using \eqref{eq:inverse-map}, we have 
$$
(\ol{\pi}_0\circ \sigma_t^c \circ \ol{\pi}_0^{-1})(f) = \ol{\pi}_0 (\sigma^c_t (x_i^* \prod_{j} x_jx_j^*)) 
= \ol{\pi}_0 (c_{x_i}^{-it} x_i^* \prod_j x_jx_j^*)
 = (c^1)_{f}^{it} f = \sigma ^{c^1}_t (f).$$
This concludes the proof. 
\end{proof}

We now want to exploit Proposition~\ref{proposition:inducingstates} to build additional $\mathrm{KMS}$ states on $\calO_{m,n}$.

Let $2 \leq m \le n$, and set $(E,C)= (E(m,n), C(m,n))$ and $(F,D)= (E(m,n)_1,C(m,n)^1)$. We have
\begin{enumerate}
\item[a)] $F^{0,0}= \{w\}$,
\item[b)] $F^{0,1} = \{ v(x_i,y_j) \mid 1\le i\le m, 1\le j\le n \}$,
\item[c)] $F^1= \{\alpha^{x_i}(y_j), \alpha^{y_j}(x_i) \mid 1\le i\le m, 1\le j\le n\}$, with
$$s(\alpha^{x_i}(y_j))= s(\alpha^{y_j}(x_i)) = v(x_i,y_j), \quad r(f) = w \text{ for all } f \in F^1.$$
\item[d)] $D= \{X_1,\dots, X_m,Y_1,\dots Y_n\}$, where
$$X_i = X(x_i) = \{\alpha ^{x_i} (y_j) \mid 1\le j\le n\}, \qquad Y_j = X(y_j) = \{\alpha^{y_j}(x_i) \mid 1\le i\le m \} $$
Note that $|X_i| = n$ for $1 \le i \le m$ and $|Y_j| = m$
for $1\le j\le n$. 
\end{enumerate}
Let $c$ be a coloured dynamics on $(E,C)$ for which $c_X \neq c_Y$. Then the coloured dynamics $c^1$ on $(F,D)$ introduced in Proposition~\ref{proposition:inducingstates}
is given by $c^1_{X_i}= c_X^{-1}$ and $c^1_{Y_j}= c_Y^{-1}$. 

We can now define an infinite family of $\mathrm{KMS}$ states on $\calO_{m,n}$, as follows.  The polytope $\calP'$ is the analogue of the polytope $\calP$ of \cite[Equation (4.13)]{PV2026}, which was likewise used in \cite{PV2026} to construct an infinite family of KMS states on $\calO_{m,n}$.

\begin{theorem}\label{theorem:infinitely-many_KMSs}
Let $2 \leq m\le n$ and let $c$ be a coloured dynamics on $(E(m,n),C(m,n))$ with $c_X\ne c_Y$. Let $\beta^*, \lambda_v,\lambda_w$ be as in Theorem~\ref{theorem:KMS_states_E(m,n)}. Then for any choice of a point $(d_{ij} )$ in the polytope
$$\calP' := \left\{(d_{ij})\in M_{m\times n} (\mathbb R) \, \Bigg| \, d_{ij}\ge 0, \, \sum_{j=1}^n d_{ij}= c_X^{-\beta^*}, \, \sum_{i=1}^m d_{ij} = c_Y^{-\beta^*} \right\}$$
there is a $\mathrm{KMS}_{\beta^*}$ state $\varphi$ on $(\calO _{m,n}, \sigma^c)$
such that $\varphi ((x_ix_i^*)(y_jy_j^*)) = d_{ij}\lambda_w$ for all $1\le i\le m$, $1\le j \le n$.

The polytope $\calP'$ has dimension $(m-1)(n-1)$, and hence there are infinitely many $\mathrm{KMS}_{\beta^*}$ states on $(\calO_{m,n}, \sigma^c)$.
\end{theorem}
 
\begin{proof}
As above, we consider the coloured dynamics $c^1$ on $(F,D)= (E(m,n)_1,C(m,n)^1)$ determined by $c^1_{X_i}= c_X^{-1}$
and $c^1_{Y_j} = c^{-1}_Y$. 
By Proposition~\ref{proposition:inducingstates} and Theorem~\ref{theorem:KMS_states_E(m,n)}, $\beta^*$ is the unique real number such that there exists a $\mathrm{KMS}$ state on $\calO (F,D)$.

Let $(d_{ij})\in \calP'$, and take $\lambda_{v(x_i,y_j)}:=   d_{ij} \lambda_w$. Then \eqref{equation:main-condition} is satisfied for the dynamics $c^1$:
$$(c^1_{X_i})^{-\beta^*} \sum_{j=1}^n \lambda_{s(\alpha^{x_i}(y_j))} = c_X^{\beta^*} \sum _{j=1}^n \lambda_{v(x_i,y_j)} = \lambda_w c_X^{\beta^*}c_X^{-\beta^*} = \lambda_w,$$
and similarly $(c^1_{Y_j})^{-\beta^*} \sum_{i=1}^m \lambda_{s(\alpha^{y_j}(x_i))} = \lambda_w$. Hence, by Theorem~\ref{theorem:existence-homogKMS} there is a homogeneous KMS$_{\beta^*}$ state $\psi$ on $\calO (F,D)$ for the dynamics $\sigma^{c^1}$, such that 
$$\psi (v(x_i,y_j)) = \lambda_{v(x_i,y_j)} = d_{ij}\lambda_w$$ for all $i,j$. 
By Proposition~\ref{proposition:inducingstates}, $\varphi := \Theta^{-1} (\psi)$ is a KMS$_{\beta^*}$ state on $\calO _{m,n}$ for the dynamics $\sigma^c$. We now compute that
$$\varphi ((x_ix_i^*)(y_jy_j^*)) = \Theta^{-1} (\psi) ((x_ix_i^*)(y_jy_j^*)) = \psi (\ol{\pi}_0( (x_ix_i ^*)(y_jy_j^*))) = \psi (v(x_i,y_j)) = d_{ij} \lambda_w .$$
Hence states corresponding to different choices of elements $(d_{ij})$ in the polytope $\calP'$ are different.

It remains to show that the polytope $\calP'$ has dimension $(m-1)(n-1)$ and hence it is infinite. This follows exactly the same argument used in \cite[Proposition 4.11]{PV2026}. Indeed, the uniform matrix $(d_{ij})$ given by
$$d_{ij} = \frac{c_X^{-\beta^*}}{n} = \frac{c_Y^{-\beta^*}}{m}$$
belongs to the relative interior of the resulting affine subspace, which has dimension $mn-(m+n-1) = (m-1)(n-1)$.
\end{proof}

\begin{remark}
\label{remark:polytopeP}
The polytope $\calP'$ from Theorem~\ref{theorem:infinitely-many_KMSs} only coincides with the polytope $\calP$ from \cite[Proposition 4.11]{PV2026} when $c_X=m,c_Y=n$. However, they are always affinely homeomorphic via the map $ \calP' \ni (d_{ij})\mapsto \left(\frac{c_X^{\beta^*}}{m}\cdot d_{ij}\right) \in \calP$.
\end{remark}

\begin{remark}\label{remark:recoding}
By \cite[Theorem 3.22]{AL2018}, the vertices of $(E_1,C^1)$ correspond to the $1$-balls of $(E,C)$, and the separated graph $(E_1,C^1)$ can be understood as a recoding of the dynamical system associated to $(E,C)$. In fact, the groupoids associated to both separated graphs are isomorphic. For the $(m,n)$ graph $(E,C)=(E(m,n),C(m,n))$ one can trace from the proof of that result that the vertex $v(x_i,y_j)$ of $(E_1,C^1)$ corresponds to the $1$-ball $T_{ij} =\{1,x_i,y_j\}$ in $\Omega (E,C)$. For $(d_{ij})\in \calP'$, the corresponding measure $\mu$ on 
$\Omega (E,C)\cong \Omega (E_1,C^1)$ associated to the homogeneous state $\psi$ built in the proof of Proposition~\ref{proposition:inducingstates} satisfies that $\mu (\Omega _{T_{ij}}) = d_{ij}\lambda_w$. As shown in Theorem~\ref{theorem:infinitely-many_KMSs}, there are infinitely many measures of this form. These measures are homogeneous with respect to $(E_1,C^1)$ but not (in general) with respect to the original codification induced by $(E(m,n),C(m,n))$.
\end{remark}



\Addresses

\end{document}